\documentclass[10pt,a4paper,leqno]{amsart}
\usepackage[T1]{fontenc}
\usepackage[utf8]{inputenc}
\usepackage[english]{babel}
\usepackage[a4paper,margin=3cm,twoside]{geometry}
\usepackage{amsmath,amssymb,amsthm,mathtools}
\usepackage{mathrsfs}
\usepackage{enumitem}
\usepackage{tikz}

\usepackage{hyperref}
\ifdefined\pdfglyphtounicode
\input{glyphtounicode}
\fi
\hypersetup{bookmarksnumbered=true,hypertexnames=false}
\hypersetup{pdftitle={Infinite-point blow-up rates for the critical two-dimensional Zakharov--Kuznetsov equation},pdfauthor={Francisc Bozgan}}
\makeatletter
\renewcommand{\subsection}{\@startsection{subsection}{2}{\z@}%
  {1.0\linespacing plus .3\linespacing minus .15\linespacing}%
  {.35\linespacing}{\normalfont\bfseries\raggedright}}
\renewcommand{\l@subsection}{\@tocline{2}{0pt}{2.5pc}{5pc}{}}
\makeatother
\numberwithin{equation}{section}
\newtheorem{theorem}{Theorem}[section]
\newtheorem{proposition}[theorem]{Proposition}
\newtheorem{lemma}[theorem]{Lemma}
\newtheorem{corollary}[theorem]{Corollary}
\theoremstyle{definition}

\newtheorem{remark}[theorem]{Remark}
\newcommand{\R}{\mathbb R}
\newcommand{\eps}{\varepsilon}
\newcommand{\la}{\lambda}
\newcommand{\norm}[1]{\left\|#1\right\|}
\newcommand{\dd}{\,{\rm d}}
\newcommand{\N}{\mathcal N}
\newcommand{\Nt}{\widetilde{\mathcal N}}
\newcommand{\M}{\mathcal M}
\newcommand{\Mt}{\widetilde{\mathcal M}}
\newcommand{\Fcal}{\mathcal F}
\newcommand{\Rcal}{\mathcal R}
\newcommand{\xt}{\tilde x_0}
\newcommand{\Mod}{\operatorname{Mod}}
\newcommand{\Jcal}{\mathcal J}
\newcommand{\Vcal}{\mathcal V}
\DeclareMathOperator{\supp}{supp}

\title[Infinite-Point Blow-Up Rates for Critical ZK]{Infinite-Point Blow-Up Rates for the
$L^2$-Critical Two-Dimensional Zakharov--Kuznetsov Equation}
\author{Francisc Bozgan}
\address{NYUAD Research Institute, New York University Abu Dhabi,
Saadiyat Island, PO Box 129188, Abu Dhabi, United Arab Emirates}
\email{\textsf{ftb208@nyu.edu}}
\date{}
\begin{document}
\setlength{\parindent}{8pt}
\setlength{\jot}{4pt}
\begin{abstract}
We construct finite-time blow-up solutions of the two-dimensional
$L^2$-critical Zakharov--Kuznetsov equation
\[
 \partial_t u+\partial_{x_1}(\Delta u+u^3)=0,
 \qquad x=(x_1,x_2)\in\mathbb R^2,
\]
with initial data arbitrarily close in $H^1(\mathbb R^2)$ to the
ground state $Q$. As $t\uparrow T$, the soliton center escapes to
$+\infty$ along the $x_1$-axis. We realize every power law
\[
 \lambda(t)\sim\ell_\nu(T-t)^\nu,\qquad \nu>\tfrac12,
\]
and every logarithmically corrected endpoint law
\[
 \lambda(t)\sim\ell\sqrt{T-t}\,|\log(T-t)|^{-q},\qquad q>\tfrac12,
\]
with positive asymptotic constants. In both families, the gradient satisfies
\[
 \lambda(t)\|\nabla u(t)\|_{L^2(\mathbb R^2)}
 \longrightarrow \|\nabla Q\|_{L^2(\mathbb R^2)}
 \qquad\text{as }t\uparrow T.
\]

Following the tail constructions for critical gKdV in
\cite{MMR3,Manatova1,Manatova2}, we match a tail ahead of the soliton
to each prescribed scale law. Using the near-soliton profiles and
coercivity estimates of \cite{BGMY}, we control the soliton parameters
and the radiation by a common bootstrap argument. This includes the
resonant power $\nu=1$, for which the tail contains a logarithm.
For $\tfrac12<\nu\leq1$ and for the logarithmic endpoint, the
modulation equation damps deviations from the prescribed concentration
speed. For $\nu>1$, the linearized modulation equation amplifies
deviations from the prescribed concentration speed, so we vary the
initial coefficient of the soliton correction and use continuity to
select a solution that follows the prescribed rate up to blow-up.

At the logarithmic endpoint, we add an inverse-distance correction
to the spatial profile of the initial tail. This correction makes the
accumulated matching error finite and yields a precise spatial asymptotic
for the soliton scale, from which we derive the physical-time law. For the pure square-root rate
$\lambda(t)\sim\ell\sqrt{T-t}$, the reduced matching equation is
incompatible with a square-integrable trace of the initial tail on the
$x_1$-axis. Under additional modulation and tail hypotheses, a flux
identity also excludes this rate for solutions of the cubic ZK equation.
\end{abstract}
\maketitle
\enlargethispage{3pt}
\tableofcontents

\setlength{\abovedisplayskip}{8pt plus 2pt minus 2pt}
\setlength{\belowdisplayskip}{8pt plus 2pt minus 2pt}
\setlength{\abovedisplayshortskip}{3pt plus 1pt}
\setlength{\belowdisplayshortskip}{5pt plus 2pt minus 1pt}
\setlength{\jot}{5pt}
\flushbottom

\section{Introduction}

\subsection{Setting of the problem}
We consider the $L^2$-critical Zakharov--Kuznetsov equation in two
space dimensions,
\begin{equation}\label{eq:zk}
 \begin{cases}
 u_t+\partial_{x_1}(\Delta u+u^3)=0,& (t,x)\in[0,T)\times\R^2,\\
 u(0,x)=u_0(x)\in H^1(\R^2).
 \end{cases}
\end{equation}
The Zakharov--Kuznetsov equation was introduced to describe
ion-acoustic waves in a magnetized plasma \cite{ZakharovKuznetsov}.
The original model has a quadratic nonlinearity; its derivation as a
long-wave, small-amplitude limit of the Euler--Poisson system is
justified in \cite{LannesLinaresSaut}. Faminskii~\cite{Faminskii}
studied the Cauchy problem for this quadratic model. Equation~\eqref{eq:zk} is the
cubic, mass-critical member of the generalized ZK family.

The Cauchy problem is locally well-posed in $H^1(\R^2)$ (see
\cite{LinaresPastor,RibaudVento} and the references in \cite{BGMY}):
for $u_0\in H^1$ there exists a unique maximal solution
$u\in C([0,T),H^1)$, and if $T<\infty$ then
$\lim_{t\uparrow T}\norm{\nabla u(t)}_{L^2}=+\infty$. For $H^1$
solutions the mass and the energy
\[
 M(u)=\int u^2,\qquad
 E(u)=\frac12\int|\nabla u|^2-\frac14\int u^4
\]
are conserved. All unspecified spatial integrals are over $\R^2$, and
$(f,g)=\int fg$ is the real $L^2(\R^2)$ scalar product. The equation
is invariant under translations and under the scaling
$u(t,x)\mapsto\la_0u(\la_0^3t,\la_0x)$, $\la_0>0$, which leaves the
$L^2$ norm invariant: the problem is mass critical. Let $Q\in H^1(\R^2)$ be the
unique positive radial solution \cite{Kwong} of
\begin{equation}\label{eq:Q}
 -\Delta Q+Q-Q^3=0\qquad\text{on }\R^2;
\end{equation}
$Q$ is smooth, exponentially decaying together with all its derivatives,
$E(Q)=0$, and integration of \eqref{eq:Q} gives $\int Q=\int Q^3$. The
functions
\[
 u(t,x)=\frac1{\la_0}Q\Big(\frac{x_1-\la_0^{-2}t-x_{1,0}}{\la_0},
 \frac{x_2-x_{2,0}}{\la_0}\Big),\qquad
 (\la_0,x_{1,0},x_{2,0})\in(0,\infty)\times\R^2,
\]
are the positive ground-state solitary waves of \eqref{eq:zk}; they travel
in the $x_1$ direction only. By the sharp Gagliardo--Nirenberg inequality of
Weinstein \cite{Weinstein}, solutions with $\norm{u_0}_{L^2}<\norm Q_{L^2}$
are global and bounded in $H^1$, so that blow-up requires
$\norm{u_0}_{L^2}\geq\norm Q_{L^2}$.

\subsection{The critical gKdV model and its range of blow-up rates}
\label{subsec:history-gkdv}
A one-dimensional analogue is the mass-critical generalized
Korteweg--de Vries equation
\[
 U_t+\partial_x(U_{xx}+U^5)=0,
 \qquad (t,x)\in\mathbb R\times\mathbb R.
\]
The local theory for generalized KdV equations was developed in
\cite{Kato83,KPV93}. Write $Q_{\mathrm{gKdV}}$ for its positive
even ground state. The
work of Martel and Merle \cite{MM} established the role of this
soliton in blow-up dynamics. Martel, Merle and Rapha\"el
\cite{MMR1,MMR2,MMR3} then developed a precise description of the
flow near the soliton.

For initial data close to $Q_{\mathrm{gKdV}}$ in $H^1$ and with a
sufficiently localized right-hand perturbation, \cite{MMR1} gives
three alternatives: exit from a small soliton tube, convergence
locally to a soliton, or finite-time blow-up with
\[
 \|U_x(t)\|_{L^2}\sim C(U_0)(T-t)^{-1}.
\]
In a weighted neighborhood of $Q_{\mathrm{gKdV}}$, the data in the
soliton regime form a $C^1$ manifold of codimension one separating the
blow-up and exit regimes \cite[Theorem~1.5]{MartelMerleNakanishiRaphael}.
The exponent $1$ is stable within this localized class because the
blow-up branch is open in its relative $H^1$ topology. This branch
contains all data of non-positive energy in the class except the
solitary waves. The unique minimal-mass $H^1$
blow-up solution, up to the symmetries, is constructed and classified
in \cite{MMR2}; it has the same exponent.

The tail constructions of \cite{MMR3} show that initial data arbitrarily
close to the soliton in $H^1$ can produce other blow-up rates. A small algebraic
tail changes the leading modulation equations and produces every
finite-time exponent $\nu>11/13$, together with exponential and
polynomial infinite-time growth. This is the starting mechanism for
the present work: a perturbation small in the energy space may have
a leading effect when the concentrating soliton travels through it.

\label{subsec:history-ranges}
Manatova \cite{Manatova1} constructs every rate $1/2<\nu<1$.
Together with \cite{MMR3}, this covers the strict infinite-point
range $\nu>1/2$. As $\nu\downarrow1/2$, the algebraic tail decays
increasingly fast; the weighted energy estimates must accommodate
this change. At the endpoint, \cite{Manatova2} uses an exponential
tail to obtain
\[
 \|U_x(t)\|_{L^2}\sim C(T-t)^{-1/2},\qquad
 \sigma(t)\sim\frac12\log\frac1{T-t},
\]
in the normalization of that paper, where $\sigma(t)$ is the
position of the bubble. Its leading exponential tail is proportional
to $e^{-(x-t/4)/2}$ and therefore evolves in physical time.

Finite-point concentration requires a different construction.
Martel and Pilod \cite{MartelPilod} obtain the exponent $2/5$,
while \cite{MartelPilodContinuum} constructs every exponent
$3/7<\nu<1/2$. The interval in the latter result reflects the
regularity of the prescribed limiting residue and is not an
exclusion of other finite-point rates. The division at $\nu=1/2$
has a direct geometric explanation: a soliton of scale
$(T-t)^\nu$ has speed asymptotic to $(T-t)^{-2\nu}$.
Its position converges for $\nu<1/2$, diverges logarithmically at
$\nu=1/2$, and diverges polynomially for $\nu>1/2$.
Proposition~\ref{prop:kinematic} records this calculation for ZK.

\subsection{Blow-up and near-soliton dynamics for ZK}
\label{subsec:history-zk}
The ZK soliton theory includes the orbital stability results of
de Bouard \cite{deBouard} in the subcritical regime and the
asymptotic stability results of C\^ote, Mu\~noz, Pilod and Simpson
\cite{CoteMunozPilodSimpson} for the quadratic equation. At the
mass-critical power, concentration replaces this stability picture.
Farah, Holmer, Roudenko and Yang \cite[Theorem~1.1]{FHRY} prove that
negative-energy $H^1$ data with a small positive mass excess above
$Q$ blow up in finite or infinite forward time. Their argument combines
compactness, a Liouville theorem, a localized virial estimate and a
numerical spectral verification to establish blow-up without a
spatial moment assumption, leaving the concentration rate open.

Numerical simulations led Klein, Roudenko and Stoilov
\cite[Conjecture~2]{KRS} to conjecture finite-time concentration
at the square-root scale for sufficiently localized cubic ZK data
above the soliton mass, while the near-soliton theory of \cite{BGMY}
gives the exponent $\nu_*=1/(3-c)$ in \eqref{eq:stable}.

\label{subsec:history-bgmy}
The starting point of our analysis is the near-soliton theory of
Bozgan, Ghoul, Masmoudi and Yang \cite{BGMY}. For data
$u_0=Q+\varepsilon_0$ with $\|\varepsilon_0\|_{H^1}$ small and
\[
 \int_{x_1>0}x_1^{21}\varepsilon_0(x_1,x_2)^2\,dx_1\,dx_2<1,
\]
their trichotomy distinguishes exit from a small soliton tube,
global convergence locally to a soliton, and stable finite-time
blow-up. The localization is one-sided and longitudinal; it does
not require a transverse moment. The blow-up branch is open in the
relative $H^1$ topology of this localized class, and non-positive
energy data in the class belong to it unless they are solitary
waves. Its rate differs from the gKdV rate because the first-order
profile has a nontrivial transverse structure.

For later use we record precisely the profile normalization and the
constant entering the stable law. Let $L=-\Delta+1-3Q^2$ be the linearized operator and
$\Lambda=1+y\cdot\nabla$ the generator of the $L^2$ scaling. The
first-order blow-up profile $P$ of \cite[Lemma 3.9]{BGMY} solves
\begin{equation}\label{eq:P}
 \begin{gathered}
 (LP)_{y_1}=\Lambda Q,
 \qquad (P,Q_{y_1})=(P,Q_{y_2})=0,\\
 (P,Q)=\frac14\int_\R\Big(\int_\R\Lambda Q\,dy_1\Big)^2\,dy_2>0.
 \end{gathered}
\end{equation}
In two dimensions $P$ is bounded but not integrable: as $y_1\to-\infty$
it converges to a transverse profile $F_P(y_2)$. The constant
\begin{equation}\label{eq:definitionofc}
 c=\frac{\displaystyle\int_\R\frac{2}{1+\xi^2}|\widehat{g_Q}(\xi)|^2\dd\xi}
        {\displaystyle\int_\R|\widehat{g_Q}(\xi)|^2\dd\xi},
 \qquad g_Q(x_2)=\int_\R x_2Q_{x_2}(x_1,x_2)\dd x_1,
\end{equation}
satisfies $1<c<2$: the lower bound is proved in
\cite[Appendix~D]{BGMY}, and the upper bound follows from
$2/(1+\xi^2)<2$ for $\xi\neq0$. The certified enclosure in
\cite[Theorem~E.2(c)]{BGMY} gives $c\simeq1.66$. It is characterized by the projection identity
\begin{equation}\label{eq:c-projection}
 \big(\Lambda P+3\partial_{y_1}(QP^2),Q\big)=c\,(P,Q),
\end{equation}
see \cite[Lemma 4.4]{BGMY}. It replaces the value $2$ of the critical
gKdV equation in the formal law $b_s+cb^2=0$ of the scaling velocity.

The exponent is determined by the transverse structure of the
first-order profile $P$ in \eqref{eq:P}. In the notation of
\eqref{eq:definitionofc} and \eqref{eq:c-projection}, it is
\begin{equation}\label{eq:stable}
 \begin{gathered}
 c\simeq1.66,\qquad
 \nu_*:=\frac1{3-c}\simeq0.747\in\left(\frac12,1\right),\\
 \lambda(t)\sim\ell_0(T-t)^{\nu_*},\qquad
 \|\nabla u(t)\|_{L^2}
 \sim\frac{\|\nabla Q\|_{L^2}}{\ell_0(T-t)^{\nu_*}},\\
 x_1(t)\sim\frac{3-c}{c-1}\,
 \frac{1}{\ell_0^2(T-t)^{(c-1)/(3-c)}},\qquad
 x_2(t)\longrightarrow x_{2,\infty}\in\mathbb R,
 \end{gathered}
\end{equation}
where $\ell_0>0$ depends on the initial datum. This is
infinite-point blow-up: concentration occurs while the center
escapes to infinity. The mixed energy--virial estimates combine the anisotropic
dispersion and four modulation constraints with a generalized
Weinstein coercivity criterion whose spectral inequalities are
verified by interval arithmetic
\cite[Sections~2.6 and~5, Appendices~B and~E]{BGMY}.
An analytic proof of $c>1$ is given in \cite[Appendix~D]{BGMY}.

\subsection{Related ZK results at and above the mass threshold}
\label{subsec:history-threshold}
Chen, Lan and Yuan \cite{ChenLanYuan} obtain a related trichotomy
for data near $Q$ with a stronger right-hand moment condition. Their
virial argument passes to an adjoint problem and uses the spectral
input of \cite{FHRY}. Their blow-up law has the same coefficient $c$, so both
near-soliton theories give the exponent $\nu_*=1/(3-c)$
in \eqref{eq:stable}.

At the threshold mass, \cite{ChenLanYuanNoMinimalMass} excludes
finite- or infinite-time blow-up in $H^1$. This differs from the
minimal-mass gKdV solution of \cite{MMR2}. At the lower regularity $H^{7/9}$, Lan and Yuan
\cite{LanYuanMinimalMass} construct a minimal-mass ZK blow-up
solution with the same scale exponent $1/(3-c)$.

The present paper asks how a small, prescribed external tail changes
the concentration law of an $H^1$ solution. We retain the profile
normalization and coercive estimates of \cite{BGMY}, and develop the
tail estimates and parameter analysis required to leave the localized
regime of its reference blow-up law.

\subsection{Infinite-point blow-up and the interval of rates}
The issue here is the effect of weakening the right-hand localization
of the perturbation. Before constructing a solution, it is useful to
separate the restriction imposed by the motion of the center from the
restrictions imposed by the estimates. The following computation gives
the former without assuming a particular tail.

\begin{proposition}\label{prop:kinematic}
Suppose $\la(t)\sim\ell(T-t)^\nu$ with $\ell>0$, and
$(x_1)_t(t)=\la(t)^{-2}(1+o(1))$ as $t\uparrow T$. If $\nu>1/2$, then
\[
 x_1(t)\sim\frac{(T-t)^{-(2\nu-1)}}{(2\nu-1)\ell^2}\longrightarrow+\infty.
\]
If $\nu=1/2$, then $x_1(t)\sim\ell^{-2}\log(1/(T-t))$; if $\nu<1/2$,
then $x_1(t)$ has a finite limit. Moreover, in the renormalized time
$\dd s/\dd t=\la^{-3}$, a scale $\la(s)\sim L_0s^{-\beta}$ with
$1/3<\beta<1$ corresponds to
\begin{equation}\label{eq:nu-beta}
 \nu=\frac{\beta}{3\beta-1},\qquad\beta=\frac{\nu}{3\nu-1}.
\end{equation}
\end{proposition}
The conclusions follow by integrating $(x_1)_t\sim\ell^{-2}(T-t)^{-2\nu}$
and $dt/ds=\la^3$. Thus $\nu>1/2$ is exactly the range of polynomial
escape. At $\nu=1/2$ the center still escapes, at a logarithmic rate,
so escape to infinity occurs precisely for $\nu\geq1/2$ among the
pure power laws in Proposition~\ref{prop:kinematic}. For
$\la(s)\sim L_0s^{-\beta}$, the physical time has a finite limit
as $s\to\infty$ precisely when $\beta>1/3$. The stable exponent
$\nu_*$ lies inside $(1/2,1)$; the exponent $\nu=1$, which is the stable
gKdV rate, has no stability meaning for \eqref{eq:zk} but will turn out
to be a resonance of the tail-forced modulation equation.

\subsection{Main results}
We restrict throughout to data even in $x_2$. This symmetry is preserved
by the flow and permits $x_2(t)\equiv0$ for the center
$x(t)=(x_1(t),x_2(t))$ of the soliton.

\begin{theorem}[Continuum of infinite-point blow-up rates]\label{thm:continuum}
For every $\nu>1/2$ and every $\delta>0$ there exist an initial datum
$u_0\in H^\infty(\R^2)$, even in $x_2$, with $\norm{u_0-Q}_{H^1}<\delta$,
and $\ell_\nu>0$, such that the solution of \eqref{eq:zk} blows up in
finite time $T$ and admits a decomposition
\[
 u(t,x)=\frac1{\la(t)}\big(Q+\eps\big)\Big(t,\frac{x-x(t)}{\la(t)}\Big)
 +f(t,x),\qquad \norm{\eps(t)}_{H^1_{\rm loc}}\to0,
\]
where $f$ is a small global solution of \eqref{eq:zk}, with
\[
 \la(t)\sim\ell_\nu(T-t)^\nu,\qquad
 x_1(t)\sim\frac{(T-t)^{-(2\nu-1)}}{(2\nu-1)\ell_\nu^2},\qquad
 x_2(t)=0\qquad\text{as }t\uparrow T,
\]
and
\[
 \norm{u_{x_1}(t)}_{L^2}\sim\frac{\norm{Q_{x_1}}_{L^2}}{\ell_\nu(T-t)^\nu},
 \qquad
 \norm{\nabla u(t)}_{L^2}\sim\frac{\norm{\nabla Q}_{L^2}}{\ell_\nu(T-t)^\nu}.
\]
\end{theorem}

\begin{theorem}[Logarithmically corrected endpoint]\label{thm:log-endpoint}
Fix $a>0$, $0<\zeta<1/2$ and $\delta>0$. There exist initial data
$u_0\in H^\infty(\R^2)$, even in $x_2$, with $\norm{u_0-Q}_{H^1}<\delta$,
whose solution blows up in finite time $T$ and concentrates a soliton
with
\begin{gather*}
 \la(t)\sim\sqrt{\zeta}\,(2a)^{1/(2\zeta)}
 (T-t)^{1/2}|\log(T-t)|^{-(1-\zeta)/(2\zeta)},\\
 x_1(t)\sim\Big(\frac{|\log(T-t)|}{2a}\Big)^{1/\zeta},\qquad x_2(t)=0,\\
 \text{and}\quad
 \la(t)\norm{u_{x_1}(t)}_{L^2}\to\norm{Q_{x_1}}_{L^2},\qquad
 \la(t)\norm{\nabla u(t)}_{L^2}\to\norm{\nabla Q}_{L^2}
 \quad\text{as }t\uparrow T.
\end{gather*}
In particular every logarithmic power $(1-\zeta)/(2\zeta)>1/2$ occurs in
the derivative blow-up law.
\end{theorem}

\begin{figure}[htbp]
\centering
\begin{tikzpicture}[x=1cm,y=1cm,>=latex,font=\small]
 \draw[->,thick] (0,0)--(11,0) node[right] {$\nu$};
 \draw[very thick,blue!65!black] (1.5,0)--(6.5,0);
 \draw[very thick,red!65!black,->] (6.5,0)--(10.8,0);
 \foreach \p in {1.5,4,6.5}{\draw (\p,-.13)--(\p,.13);}
 \draw[fill=white,thick] (1.5,0) circle (.065);
 \fill[blue!65!black] (4,0) circle (.065);
 \fill[blue!65!black] (6.5,0) circle (.065);
 \node[below] at (1.5,-.16) {$\tfrac12$};
 \node[below] at (4,-.16) {$\nu_* = \tfrac1{3-c}$};
 \node[below] at (6.5,-.16) {$1$};
 \node[above,align=center] at (4,.3) {attracting reduced dynamics};
 \node[above,align=center] at (9,.3) {repelling reduced dynamics};
 \node[below,align=center,font=\footnotesize] at (1.5,-.82) {logarithmic\\endpoint};
 \node[below,align=center,font=\footnotesize] at (4,-.82) {stable ZK rate\\$\nu_*\simeq0.747$};
 \node[below,align=center,font=\footnotesize] at (6.8,-.82) {logarithmic-tail\\resonance};
\end{tikzpicture}
\caption{The exponents in the present construction. The open mark at
$1/2$ distinguishes the logarithmically corrected scales from the
pure square-root law. Attraction and repulsion refer to the linearized
dynamics of the scale velocity in the reduced parameter equation.}
\label{fig:rates}
\end{figure}
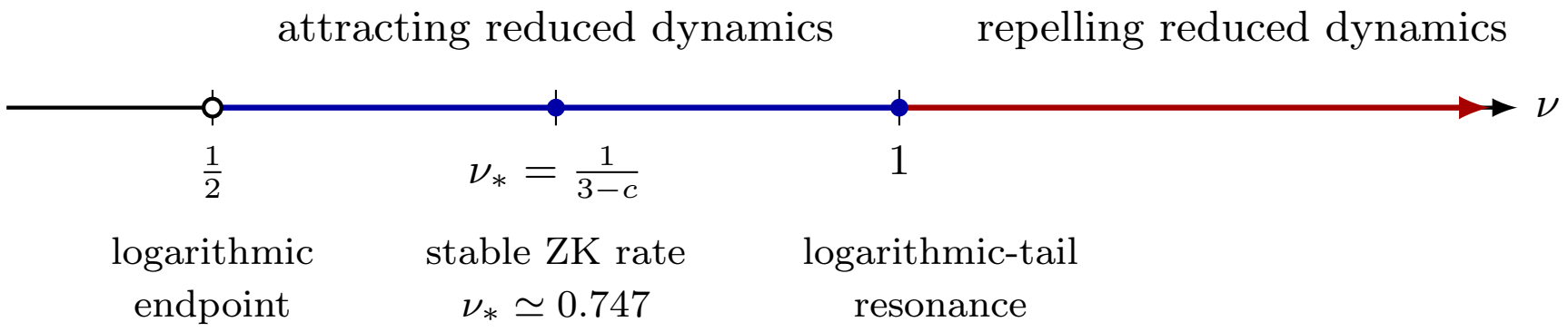

\begin{remark}[Regularity of the blow-up solutions]
In both theorems, Lemma~\ref{lem:persistence} gives
$u\in C([0,T'];H^m(\R^2))$ for every integer $m\geq0$ and every
$0<T'<T$. Differentiating \eqref{eq:zk} in
time then gives
\[
 u\in C^\infty\!\left([0,T);H^\infty(\R^2)\right),
 \qquad H^\infty(\R^2)=\bigcap_{m=0}^\infty H^m(\R^2).
\]
\end{remark}

\subsection{Notation and conventions}\label{subsec:notation}
We write $x=(x_1,x_2)$ for physical space and $y=(y_1,y_2)$ for
coordinates centered at the soliton. Its scale and center are
$\lambda$ and $x(t)$, and the renormalized time is defined by
\[
 \frac{ds}{dt}=\lambda(t)^{-3},
 \qquad y=\frac{x-x(t)}{\lambda(t)}.
\]
After this change of time, the geometric parameters are functions of
$s$. We usually omit their argument in calculations at a fixed time,
writing $\lambda,b,r,x_1,x_2$ rather than repeating $(s)$. A time
argument is retained when it distinguishes the center from a physical
spatial coordinate or identifies an evaluation at a different time.
For the radiation we likewise write $\varepsilon$ for
$\varepsilon(s,y)$ inside spatial integrals.
For a real number $x$, write $x^+=\max\{x,0\}$. In particular,
$x_1^+=\max\{x_1,0\}$ denotes the positive part of the first physical
coordinate.

Spatial derivatives of functions are usually written as subscripts:
$f_{x_1}$, $F_{y_2}$ and $\varepsilon_{y_1y_2}$. We retain
$\partial_{x_j}$ or $\partial_{y_j}$ when displaying a differential
operator or differentiating a compound expression. A prime denotes the ordinary
derivative of a function of one specified variable. Thus $h'(X)$ denotes the
spatial derivative of the tail profile and $h'(x_1(s))$ its value at the center.
The operators
\[
 L=-\Delta+1-3Q^2,
 \qquad
 \Lambda=1+y\cdot\nabla
\]
are the linearized operator and the generator of the mass-critical
scaling. We use the constants
\begin{equation}\label{eq:kappa}
 \kappa=\frac{\int Q}{2(P,Q)},
 \qquad \alpha=\int u_0^2-\int Q^2,
 \qquad E_0=E(u_0).
\end{equation}
The fixed orthogonality weights of \cite{BGMY} use
$\alpha_1=1.01$, $\alpha_2=1.005$ and
$\varphi(y_1)=1+e^{y_1/\alpha_1}$.
All further parameters and norms are defined in the section where
they enter the proof. In particular, the parameters for tail
persistence belong to Section~\ref{sec:tail}, the modulation
quantities to Section~\ref{sec:decomposition}, and the prescribed-law
variables to Sections~\ref{sec:construction} and~\ref{sec:theorems}.

For nonnegative quantities, $X\lesssim Y$ means $X\leq CY$, and
$X\asymp Y$ means $X\lesssim Y\lesssim X$. Unless stated otherwise,
constants may depend on the fixed profiles and the parameters of the
chosen power or endpoint law, but not on the large starting position
$x_0$ or the bootstrap constant. The matching residual is computed
for each explicit tail in Section~\ref{subsec:explicit-laws}. Limits and
$o(1)$ terms are always understood in the limit indicated locally;
we distinguish $x_0\to\infty$ from the dynamical limit $t\uparrow T$.

\subsection{Comparison with gKdV and the new ingredients}
\label{subsec:comparison}
The construction follows the strategy of Martel, Merle and
Rapha\"el \cite{MMR3} and Manatova \cite{Manatova1,Manatova2}:
place a small tail ahead of the soliton, determine its contribution
to the parameter equations, and control the radiation along the
resulting trajectory. There are two main differences for ZK. The
mass-critical scaling changes the strength with which a physical
tail enters the rescaled equation, and the transverse profile
changes the coefficient of the unforced modulation law. Together
they alter both the choice of tail and the quantity used to follow
the scale.

\medskip\noindent\emph{The tail amplitude and the selected exponent.}
Let $X$ denote the soliton's longitudinal position in the leading
modulation system. The function $h(X)$ is the prescribed initial tail
evaluated at $(X,0)$, in the region where the cutoff equals one. The
mass-critical soliton amplitude is $\lambda^{-1/2}$ for gKdV and
$\lambda^{-1}$ for the two-dimensional ZK equation. Consequently the
rescaled constant part of the tail is
\[
 \lambda^{1/2}h(X)\quad\hbox{for gKdV},
 \qquad r=\lambda h(X)\quad\hbox{for ZK}.
\]
For ZK, the leading parameter system is
\begin{equation}\label{eq:reduced-intro}
 \lambda_s=-b\lambda,
 \qquad X_s=\lambda,
 \qquad b_s+cb^2+\kappa(r_s+2br)=0,
 \qquad r=\lambda h(X).
\end{equation}
These are the reduced equations; the exact modulation system has
error terms estimated in Section~\ref{sec:decomposition}.

For a power law set $A_*=\nu/(2\nu-1)>1/2$. The desired relation
is $\lambda\propto X^{-A_*}$, so $b=A_*\lambda/X$ and
$b^2$ has size $\lambda^2/X^2$. Matching this size with the tail
contribution gives $h(X)\propto X^{-1}$ in ZK. In the gKdV
construction the corresponding algebraic tail has exponent
\[
 h(X)\propto X^{-\theta},\qquad
 \theta=1+\frac{A_*}{2}=\frac{5\nu-2}{4\nu-2}.
\]
Thus changing the power-law rate changes the decay exponent of the
gKdV tail, whereas in ZK it changes the coefficient of an
inverse-distance tail, except at the resonant exponent.

Substituting $h(X)=a_*/X$ and $b=A_*\lambda/X$ into
\eqref{eq:reduced-intro} gives
\begin{equation}\label{eq:intro-tail-match}
 \kappa a_*(A_*-1)=A_*\big[1-(c-1)A_*\big].
\end{equation}
This algebra also identifies the relevant first integral. Indeed,
\[
 \left(\frac\lambda X\right)_s
 =-b\frac\lambda X-\frac{\lambda^2}{X^2},\qquad
 r_s+2br=a_*\left(b\frac\lambda X-\frac{\lambda^2}{X^2}\right),
\]
and \eqref{eq:intro-tail-match} yields
\[
 \left(b-\frac{A_*\lambda}{X}\right)_s
 =-\left[cb+\big(\kappa a_*+(c-1)A_*\big)\frac\lambda X\right]
       \left(b-\frac{A_*\lambda}{X}\right).
\]
For $A_*\ne1$, \eqref{eq:intro-tail-match} gives
\[
 \kappa a_*+(c-1)A_*
 =\frac{(2-c)A_*}{A_*-1}.
\]
Since $(\log X)_s=\lambda/X$ and $(\log\lambda)_s=-b$, we obtain
\begin{equation}\label{eq:intro-first-integral}
 \frac{d}{ds}\left[X^{\kappa a_*+(c-1)A_*}\lambda^{-c}
 \left(b-\frac{A_*\lambda}{X}\right)\right]
 =\frac{d}{ds}\left[X^{\frac{(2-c)A_*}{A_*-1}}\lambda^{-c}
 \left(b-\frac{A_*\lambda}{X}\right)\right]=0.
\end{equation}
On reduced trajectories for which this conserved quantity equals zero,
\[
 \frac{d\log\lambda}{dX}=-\frac{A_*}{X},\qquad
 \lambda(X)=\lambda(x_0)\left(\frac X{x_0}\right)^{-A_*}.
\]

(For critical gKdV, $c=2$, $\kappa_{\mathrm{gKdV}}=4/\!\int_{\mathbb R}Q_{\mathrm{gKdV}}$
and $r=\lambda^{1/2}h(X)$. The first integral of the leading system is
\[
 \frac{d}{ds}\left[\frac{b+\kappa_{\mathrm{gKdV}}r}{\lambda^2}\right]=0
 \qquad\text{\cite[Eq.~(1.17), p.~580]{MMR3}}.
\]
Along the matched power law $\lambda(X)=CX^{-A_*}$, $C>0$, the tail
\[
 h(X)=-\frac{A_*}{4}\left(\int_{\mathbb R}Q_{\mathrm{gKdV}}\right)
        \sqrt C\,X^{-1-A_*/2}
\]
gives $\kappa_{\mathrm{gKdV}}r=-A_*\lambda/X$. Thus the conserved
quantity in \eqref{eq:intro-first-integral} at $c=2$ agrees on this
branch with the gKdV first integral, whose value there is zero.)

For ZK, inserting $\lambda=CX^{-A_*}$, $b=A_*\lambda/X$ and
$r=a_*\lambda/X$ into \eqref{eq:reduced-intro} gives
\[
 b_s+cb^2+\kappa(r_s+2br)
 =C^2X^{-2A_*-2}
 \big[(c-1)A_*^2-A_*+\kappa a_*(A_*-1)\big].
\]
By \eqref{eq:intro-tail-match} the bracket vanishes, so the same
tail $h(X)=a_*/X$ admits every $C>0$. For gKdV, prescribing
$h(X)=c_0X^{-1-A_*/2}$ with $c_0<0$ fixes the prefactor on the
decaying power trajectory of zero flux, since
\[
 0=b+\kappa_{\mathrm{gKdV}}r
   =\sqrt C\,X^{-A_*-1}
      \big(A_*\sqrt C+\kappa_{\mathrm{gKdV}}c_0\big)
 \quad\text{and hence}\quad
 C=\left(\frac{-\kappa_{\mathrm{gKdV}}c_0}{A_*}\right)^2.
\]
Thus for gKdV the prescribed exponent $A_*$ and tail amplitude $c_0$
fix the limit of $X^{A_*}\lambda$. For ZK, $X^{A_*}\lambda$ has a positive limit
that can vary with the initial soliton position $x_0$, even with
$A_*$ and $a_*$ fixed.

The corresponding leading normalized flux in the gKdV analysis is
conserved \cite{MMR3,Manatova1,Manatova2}. For ZK, however, putting
$\mathcal B=b+\kappa r$ in \eqref{eq:reduced-intro} gives
\begin{equation}\label{eq:flux-intro}
 \mathcal B_s+2b\mathcal B=(2-c)b^2,
 \qquad
 \frac{d}{ds}\left(\frac{\mathcal B}{\lambda^2}\right)
 =(2-c)\frac{b^2}{\lambda^2}.
\end{equation}
The right-hand side is of leading order because $c<2$. The factor
involving $X$ in
\eqref{eq:intro-first-integral} accounts for this difference.
Rather than perturbing that integral separately for every law, our
proof controls the normalized velocity
$A=b/(\lambda\varpi(X))$ and the scale
$\lambda e^{z(X)}$, where $\varpi=z'$ is specified below. This
also treats the resonance and the endpoint within the same argument.

\medskip\noindent\emph{The resonance at $\nu=1$.}
At the reference exponent $\nu_*=1/(3-c)$, the numerator in
\eqref{eq:intro-tail-match} vanishes, and no leading inverse-distance
tail is needed. At $\nu=1$, the matching equation is resonant because
$A_*=1$ makes the coefficient of $a_*$ vanish while the right-hand
side equals $2-c>0$. The choice
\[
 h(X)=\frac{2-c}{\kappa X}\left(1+\log\frac X{x_0}\right)
\]
resolves this resonance. Here the rescaled amplitude $r$ is larger
than $b$ by a logarithmic factor. The profile and projection calculations must
therefore preserve the cancellation of the additional mixed
$br$ terms and of the quadratic $r^2$ projection; a rough bound by
$(|b|+|r|)^2$ would lose the leading equation.

\medskip\noindent\emph{The square-root endpoint and the trace condition.}
At the level of the reduced equations, the pure square-root target
$\lambda(t)=\ell(T-t)^{1/2}$ gives
\[
 X_t=\lambda^{-2},\qquad
 \frac{d\log\lambda}{dX}=-a,\qquad
 b=a\lambda,\qquad a=\frac{\ell^2}{2}>0.
\]
Thus $\lambda\propto e^{-aX}$. Since $r=\lambda h(X)$,
\[
 b_s+cb^2=(c-1)a^2\lambda^2,\qquad
 r_s+2br=\lambda^2(h'+ah).
\]
The ZK matching equation therefore becomes
\[
 h'+ah=-\frac{c-1}{\kappa}a^2,\qquad
 h(X)=-\frac{c-1}{\kappa}a+C e^{-aX}.
\]
In particular, $r/\lambda=h(X)$ tends to a nonzero constant.
Its nonzero limit is incompatible with an $H^1(\mathbb R^2)$ tail:
the trace on $x_2=0$ belongs to $H^{1/2}(\mathbb R)$, hence to
$L^2(\mathbb R)$.

For gKdV, the rescaled tail is instead $r=\lambda^{1/2}h(X)$.
The reduced zero-flux relation gives
\[
 b+\frac{4}{\int_{\mathbb R}Q_{\mathrm{gKdV}}}r=0
 \quad\text{and hence}\quad
 h(X)=-\frac{a}{4}\left(\int_{\mathbb R}Q_{\mathrm{gKdV}}\right)
       \lambda^{1/2}\propto-e^{-aX/2}.
\]
Thus $r$ remains of order $\lambda$, while the physical tail
decays exponentially, as used in \cite{Manatova2}.
This scaling difference explains why the pure endpoint construction
does not transfer directly to ZK.

We take the slower spatial law
$\lambda\propto e^{-a(X^\zeta-x_0^\zeta)}$ with $0<\zeta<1/2$.
Its matching tail has leading decay $X^{\zeta-1}$, compatible with
$H^1$ after transverse localization, and gives the logarithmic
correction in Theorem~\ref{thm:log-endpoint}. The obstruction in
Corollary~\ref{cor:square-root} also follows from the exact
modulation equations under the stated persistence and lower-order
radiation assumptions. Under these hypotheses, the pure square-root law would force
the persistent tail profile $h$ to approach a nonzero limit at infinity,
contradicting its square integrability.

\medskip\noindent\emph{The additional estimates in two dimensions.}
The ground-state profiles and the anisotropic coercivity are those
of \cite{BGMY}. The new estimates concern a tail which is not
subject to the right-hand moment condition of \cite[Theorem~2.3]{BGMY}: its exact nonlinear evolution, its transverse derivatives
near the moving soliton, its contribution to the profile
projections, and the radiation outside the core. A transverse
plateau in the initial tail makes the finite Taylor coefficients
one-dimensional there. Its exact evolution need not preserve that
plateau, so the remainder must be estimated with weights and
sufficient derivatives.

Finally, the parameter estimates show that the error relative to the
prescribed law is integrable in the equation for the logarithmic scale.
Consequently, the ratio between the actual scale and its prescribed
spatial profile converges to a finite, strictly positive constant.
This convergence allows us to recover precise blow-up asymptotics in
physical time, including their leading coefficients; bounds on this
ratio alone would determine only the order of the rate.

\subsection{Proof strategy: prescribing and propagating the scale law}
\label{subsec:strategy}
We describe the outline of the proof. The tail is chosen from
the desired scale law; its persistence then supplies the errors in
the modulation equations. The radiation estimates make those errors
small enough to propagate the law and recover physical time. The
bootstrap and parameter selection follow the strategy of
\cite[Sections~1.4 and~3.5]{MMR3} and
\cite[Section~V]{Manatova1,Manatova2}.

\medskip\noindent\emph{1. The prescribed scale as a function of position.}
For the power laws and the logarithmic endpoint, respectively, we use
\[
 \begin{aligned}
 z(X)&=A_*\log(X/x_0),&\qquad \varpi(X)=z'(X)&=\frac{A_*}{X},\\
 z(X)&=a(X^\zeta-x_0^\zeta),& \varpi(X)=z'(X)&=a\zeta X^{\zeta-1}.
 \end{aligned}
\]
The target relation is $\lambda e^{z(X)}=\text{constant}$,
so $b=\lambda\varpi(X)$ in \eqref{eq:reduced-intro}. Substitution
gives the tail-matching equation
\begin{equation}\label{eq:matching-intro}
 \kappa(h'+\varpi h)+(c-1)\varpi^2+\varpi'=0.
\end{equation}
We solve this linear ODE using the integrating factor $e^{z(X)}$,
since $(e^z h)'=e^z(h'+\varpi h)$. For the power laws, with
$A_*=\nu/(2\nu-1)$, we use the exact solutions
\[
 h(X)=
 \begin{cases}
 \displaystyle \frac{a_*}{X},\qquad
 a_*=\frac{A_*[1-(c-1)A_*]}{\kappa(A_*-1)},
     & \nu>\tfrac12,\ \nu\ne1,\\[7pt]
 \displaystyle \frac{2-c}{\kappa X}\left(1+\log\frac{X}{x_0}\right),
     & \nu=1.
 \end{cases}
\]
At the logarithmic endpoint, we take the first two terms in the
expansion of an exact solution as $X\to\infty$. This gives
\[
 h(X)=-\frac{c-1}{\kappa}\varpi(X)
       +\frac{(2-c)(1-\zeta)}{\kappa X}.
\]
The inverse-distance correction makes the normalized matching residual
integrable in $z$. In Step~6 we use this integrability to prove
$\lambda(X)\sim\lambda_\infty e^{-z(X)}$, from which we derive the
physical-time law. Section~\ref{subsec:explicit-laws} gives these explicit
choices before the bootstrap is introduced.

\medskip\noindent\emph{2. Evolution of the external tail and persistence of its leading term.}
We cut off $h$ to the left of the large starting position $x_0$ and
multiply it by a smooth transverse cutoff equal to one in a neighborhood of $x_2=0$.
The resulting datum generates a small global solution $f(t)$. Subtracting $f$ from the full solution removes all
terms involving the tail alone; the remaining forcing consists of
its interactions with the soliton and the radiation.

With $\varpi_0=\varpi(x_0)$ and $s_0=\varpi_0^{-1}$, the
construction has physical duration $O(s_0)$. The chosen transverse
width gives the tail evolution time scale $\varpi_0^{-2}$.
Thus the ratio of these times is $O(\varpi_0)$ and tends to zero
as $x_0\to\infty$.

Proposition~\ref{prop:tail} compares $f$ with its fourth-degree Taylor
polynomial in time. On the initial transverse plateau, the coefficients
depend only on $x_1$, so transverse derivatives fall on the remainder.
A weighted energy estimate for the difference gives its fifth-order
vanishing in $\varpi_0^2t$ and its decay to the right. This controls
the errors in replacing $f$ and $f_{x_1}$ at the center by $h$ and $h'$.

\begin{samepage}
\medskip\noindent\emph{3. Profile correction and projection of the equation.}
The localized first-order profile $Q_b$ is constructed from $P$.
The constant part of the rescaled tail is absorbed by the radial
solution $R$ of $LR=3Q^2$. We decompose
\begin{equation}\label{eq:ansatz-intro}
 u(t,x)=f(t,x)
 +\lambda^{-1}\big[Q_b(y)+rR(y)+\varepsilon(s,y)\big],
 \qquad y=\frac{x-x(t)}\lambda.
\end{equation}
\end{samepage}
Here $r=\lambda f(t,x(t))$ is the actual tail value, approximated
by $\lambda h(x_1(t))$ through Step~2. The orthogonality conditions of \cite{BGMY}
determine $\lambda, x_1, b$ (the transverse condition follows from evenness
in $y_2$).

At $s=s_0$ we take $\lambda(s_0)=1$, $x_1(s_0)=x_0$, and
$b(s_0)=b_0=\varpi_0(1+\varsigma)$. The initial data are
\[
 u_0^\varsigma(x)=f_0(x)+Q_{b_0}\bigl(x-(x_0,0)\bigr)
                 +h(x_0)R\bigl(x-(x_0,0)\bigr).
\]
Since $f_0(x_0,0)=h(x_0)$, this gives $r(s_0)=h(x_0)$ and
$\varepsilon(s_0)=0$.

The identity $LR=3Q^2$ cancels the leading constant-tail forcing.
In the projection on $Q$, the additional mixed $br$ terms cancel,
and the quadratic $r^2$ term vanishes by parity. What remains is
$b_s+cb^2+\kappa(r_s+2br)$ plus errors controlled by the tail
variation and the radiation. These identities are especially
important for the resonant tail: they retain the linear dependence
on the large logarithmic contribution instead of estimating it
quadratically. Section~\ref{sec:decomposition} proves the exact
projected equations and their error bounds.

\medskip\noindent\emph{4. Quantitative bounds on the radiation.}
By Lemma~\ref{lem:persistence} in Appendix~\ref{app:persistence},
the smooth data of the construction give $u,f\in C_tH_x^4$ on each
compact interval inside their common $H^1$ lifespan. Equation~\eqref{eq:zk}
then gives $u_t,f_t\in C_tH_x^1$. In the soliton frame,
Lemma~\ref{lem:N-continuity} applies the Kato identity \eqref{eq:kato}
(see \cite{Kato83}) with bounded approximations to the mass weight.
Passing to the limit gives continuity of the weighted radiation norm
and justifies the energy identity.

For the radiation estimate, we use the mixed energy--virial functional
\eqref{eq:functional} around the full rescaled background
\[
 U=Q_b+rR+F,\qquad F(s,y)=\lambda f\bigl(t(s),x(s)+\lambda y\bigr).
\]
Fix a sufficiently large localization length $B$ and then a sufficiently
small $\delta_w>0$, both independently of $x_0$. The gradient weight
$\psi_B$ in \eqref{eq:phi-psi} decays on the left and equals one for
$y_1\geq-B/2$. With the mass weight $w$ in \eqref{eq:mass-weight},
the functional is
\[
 \Fcal
 =\int_{\mathbb R^2}\!\left[
     \psi_B|\nabla\varepsilon|^2+w\varepsilon^2
     -\tfrac12\psi_B\bigl((U+\varepsilon)^4-U^4-4U^3\varepsilon\bigr)
   \right]\dd y.
\]
Differentiating the quartic term in the moving frame gives the combination
\[
 F_s-\frac{\lambda_s}{\lambda}\Lambda F
 =\frac{(x_1)_s}{\lambda}F_{y_1}
       +\lambda^4 f_t\bigl(t(s),x(s)+\lambda y\bigr).
\]
Both derivatives on the right are controlled by Step~2.

The mass weight $w$ is independent of $s$ for $y_1\leq B$. On the far
right it has the form
\[
 w(s,y_1)=y_1e^{\delta_w\lambda(s)y_1},\qquad y_1\geq2B.
\]
The exponential depends on the physical distance from the soliton,
$(x-x(s))_1=\lambda(s)y_1$. Its contributions to the time and scaling
derivatives cancel in the combination
\[
 w_s-\frac{\lambda_s}{\lambda}y_1w_{y_1}
 =-\frac{\lambda_s}{\lambda}w,
 \qquad
 w_{y_1}=(1+\delta_w\lambda y_1)e^{\delta_w\lambda y_1}
 \geq\delta_w\lambda w.
\]
Along the constructed trajectories $|\lambda_s/\lambda|\lesssim s^{-1}$.
The remaining drift and the derivative of $s^p$ are therefore controlled,
after division by $s^p$, by
\[
 \frac1s\int_{y_1>2B}w\varepsilon^2\dd y
 \leq \frac1{\delta_w s\lambda}
       \int_{y_1>2B}w_{y_1}\varepsilon^2\dd y.
\]
The parameter bound $s\lambda\gtrsim s_0$ gives
$(\delta_w s\lambda)^{-1}\lesssim(\delta_w s_0)^{-1}$.
Taking $s_0$ large allows the dissipation to absorb this term.

Near the core, localized virial coercivity controls the radiation
\cite[Lemma~5.11]{BGMY}, while Step~2 bounds the tail forcing.
Together these estimates give the monotonicity inequality
\eqref{eq:monotonicity} of Proposition~\ref{prop:monotonicity}.
Under the orthogonality and smallness assumptions of that proposition,
coercivity gives
\[
 \Fcal\asymp
 \int_{\mathbb R^2}\!\bigl(\psi_B|\nabla\varepsilon|^2
                       +w\varepsilon^2\bigr)\dd y.
\]
Since $\varepsilon(s_0)=0$, integrating the monotonicity inequality
with $p=9/4$ gives the radiation bound \eqref{eq:energy-decay} used
to close the bootstrap.

For the finite power laws, $\beta=\nu/(3\nu-1)$, and
\[
 \frac{|b|}{\lambda^c}\asymp s^{c\beta-1}\longrightarrow\infty
 \qquad\text{precisely when}\qquad
 \frac12<\nu<\frac1{3-c}.
\]
Thus the bound on $|b|/\lambda^c$ used in \cite{BGMY}
(see Proposition~5.6 and the proof of Lemma~5.8 of the same paper)
already fails for these powers. For the linear polynomial weight,
Young's inequality gives, for $K>1$ and any $\eta>0$,
\[
 |b|\int_{y_1>B} y_1\varepsilon^2\dd y
 \leq \eta\int_{y_1>B}\varepsilon^2\dd y
    + C_{\eta,K}|b|^K\int_{y_1>B}y_1^K\varepsilon^2\dd y .
\]
The first term is absorbed by the dissipation for $\eta$ small. If the
moment of order $K$ were $O(1+\lambda^{-K})$, the second term would be
$O(s^{-K(1-\beta)})$, since $|b|\lesssim s^{-1}$ and $\lambda\asymp s^{-\beta}$.
An $O(s^{-4})$ remainder thus requires $K(1-\beta)\geq4$ in this estimate.
The required order diverges as $\beta\uparrow1$.

At the gKdV endpoint $\nu=\tfrac12$, Manatova retains a mass weight that is
linear on the right and adds a separate weighted $L^2$ integral of the
radiation, with a weight that grows exponentially in the physical distance
ahead of the soliton \cite[Section~IV]{Manatova2}. In the ZK functional,
the exponential multiplies the linear mass weight directly, giving a
common radiation estimate for the power laws and the logarithmically
corrected endpoint.

\medskip\noindent\emph{5. Parameter bounds and the choice of $b_0$.}
The prescribed law is $b=\lambda\varpi(x_1)$. Thus
$A=b/(\lambda\varpi(x_1))$ has target value $1$, and
$A(s_0)-1=\varsigma$. For $\tfrac12<\nu\leq1$ and for the logarithmically
corrected endpoint, the linearized parameter equation damps deviations
$A-1$. In these \emph{attracting} cases we take $\varsigma=0$.

For $\nu>1$, the linearized equation amplifies deviations $A-1$.
In this \emph{repelling} case we select $\varsigma$ by continuity.
Once the other bootstrap bounds have been improved, a
solution can leave the prescribed interval for $A-1$ only by crossing
one of its two boundaries outwards. The two endpoints of the initial
$b_0$ interval give opposite exits. By continuous dependence the sets
of initial values giving each exit are open, so they cannot cover the
interval. For at least one $b_0$ the bounds therefore hold for all
$s\geq s_0$ (Section~\ref{subsec:selection}).

\medskip\noindent\emph{6. Integration of the scale deviation and recovery of physical time.}
Convergence $A\to1$ alone would not determine the multiplicative
scale. The parameter estimates instead give integrability of the
deviation in $z$, together with integrable modulation errors.
Since the reduced equations imply
\[
 (\log\lambda+z(x_1(s)))_s
 =-\lambda\varpi(x_1(s))(A-1),
\]
the exact equations then yield
$\lambda e^{z(x_1(s))}\to\lambda_\infty>0$.

The matching residual is
\[
 \Xi=-\bigl[\kappa(h'+\varpi h)+(c-1)\varpi^2+\varpi'\bigr].
\]
For every power law, including $\nu=1$, the tail chosen in Step~1
solves the matching equation exactly, so $\Xi\equiv0$.
At the logarithmic endpoint, the inverse-distance correction is needed
because the matching error accumulates along the soliton trajectory.
Since $dz=\varpi\,dX$, keeping only the leading tail
$h=-(c-1)\varpi/\kappa$ gives
\[
 \Xi=-(2-c)\varpi',
 \qquad
 \int_0^\infty\frac{\Xi}{\varpi^2}\,dz
 =(2-c)(1-\zeta)\int_{x_0}^\infty\frac{dX}{X}
 =\infty.
\]
Adding $(2-c)(1-\zeta)/(\kappa X)$ to $h$ cancels this leading error
because $\varpi'=-(1-\zeta)\varpi/X$. The remaining error satisfies
\[
 \Xi=\frac{(2-c)(1-\zeta)}{X^2},
 \qquad
 \int_0^\infty\frac{\Xi}{\varpi^2}\,dz
 =\frac{(2-c)(1-\zeta)}{a\zeta^2x_0^\zeta}<\infty.
\]
With this integrability, the parameter estimates give a finite limit
for $\log\lambda+z$, and hence
$\lambda e^z\to\lambda_\infty\in(0,\infty)$.

Finally, $(x_1)_s=\lambda(1+o(1))$ and $dt/ds=\lambda^3$ give,
with $X=x_1(s)$,
\begin{equation}\label{eq:intro-kinematics}
 \begin{aligned}
 s-s_0&\sim\lambda_\infty^{-1}
          \int_{x_0}^{X}e^{z(v)}\,dv,\\
 T-t&\sim\lambda_\infty^2
          \int_X^\infty e^{-2z(v)}\,dv.
 \end{aligned}
\end{equation}
The second integral is finite for both choices of $z$. Since
$(e^{-2z}/\varpi)'=-(2+\varpi'/\varpi^2)e^{-2z}$, it gives the common
physical-time relation
\begin{equation}\label{eq:clock-intro}
 T-t\sim\nu\,\frac{\lambda^2}{\varpi(X)},\qquad
 \nu=\frac{A_*}{2A_*-1}\ \text{for the power laws},\qquad
 \nu=\tfrac12\ \text{at the endpoint}.
\end{equation}
Section~\ref{sec:theorems} uses this relation and the radiation bounds
to obtain the scale, center and concentration limits.

\medskip\noindent\emph{7. The trace obstruction and the sign of the initial energy.}
For $\lambda(t)\sim\ell\sqrt{T-t}$, integration of the reduced matching
equation excludes a square-integrable axis trace. Under the modulation
and tail hypotheses of Corollary~\ref{cor:square-root}, the flux identity
gives the corresponding obstruction for solutions of \eqref{eq:zk}.
Subsection~\ref{subsec:initial-energy} determines the sign of the
initial energy from the expansion
\[
 E(u_0)=E(f_0)-(P,Q)\bigl[b_0+\kappa h(x_0)\bigr]+o(\varpi_0)
 \qquad (x_0\to\infty).
\]
For fixed power-law parameters and sufficiently large $x_0$, the term
involving $b_0+\kappa h(x_0)$ gives negative energy for
$1/2<\nu\leq1$ and positive energy for $\nu>1$. At the logarithmic
endpoint, the external tail energy can contribute at leading order.
Comparing it with this term gives negative energy for $0<\zeta<1/4$
and positive energy for $1/4<\zeta<1/2$.

\subsection{Organization of the paper}
Section~\ref{sec:tail} proves persistence and Taylor estimates for
the external tail. Section~\ref{sec:decomposition} constructs the
corrected soliton decomposition and establishes the modulation and
conservation-law estimates. Section~\ref{sec:energy} proves the coercive
energy--virial estimate and the continuity of the weighted radiation norm.

Section~\ref{sec:construction} specifies the power, resonant and
endpoint laws, then propagates them through a common bootstrap argument,
including the parameter selection for $\nu>1$.
Section~\ref{sec:theorems} derives the physical-time asymptotics,
establishes the trace obstruction, and determines the sign of the
initial energy of the constructed solutions. Appendix~\ref{app:persistence}
deduces persistence of higher Sobolev regularity from the smooth local
$H^1$ flow of \cite{LinaresPastor}.

\medskip\noindent\textbf{Declaration of AI Use.}
The research presented in this paper was conducted from 2025 to 2026,
and all mathematical ideas, arguments, and computations are the sole
work of the author. During the preparation of this manuscript, the
author used ChatGPT-6 as an editorial aid for proofreading,
spellchecking, structural organization, and linguistic polishing.
After using this tool, the author reviewed and edited the content as
needed and takes full responsibility for the final manuscript.

\begingroup
\setlength{\parindent}{12pt}
\setlength{\parskip}{1.25pt plus .5pt minus .5pt}
\setlength{\abovedisplayskip}{9pt plus 2pt minus 2pt}
\setlength{\belowdisplayskip}{9pt plus 2pt minus 2pt}
\setlength{\abovedisplayshortskip}{4pt plus 1pt}
\setlength{\belowdisplayshortskip}{6pt plus 2pt minus 1pt}
\setlength{\jot}{5pt}

\section{The persistent tail on the right}\label{sec:tail}

We evolve the tail by the nonlinear flow before coupling it to the
soliton, as in \cite{MMR3,Manatova1}; its equation can then be subtracted
from the equation of the remainder.

The tail is compared with its Taylor
polynomial of order four in time, whose coefficients are explicit. One
weighted estimate of Kato type \cite{Kato83} bounds the difference, with
polynomial decay on the right. On the transverse plateau the coefficients
depend only on $x_1$; transverse derivatives of the tail therefore fall on
the difference.

Weighted persistence for generalized ZK equations is developed in
\cite{FonsecaPachon}, decay and regularity for the two-dimensional
modified ZK equation in \cite{BustamanteJimenezMunoz}, and one-sided
polynomial and exponential decay for ZK in \cite{MendezRiano}. Here the
estimates must be uniform in the position and width of the tail, with a
quantitative gain in time; we prove them directly.

\subsection{The tail}\label{subsec:tail-def}
Fix an even $\Gamma\in C_c^\infty(\R)$ and a nondecreasing
$\chi_+\in C^\infty(\R)$ such that
\[
 \Gamma=1\quad\text{on }[-2,2],\qquad
 \chi_+=0\quad\text{on }(-\infty,\tfrac18],\qquad
 \chi_+=1\quad\text{on }[\tfrac14,\infty).
\]
Given $x_0\geq1$, $\varpi_0>0$ and a real function
$h\in C^\infty([x_0/8,\infty))$, set
\begin{equation}\label{eq:tail-def}
 \xt=(\varpi_0^2x_0)^{-1/2},\qquad
 f_0(x)=\chi_+\Big(\frac{x_1}{x_0}\Big)\,h(x_1)\,\Gamma\Big(\frac{x_2}{\xt}\Big),
\end{equation}
with $f_0=0$ for $x_1<x_0/8$.

We assume that, for some $\tfrac12<\gamma\leq1$, $d\in\{0,1\}$ and constants
$\mathcal C_j$ independent of $x_0$ and $\varpi_0$,
\begin{equation}\label{eq:symbol-class}
 \begin{gathered}
 |h^{(j)}(x_1)|\leq\mathcal C_j\,\varpi_0\,x_1^{-j}
       \Big(\frac{x_0}{x_1}\Big)^{\gamma}\ell(x_1)^d,\\
 \ell(x_1)=1+\Big|\log\frac{x_1}{x_0}\Big|,
 \qquad x_1\geq\frac{x_0}8,\quad j\geq0.
 \end{gathered}
\end{equation}
To estimate the initial norms, put $x_1=x_0\xi$, $x_2=\xt\eta$.
For $j+k\leq1$, differentiating \eqref{eq:tail-def} and using
\eqref{eq:symbol-class} gives
\[
 \norm{\partial_{x_1}^{j}\partial_{x_2}^{k}f_0}_{L^2}^2
 \lesssim \varpi_0^2 x_0^{1-2j}\xt^{1-2k}
 \int_{1/8}^{\infty}\xi^{-2\gamma-2j}(1+|\log\xi|)^{2d}\dd\xi .
\]
Here $\chi_+'$ is supported in $[1/8,1/4]$ and $\Gamma$ is compactly
supported. The integral is finite since $2\gamma>1$. In particular,
\begin{equation}\label{eq:tail-norms}
 \begin{gathered}
 \norm{f_0}_{L^2}^2\leq C\varpi_0^2x_0\xt,\\
 \norm{(f_0)_{x_1}}_{L^2}^2\leq C\varpi_0^2\frac{\xt}{x_0},
 \qquad
 \norm{(f_0)_{x_2}}_{L^2}^2\leq C\varpi_0^2\frac{x_0}{\xt}.
 \end{gathered}
\end{equation}

If $\varpi_0^2x_0\leq1$, then $\xt\geq1$ and, since
$\varpi_0^2x_0\xt=(\varpi_0^2x_0)^{1/2}$,
\[
 \norm{f_0}_{H^1}^2
 \leq C\varpi_0^2x_0\xt\big(1+x_0^{-2}+\xt^{-2}\big)
 \leq C(\varpi_0^2x_0)^{1/2}.
\]
Suppose moreover that $\norm{f_0}_{L^2}^2\leq\frac12\norm Q_{L^2}^2$, and
let $f$ be the solution of \eqref{eq:zk} with $f(0)=f_0$. The sharp
Gagliardo--Nirenberg inequality \cite{Weinstein} gives
\[
 \int v^4\leq 2\,\frac{\norm v_{L^2}^2}{\norm Q_{L^2}^2}
                    \norm{\nabla v}_{L^2}^2 .
\]
By conservation of mass and energy, as long as $f$ exists,
\[
 \begin{aligned}
 \frac14\norm{\nabla f(t)}_{L^2}^2
 &\leq\frac12\Big(1-\frac{\norm{f_0}_{L^2}^2}{\norm Q_{L^2}^2}\Big)
       \norm{\nabla f(t)}_{L^2}^2\\
 &\leq E(f(t))=E(f_0)\leq\frac12\norm{\nabla f_0}_{L^2}^2 .
 \end{aligned}
\]
By the local theory \cite{LinaresPastor,RibaudVento}, $f$ is global and
\[
 \norm{f(t)}_{H^1}^2=\norm{f_0}_{L^2}^2+\norm{\nabla f(t)}_{L^2}^2
 \leq2\norm{f_0}_{H^1}^2\qquad(t\geq0).
\]
Since $\Gamma$ is even and \eqref{eq:zk} is invariant under
$x_2\mapsto-x_2$, uniqueness gives that $f(t)$ is even in $x_2$.

\medskip\noindent\textbf{Regularity.}
The data constructed in Sections~\ref{sec:tail} and~\ref{sec:construction} belong to
$H^\infty(\R^2)=\bigcap_mH^m(\R^2)$; this holds for $f_0$ by
\eqref{eq:symbol-class}. By Lemma~\ref{lem:persistence}, the solutions
belong to $C([0,T'];H^m)$ for every $m$ and every $T'$ smaller than their
lifespan. The equation then gives $C^\infty([0,T'];H^m)$ regularity.

In Sections~\ref{sec:decomposition}--\ref{sec:energy}, a smooth solution
means a solution with this regularity on every compact subinterval of its lifespan. Weights that are
unbounded in space are first replaced by the bounded weights of
Lemma~\ref{lem:kato} below.

\subsection{Persistence of the tail}\label{subsec:tail-statement}
The plateau region is
\[
 \mathcal P_0=\big\{x\in\R^2:\ x_1\geq x_0/4,\ |x_2|\leq2\xt\big\};
\]
there $f_0(x)=h(x_1)$.

\begin{proposition}[Persistence of the tail]\label{prop:tail}
Let $\tfrac12<\gamma\leq1$, $d\in\{0,1\}$, $0<\theta_0\leq1$ and $C_1>0$,
and let $h$ satisfy \eqref{eq:symbol-class}. There is $X\geq1$, depending
only on $\gamma$, $d$, $\theta_0$, $C_1$, $\mathcal C_0,\dots,\mathcal C_{20}$
and the cutoffs, such that the following holds if
\begin{equation}\label{eq:tail-hyp}
 x_0\geq X,\qquad x_0\varpi_0\geq\frac12,\qquad
 \varpi_0^2x_0\leq x_0^{-\theta_0}.
\end{equation}
The solution $f$ of \eqref{eq:zk} with $f(0)=f_0$ is global,
belongs to $C^\infty([0,\infty);H^\infty(\R^2))$, and is even in $x_2$. It satisfies
\begin{equation}\label{eq:tail-H1}
 \begin{aligned}
 \sup_{t\geq0}\norm{f(t)}_{H^1}^2
 &\leq2\norm{f_0}_{H^1}^2,\\
 \sup_{t\geq0}\big(\norm{f(t)}_{H^1}+\norm{f(t)}_{L^4}\big)
 &\leq C(\varpi_0^2x_0)^{1/4}.
 \end{aligned}
\end{equation}
Moreover, for $0\leq t\leq C_1/\varpi_0$:
\begin{enumerate}[label=(\roman*),leftmargin=*,itemsep=4pt]
\item \emph{Global bounds.} For $j+k\leq3$,
\begin{equation}\label{eq:tail-global}
 \begin{aligned}
 \norm{\partial_{x_1}^j\partial_{x_2}^kf(t)}_{L^\infty}
 &\leq C\varpi_0\,x_0^{-j}\xt^{-k},\\
 \norm{f_t(t)}_{L^\infty}&\leq C\varpi_0^3 .
 \end{aligned}
\end{equation}
\item \emph{Right half-plane.} For $x_1\geq x_0/4$, $x_2\in\R$ and $j\leq3$,
\begin{equation}\label{eq:tail-halfplane}
 |\partial_{x_1}^jf(t,x)|
 \leq C\varpi_0\,x_0^{-j}\Big(\frac{x_0}{x_1}\Big)^{\gamma+j}\ell(x_1)^d .
\end{equation}
\item \emph{Plateau.} For $x\in\mathcal P_0$,
\begin{equation}\label{eq:tail-plateau}
 \begin{aligned}
 |\partial_{x_1}^j\partial_{x_2}^kf(t,x)|
 &\leq C\varpi_0^6\,x_0^{-j}\xt^{-k}\Big(\frac{x_0}{x_1}\Big)^{5}
 &&(k\geq1,\ j+k\leq3),\\
 \big|\partial_{x_1}^j\big(f(t,x)-h(x_1)\big)\big|
 &\leq C\varpi_0^2\,x_0^{-1-j}\Big(\frac{x_0}{x_1}\Big)^{3\gamma+\frac12+j}
 &&(j\leq1).
 \end{aligned}
\end{equation}
\end{enumerate}
The constant $C$ depends only on $\gamma$, $d$, $\theta_0$, $C_1$,
$\mathcal C_0,\dots,\mathcal C_{20}$ and the cutoffs.
\end{proposition}

\begin{remark}\label{rem:tail-plateau}
For the critical gKdV tail with initial profile $c_0x^{-\theta}$ on the
right, \cite[Lemma~2.3]{MMR3} gives
$\lvert\partial_t q_0(t,x)\rvert\lesssim x^{-\theta-3}$ for $x>(t+x_0)/2$. Here $\partial_tf(0)$ contains, for
$x_1\geq x_0/4$,
\[
 -\partial_{x_1}\partial_{x_2}^2f_0
 =-\xt^{-2}h'(x_1)\,\Gamma''\Big(\frac{x_2}{\xt}\Big),
\]
which gains only one power of $x_0/x_1$. This term, and the transverse part
of every later Taylor coefficient, vanishes on $\mathcal P_0$; this is the
role of the plateau.

On $\mathcal P_0$ the first correction to $f_0$ is
\[
 -t\,\big(h'''+3h^2h'\big),
\]
which is bounded by the right-hand side of the second line of
\eqref{eq:tail-plateau}.
\end{remark}

\subsection{The Kato identity}\label{subsec:kato}
The following identity is used for the rescaled tail in this section, with
a coefficient $\delta\leq1$, and for $\eps$ in
Section~\ref{sec:energy}, with $\delta=1$.

\begin{lemma}\label{lem:kato}
\leavevmode
\begin{enumerate}[label=(\roman*),leftmargin=*,itemsep=4pt]
\item Let $0\leq\delta\leq1$, $w\in W^{3,\infty}(\R)$,
$V\in W^{1,\infty}(\R^2)$ and $v\in H^3(\R^2)$. Then, with $w=w(x_1)$,
\begin{equation}\label{eq:kato}
 \begin{aligned}
 &-2\int wv\,\partial_{x_1}\big(\delta v_{x_1x_1}+v_{x_2x_2}+Vv\big)\\
 &\qquad=-\int w'\big(3\delta v_{x_1}^2+v_{x_2}^2\big)
       +\int\big(\delta w'''+w'V-wV_{x_1}\big)v^2 .
 \end{aligned}
\end{equation}
\item Let $w\in C^3(\R)$ satisfy $w>0$ and $|w^{(k)}|\leq Cw$ for
$k=1,2,3$. For $n\geq1$ put $w_n=nw/(n+w)$. Then
\begin{equation}\label{eq:caps}
 \begin{gathered}
 w_n\leq\min(n,w),\qquad w_n\uparrow w,\\
 w_n'=\frac{n^2}{(n+w)^2}\,w',\qquad
          \frac{n^2}{(n+w)^2}\uparrow1\quad(n\to\infty),\\[2pt]
 |w_n^{(k)}|\leq C'w_n,\qquad w_n^{(k)}\longrightarrow w^{(k)}
     \quad\text{pointwise as }n\to\infty\quad(k=1,2,3),
 \end{gathered}
\end{equation}
where $C'$ depends only on $C$.
\end{enumerate}
\end{lemma}

\begin{proof}
\emph{(i)} Integrating each term by parts gives
\[
 \begin{aligned}
 -2\int wv\,v_{x_1x_1x_1}
   &=-3\int w'v_{x_1}^2+\int w'''v^2,\\
 -2\int wv\,v_{x_1x_2x_2}
   &=2\int wv_{x_2}v_{x_1x_2}=-\int w'v_{x_2}^2,\\
 -2\int wv\,(Vv)_{x_1}
   &=\int(w'V-wV_{x_1})v^2 .
 \end{aligned}
\]
Multiplying the first identity by $\delta$ and adding gives \eqref{eq:kato}.
These integrations hold first for $v\in C_c^\infty(\R^2)$ and then by
density in $H^3$, since $w\in W^{3,\infty}$ and $V\in W^{1,\infty}$.

\smallskip\noindent\emph{(ii)} Write $w_n=\phi(w)$ with $\phi(z)=nz/(n+z)$. Then
\[
 \begin{aligned}
 \phi^{(k)}(z)&=(-1)^{k-1}k!\,\frac{n^2}{(n+z)^{k+1}},\\
 z^k|\phi^{(k)}(z)|&=k!\,\phi(z)\,\frac{nz^{k-1}}{(n+z)^k}
                       \leq k!\,\phi(z)
 \qquad(z>0,\ k\geq1).
 \end{aligned}
\]
The assertions about $w_n$ and $w_n'$ in \eqref{eq:caps} follow directly.
For $k\leq3$, the chain rule writes $w_n^{(k)}$ as a sum of terms
\[
 \phi^{(m)}(w)\,w^{(k_1)}\cdots w^{(k_m)},\qquad
 k_1+\dots+k_m=k,\quad k_i\geq1,
\]
each bounded by $m!\,C^mw_n$. Finally,
\[
 \phi'(w)\uparrow1,\qquad
 |\phi^{(m)}(w)|\leq m!\,n^{1-m}\longrightarrow0\quad(m\geq2),
\]
so $w_n^{(k)}\to w^{(k)}$ pointwise.
\end{proof}

\subsection{Proof of Proposition~\ref{prop:tail}}\label{subsec:tail-proof}
Throughout the proof, $C$ denotes constants depending only on the quantities
listed in the proposition, and $X$ is increased finitely many times. By
\eqref{eq:tail-hyp},
\begin{equation}\label{eq:tail-small}
 \varpi_0\leq x_0^{-(1+\theta_0)/2}\leq x_0^{-1/2},\qquad
 \xt\geq1,\qquad
 \varpi_0^2x_0\xt=(\varpi_0^2x_0)^{1/2}\leq x_0^{-\theta_0/2}.
\end{equation}
By \eqref{eq:tail-norms},
\[
 \norm{f_0}_{L^2}^2\leq Cx_0^{-\theta_0/2}\leq\tfrac12\norm Q_{L^2}^2
 \qquad(x_0\geq X).
\]
Section~\ref{subsec:tail-def} then gives global existence,
smoothness, evenness in $x_2$ and
\[
 \sup_{t\geq0}\norm{f(t)}_{H^1}^2
 \leq 2\norm{f_0}_{H^1}^2\leq C(\varpi_0^2x_0)^{1/2}.
\]
Together with $H^1(\R^2)\hookrightarrow L^4(\R^2)$ this proves
\eqref{eq:tail-H1}.

\medskip\noindent\textbf{Step 0. Change of variables.}
Put
\[
 \mathfrak s=\varpi_0^2t,\qquad \xi=\frac{x_1}{x_0},\qquad
 \eta=\frac{x_2}{\xt},\qquad
 f(t,x)=\varpi_0\,g(\mathfrak s,\xi,\eta).
\]
Since $x_0^{-1}\xt^{-2}=\varpi_0^2$, equation \eqref{eq:zk} becomes
\begin{equation}\label{eq:tail-E}
 \begin{gathered}
 \partial_{\mathfrak s}g+\partial_\xi\big(\delta\,\partial_\xi^2g
       +\partial_\eta^2g+x_0^{-1}g^3\big)=0,\qquad
 \delta=\frac1{\varpi_0^2x_0^3}\leq\frac4{x_0}\leq1,\\
 g(0)=g_0:=\chi_+(\xi)\,\widetilde h(\xi)\,\Gamma(\eta),\qquad
 \widetilde h(\xi)=\frac{h(x_0\xi)}{\varpi_0},
\end{gathered}
\end{equation}
where we take $X\geq4$. The bound \eqref{eq:symbol-class} reads
\[
 |\widetilde h^{(j)}(\xi)|\leq\mathcal C_j\xi^{-\gamma-j}\ell^d
 \qquad(\xi\geq\frac18),
\]
where from now on $\ell=1+|\log\xi|$. Moreover
\begin{equation}\label{eq:tail-dictionary}
 \partial_{x_1}^j\partial_{x_2}^kf
 =\varpi_0\,x_0^{-j}\xt^{-k}\,\partial_\xi^j\partial_\eta^kg ,
\end{equation}
and, by \eqref{eq:tail-small}, for $x_0\geq X$,
\[
 0\leq t\leq\frac{C_1}{\varpi_0}
 \quad\Longrightarrow\quad
 0\leq\mathfrak s\leq C_1\varpi_0\leq1 .
\]

We write $\partial^\beta=\partial_\xi^{\beta_1}\partial_\eta^{\beta_2}$ and,
for a weight $w=w(\xi)>0$,
\[
 \norm v_{H^m_w}^2=\sum_{|\beta|\leq m}\int w\,(\partial^\beta v)^2
 \,\dd\xi\,\dd\eta,\qquad \norm v_{H^m}=\norm v_{H^m_1}.
\]
If $|\partial_\xi^k(w^{1/2})|\leq Cw^{1/2}$ for $0\leq k\leq2$, the
product rule gives
\[
 \sum_{|\alpha|\leq2}
 \norm{\partial^\alpha(w^{1/2}\partial^\beta v)}_{L^2}
 \leq C\sum_{|\alpha|\leq2}\norm{w^{1/2}\partial^{\alpha+\beta} v}_{L^2}.
\]
Thus $H^2(\R^2)\hookrightarrow L^\infty(\R^2)$ gives
\begin{equation}\label{eq:tail-sobolev}
 \norm{w^{1/2}\partial^\beta v}_{L^\infty}
 \leq C\norm v_{H^{|\beta|+2}_w}.
\end{equation}

\medskip\noindent\textbf{Step 1. Uniform Sobolev bound.}
We claim that
\begin{equation}\label{eq:tail-apriori}
 \sup_{0\leq\mathfrak s\leq1}\norm{g(\mathfrak s)}_{H^8}\leq C .
\end{equation}
For $|\beta|\leq8$, $v=\partial^\beta g$ solves
\[
 \begin{gathered}
 \partial_{\mathfrak s}v+\partial_\xi\big(\delta v_{\xi\xi}+v_{\eta\eta}
       +3x_0^{-1}g^2v\big)=-x_0^{-1}\partial_\xi\mathcal D_\beta,\\
 \mathcal D_\beta=\partial^\beta(g^3)-3g^2\partial^\beta g .
 \end{gathered}
\]
For $\beta\neq0$, each term of $\partial_\xi\mathcal D_\beta$ is a product of three
derivatives of $g$ of orders at most $|\beta|$ and of total order
$|\beta|+1$; two of them have order at most $(|\beta|+1)/2$, hence at most
$4$, and are bounded by $C\norm g_{H^8}$ in $L^\infty$.
For $\beta=0$, $\partial_\xi\mathcal D_0=-6g^2g_\xi$. In both cases,
\[
 \norm{\partial_\xi\mathcal D_\beta}_{L^2}\leq C\norm g_{H^8}^3.
\]
Identity \eqref{eq:kato} with $w=1$ and $V=3x_0^{-1}g^2$ gives
\[
 \begin{aligned}
 \frac{\dd}{\dd\mathfrak s}\int v^2
 &=-\frac6{x_0}\int gg_\xi v^2-\frac2{x_0}\int v\,\partial_\xi\mathcal D_\beta\\
 &\leq\frac C{x_0}\norm g_{H^8}^4 .
 \end{aligned}
\]
Summing over $|\beta|\leq8$ gives
\[
 \frac{\dd}{\dd\mathfrak s}\norm{g}_{H^8}^2
 \leq\frac{C}{x_0}\norm{g}_{H^8}^4 .
\]
As in \eqref{eq:tail-norms}, the symbol bounds and the transverse
support of $\Gamma$ give, uniformly in $x_0$ and $\varpi_0$,
\[
 \norm{g_0}_{H^8}^2\leq C\sum_{j=0}^8\int_{1/8}^\infty
 \xi^{-2\gamma-2j}\ell^{2d}\dd\xi<\infty .
\]
Enlarging $X$ so that $C\norm{g_0}_{H^8}^2/x_0\leq1/2$ for all
$x_0\geq X$, scalar comparison yields
\[
 \norm{g(\mathfrak s)}_{H^8}^2
 \leq\frac{\norm{g_0}_{H^8}^2}{1-C\mathfrak s\norm{g_0}_{H^8}^2/x_0}
 \leq2\norm{g_0}_{H^8}^2\qquad(0\leq\mathfrak s\leq1).
\]

\medskip\noindent\textbf{Step 2. Taylor coefficients.}
Differentiating \eqref{eq:tail-E} at $\mathfrak s=0$ gives
$F_i=\partial_{\mathfrak s}^i g(0)$ from the recursion
\begin{equation}\label{eq:tail-Fr}
 \begin{aligned}
 F_0&=g_0,\\
 F_{i+1}&=-\delta\,\partial_\xi^3F_i-\partial_\xi\partial_\eta^2F_i
 -x_0^{-1}\partial_\xi\!
 \sum_{i_1+i_2+i_3=i}\frac{i!}{i_1!\,i_2!\,i_3!}
                    F_{i_1}F_{i_2}F_{i_3}.
 \end{aligned}
\end{equation}
In particular, $F_i$ is a polynomial without constant term in derivatives
of $g_0$ of order at most $3i$, all evaluated at the same point. We prove,
for $0\leq i\leq5$ and $|\beta|\leq20-3i$,
\begin{equation}\label{eq:tail-coefficients}
 \begin{gathered}
 \supp F_i\subset\{\xi\geq\tfrac18\}\times\supp\Gamma,\\
 |\partial^\beta F_i|\leq C\,\xi^{-\gamma-i-\beta_1}\ell^{(2i+1)d}
 \qquad(\xi\geq\tfrac18).
 \end{gathered}
\end{equation}
The support follows from the polynomial representation.
The bound for
$F_0=\chi_+\widetilde h\Gamma$ follows from \eqref{eq:symbol-class},
since $\chi_+^{(j)}$ for $j\geq1$ is supported in $[1/8,1/4]$.

Assume the bound through order $i<5$ and let $|\beta|\leq20-3(i+1)$.
Then $|\beta|+3\leq20-3i$ in the two linear terms of \eqref{eq:tail-Fr},
and \eqref{eq:tail-coefficients} gives
\[
 \begin{aligned}
 |\partial^\beta\partial_\xi^3 F_i|
   &\leq C\xi^{-\gamma-i-3-\beta_1}\ell^{(2i+1)d},\\
 |\partial^\beta\partial_\xi\partial_\eta^2 F_i|
   &\leq C\xi^{-\gamma-i-1-\beta_1}\ell^{(2i+1)d}.
 \end{aligned}
\]

In the cubic term the three indices sum to $i$,
and $1+\beta_1$ derivatives in $\xi$ are distributed among the factors.
Thus the three decay exponents add and the logarithmic powers sum to
$(2i+3)d$. It follows that
\[
 \big|\partial^\beta\partial_\xi\big[\partial_{\mathfrak s}^i(g^3)(0)\big]\big|
 \leq C\xi^{-3\gamma-i-1-\beta_1}\ell^{(2i+3)d}.
\]
Since $\delta,x_0^{-1}\leq1$, $\xi\geq1/8$ and $\ell\geq1$, the sum of
these bounds is at most
$C\xi^{-\gamma-(i+1)-\beta_1}\ell^{(2i+3)d}$, as required.

\smallskip\indent\emph{On the transverse plateau.}
For $|\eta|<2$ the datum $g_0=\chi_+\widetilde h$ is independent of
$\eta$. If $F_0,\ldots,F_i$ are independent of $\eta$ there, then
$\partial_\xi\partial_\eta^2F_i=0$ and the two remaining terms of
\eqref{eq:tail-Fr} depend only on $\xi$. This proves the same property
for $F_{i+1}$. All positive-order $\eta$ derivatives vanish also at
$|\eta|=2$ by smoothness.

By $\delta\leq4x_0^{-1}$ and \eqref{eq:tail-coefficients}, for
$0\leq i\leq3$ and $j\leq1$,
\[
 |\partial_\xi^jF_{i+1}|
 \leq\frac C{x_0}\Big[\xi^{-\gamma-i-3-j}\ell^{(2i+1)d}
       +\xi^{-3\gamma-i-1-j}\ell^{(2i+3)d}\Big]
 \qquad(\xi\geq\tfrac18,\ |\eta|\leq2).
\]
Since $\gamma\leq1$, both exponents $\gamma+i+3$ and $3\gamma+i+1$ are at
least $3\gamma+1$. Therefore, on $\{\xi\geq\frac18,\ |\eta|\leq2\}$,
\begin{equation}\label{eq:tail-plateau-coeff}
 \begin{aligned}
 \partial_\eta F_i&=0 &&(0\leq i\leq5),\\
 |\partial_\xi^jF_i|&\leq\frac C{x_0}\,\xi^{-3\gamma-1-j}\,\ell^{(2i+1)d}
 &&(1\leq i\leq4,\ j\leq1).
 \end{aligned}
\end{equation}

\medskip\noindent\textbf{Step 3. The weighted remainder.}
Let $G$ be the Taylor polynomial of $g$ at $\mathfrak s=0$,
\[
 G(\mathfrak s)=\sum_{i=0}^4\frac{\mathfrak s^i}{i!}\,F_i.
\]
On the plateau every transverse derivative of $G$ vanishes. To obtain
the factor $\varpi_0^6\xi^{-5}$ in \eqref{eq:tail-plateau}, it suffices
to gain $\mathfrak s^5\xi^{-5}$ in $g-G$, since
$\mathfrak s\leq C_1\varpi_0$ and $f=\varpi_0 g$ in the scaled variables.
Since $G$ agrees with $g$ through degree four in $\mathfrak s$, the forcing
in the equation for $g-G$ begins with $\mathfrak s^4F_5/4!$.
For the spatial gain we use \eqref{eq:tail-sobolev} with
$w^{1/2}\asymp\xi^5$ as $\xi\to\infty$. Three pointwise derivatives
require $3+2=5$ derivatives in the weighted energy. Each application of
\eqref{eq:tail-Fr} costs at most three spatial derivatives, so estimating
$F_5$ at this level uses at most $5+3\cdot5=20$ derivatives of $g_0$.

The recursion \eqref{eq:tail-Fr} gives
\[
 \begin{aligned}
 \partial_{\mathfrak s}G+\partial_\xi\big(\delta\,\partial_\xi^2G
       +\partial_\eta^2G\big)
 &=-\frac{\mathfrak s^4}{4!}F_5
  -x_0^{-1}\partial_\xi\sum_{i=0}^4\frac{\mathfrak s^i}{i!}\,
                  \partial_{\mathfrak s}^i(g^3)(0).
 \end{aligned}
\]
The sum on the right is the part of $G^3$ of degree at most four.
Subtracting the equation for $G$ from \eqref{eq:tail-E} and factoring
$g^3-G^3=(g^2+gG+G^2)(g-G)$ gives
\begin{equation}\label{eq:tail-Z}
 \begin{gathered}
 \partial_{\mathfrak s}(g-G)+\partial_\xi\big(
       \delta\,(g-G)_{\xi\xi}+(g-G)_{\eta\eta}
       +V(g-G)\big)=S,\qquad (g-G)(0)=0,\\
 V=x_0^{-1}\big(g^2+gG+G^2\big),\\
 S=\frac{\mathfrak s^4}{4!}F_5
   -x_0^{-1}\partial_\xi
     \sum_{m=5}^{12}\mathfrak s^m
     \sum_{\substack{i_1+i_2+i_3=m\\0\leq i_1,i_2,i_3\leq4}}
       \frac{F_{i_1}F_{i_2}F_{i_3}}{i_1!\,i_2!\,i_3!}.
 \end{gathered}
\end{equation}
By \eqref{eq:tail-coefficients}, for $0\leq\mathfrak s\leq1$ and
$|\beta|\leq5$, the source $S$ vanishes outside
$\{\xi\geq\frac18\}\times\supp\Gamma$ and satisfies there
\[
 \begin{aligned}
 |\partial^\beta S|
 &\leq C\mathfrak s^4\Big[\xi^{-\gamma-5-\beta_1}
   +\sum_{m=5}^{12}\xi^{-3\gamma-m-1-\beta_1}\Big]\ell^{27d}\\
 &\leq C\mathfrak s^4\,\xi^{-\gamma-5-\beta_1}\,\ell^{27d},
 \end{aligned}
\]
the logarithmic exponents being $11d$ for $F_5$ and $(2m+3)d\leq27d$ for
the cubic terms.

\smallskip\indent\emph{The weight.} Let $\langle\xi\rangle=(1+\xi^2)^{1/2}$ and
\[
 w(\xi)=\big(\xi+\langle\xi\rangle\big)^{10}.
\]
Since $(\xi+\langle\xi\rangle)'=(\xi+\langle\xi\rangle)/\langle\xi\rangle$,
\[
 \begin{gathered}
 w'=\frac{10\,w}{\langle\xi\rangle}\geq0,\qquad
 |w^{(k)}|+|(w^{1/2})^{(k)}|w^{1/2}\leq Cw\quad(k\leq3),\\
 (2\xi)^{10}\leq w\leq(10\xi)^{10}\quad(\xi\geq\tfrac18).
 \end{gathered}
\]
Indeed, the derivatives of $w$ and of $w^{1/2}$ are $w$, respectively
$w^{1/2}$, times polynomials in $\langle\xi\rangle^{-1}$ and
$\xi\langle\xi\rangle^{-1}$.

In particular \eqref{eq:tail-sobolev} and Lemma~\ref{lem:kato}(ii) apply to
$w$, and, as $2\gamma>1$,
\begin{equation}\label{eq:tail-source}
 \begin{aligned}
 \int w\,|\partial^\beta S|^2\,\dd\xi\,\dd\eta
 &\leq C\mathfrak s^8\int_{1/8}^\infty\xi^{10}\,\xi^{-2\gamma-10}\,
       \ell^{54d}\,\dd\xi\\
 &\leq C\mathfrak s^8\qquad(|\beta|\leq5).
 \end{aligned}
\end{equation}

\smallskip\indent\emph{The weighted estimate.}
By \eqref{eq:tail-apriori}, Sobolev embedding gives
$\norm g_{W^{6,\infty}}\lesssim\norm g_{H^8}\leq C$.
The coefficient bounds \eqref{eq:tail-coefficients} give the same
estimate for $G$, hence $\norm V_{W^{6,\infty}}\leq C$. For $|\beta|\leq5$,
$v=\partial^\beta(g-G)$ solves
\[
 \partial_{\mathfrak s}v+
 \partial_\xi\big(\delta v_{\xi\xi}+v_{\eta\eta}+Vv\big)
 =\partial^\beta S-\partial_\xi\big([\partial^\beta,V](g-G)\big).
\]
For the truncated weight $w_n$ of Lemma~\ref{lem:kato}(ii),
\[
 \begin{aligned}
 [\partial^\beta,V](g-G)&=
 \sum_{0<\alpha\leq\beta}\binom\beta\alpha
 (\partial^\alpha V)\,\partial^{\beta-\alpha}(g-G),\\
 \norm{w_n^{1/2}\partial_\xi([\partial^\beta,V](g-G))}_{L^2}
 &\leq C\norm{g-G}_{H^5_{w_n}} .
 \end{aligned}
\]
Indeed, $\partial_\xi$ differentiates either factor. The factor $V$ carries
at most $|\beta|+1\leq6$ derivatives and $g-G$ at most $|\beta|\leq5$,
since $|\alpha|\geq1$.

Since $g\in C^\infty([0,1];H^\infty)$
and $F_i\in H^\infty$, $g-G\in C^1([0,1];H^8)$.
Identity \eqref{eq:kato} with $w_n$, the sign $w_n'\geq0$ and the bounds $|w_n'|+|w_n'''|\leq Cw_n$, $w_n\leq w$
give
\[
 \begin{aligned}
 \frac{\dd}{\dd\mathfrak s}\int w_nv^2
 ={}&-\int w_n'\big(3\delta v_\xi^2+v_\eta^2\big)
   +\int\big(\delta w_n'''+w_n'V-w_nV_\xi\big)v^2\\
 &+2\int w_nv\big[\partial^\beta S
       -\partial_\xi\big([\partial^\beta,V](g-G)\big)\big]\\
 \leq{}&C\int w_nv^2
  +2\Big(\int w_nv^2\Big)^{1/2}
   \Big[\Big(\int w|\partial^\beta S|^2\Big)^{1/2}
        +C\norm{g-G}_{H^5_{w_n}}\Big].
 \end{aligned}
\]
Summing over $|\beta|\leq5$ and using \eqref{eq:tail-source} gives
\[
 \frac{\dd}{\dd\mathfrak s}\norm{g-G}_{H^5_{w_n}}^2
 \leq C\norm{g-G}_{H^5_{w_n}}^2
       +C\mathfrak s^4\norm{g-G}_{H^5_{w_n}} .
\]
Since $(g-G)(0)=0$, Gronwall's inequality yields
\[
 \norm{(g-G)(\mathfrak s)}_{H^5_{w_n}}
 \leq C\int_0^{\mathfrak s} e^{C(\mathfrak s-\sigma)}\sigma^4\dd\sigma
 \leq C\mathfrak s^5\qquad(0\leq\mathfrak s\leq1).
\]
At zeros of the norm one first divides the differential inequality by
$2(\norm{g-G}_{H^5_{w_n}}^2+\epsilon)^{1/2}$ and then lets
$\epsilon\downarrow0$ after integration.

The constants are independent of $n$. Monotone convergence gives the
same bound in $H^5_w$. For $|\beta|\leq3$, \eqref{eq:tail-sobolev}
controls $w^{1/2}\partial^\beta(g-G)$ in $L^\infty$; since
$w^{1/2}\geq(2\xi)^5$ for $\xi>0$, we conclude
\begin{equation}\label{eq:tail-remainder}
 \begin{gathered}
 \norm{(g-G)(\mathfrak s)}_{H^5_w}\leq C\mathfrak s^5,\\
 |\partial^\beta(g-G)(\mathfrak s,\xi,\eta)|\leq C\mathfrak s^5\xi^{-5}
 \qquad(\xi>0,\ |\beta|\leq3,\ 0\leq\mathfrak s\leq1).
 \end{gathered}
\end{equation}

\medskip\noindent\textbf{Step 4. Return to the physical variables.}
Here $0\leq t\leq C_1/\varpi_0$, so $\mathfrak s\leq C_1\varpi_0\leq1$.

\smallskip\indent\emph{(i) Global bounds.}
By \eqref{eq:tail-apriori} and unweighted Sobolev embedding,
$\norm{\partial_\xi^j\partial_\eta^kg}_{L^\infty}\leq C$ for $j+k\leq3$.
Thus \eqref{eq:tail-dictionary} gives
\[
 \norm{\partial_{x_1}^j\partial_{x_2}^k f(t)}_{L^\infty}
 \leq C\varpi_0 x_0^{-j}\xt^{-k}.
\]
In particular, since $x_0^{-1}\xt^{-2}=\varpi_0^2$ and
$x_0^{-2}\leq4\varpi_0^2$, the equation gives
\[
 \begin{aligned}
 \norm{f_t}_{L^\infty}
 &\leq\norm{f_{x_1x_1x_1}}_{L^\infty}+\norm{f_{x_1x_2x_2}}_{L^\infty}
              +3\norm f_{L^\infty}^2\norm{f_{x_1}}_{L^\infty}\\
 &\leq C\varpi_0\big(x_0^{-3}+\varpi_0^2+\varpi_0^2x_0^{-1}\big)
 \leq C\varpi_0^3 .
 \end{aligned}
\]

\smallskip\indent\emph{(ii) Right half-plane.}
For $\xi\geq1/4$ and $j\leq3$, the bounds on $G$ and $g-G$ in
\eqref{eq:tail-coefficients} and \eqref{eq:tail-remainder} give
\[
 |\partial_\xi^jg|
 \leq C\xi^{-\gamma-j}\ell^d
      \left(1+\sum_{i=1}^4 \mathfrak s^i\xi^{-i}\ell^{2id}\right)
      +C\mathfrak s^5\xi^{-5}
 \leq C\xi^{-\gamma-j}\ell^d .
\]
Indeed, $\xi^{-i}\ell^{2id}$ is bounded for each $i\geq1$, and
$\gamma+j\leq4$. Multiplication by $\varpi_0 x_0^{-j}$ gives
\eqref{eq:tail-halfplane}.

\smallskip\indent\emph{(iii) Plateau.}
For $\xi\geq1/4$ and $|\eta|\leq2$, $g_0=\widetilde h(\xi)$ and all
$F_i$ are independent of $\eta$. If $k\geq1$ and $j+k\leq3$,
\eqref{eq:tail-remainder} gives directly
\[
 \begin{aligned}
 |\partial_{x_1}^j\partial_{x_2}^kf|
 &=\varpi_0 x_0^{-j}\xt^{-k}|\partial_\xi^j\partial_\eta^k(g-G)|\\
 &\leq C\varpi_0 x_0^{-j}\xt^{-k}\mathfrak s^5\xi^{-5}
 \leq C\varpi_0^6x_0^{-j}\xt^{-k}\xi^{-5}.
 \end{aligned}
\]

To estimate $f-h$ and its $x_1$-derivative on the plateau, write
\[
 g-\widetilde h=\sum_{i=1}^4\frac{\mathfrak s^i}{i!}F_i+(g-G).
\]
For $j\leq1$,
\eqref{eq:tail-plateau-coeff} and \eqref{eq:tail-remainder} yield
\[
 \begin{aligned}
 |\partial_\xi^j(g-\widetilde h)|
 &\leq\frac{C\mathfrak s}{x_0}\xi^{-3\gamma-1-j}\ell^{9d}
                    +C\mathfrak s^5\xi^{-5}\\
 &\leq\frac{C\varpi_0}{x_0}\xi^{-3\gamma-\frac12-j}
                    +C\varpi_0^5\xi^{-5}.
 \end{aligned}
\]
Here $\ell^{9d}\leq C\xi^{1/2}$ on $\xi\geq1/4$. Moreover,
$\varpi_0^4\leq x_0^{-2}$ by \eqref{eq:tail-small}, and
$3\gamma+\tfrac12+j\leq5$, so the last term is at most
$C\varpi_0x_0^{-1}\xi^{-3\gamma-1/2-j}$. Returning to $x_1$,
\[
 |\partial_{x_1}^j(f-h)|
 =\varpi_0 x_0^{-j}|\partial_\xi^j(g-\widetilde h)|
 \leq C\varpi_0^2x_0^{-1-j}
        \Big(\frac{x_0}{x_1}\Big)^{3\gamma+\frac12+j}.
\]
This proves \eqref{eq:tail-plateau}. \qed

\section{Decomposition around the soliton}\label{sec:decomposition}

We write $u-f$ as a modulated profile $Q_b+rR$ plus a remainder $\eps$.
The radial function $R$, with $LR=3Q^2$, absorbs the value $r$ of the
rescaled tail at the center of the soliton.

Lemma~\ref{lem:decomposition} fixes the parameters by orthogonality
conditions, Lemma~\ref{lem:eps-equation} gives the equation of $\eps$,
Lemma~\ref{lem:global-control} the bounds implied by the conservation
laws, and Lemma~\ref{lem:modulation} the modulation estimates, in
particular
\[
 b_s+cb^2+\kappa(r_s+2br)=\text{error}.
\]
The tail enters the modulation estimates only through the quantities
$q,\theta,\mathcal T_0,\mathcal T_Q$ of Section~\ref{subsec:tail-quantities}, the
decomposition through $\norm f_{L^\infty}$ and $\norm{\nabla f}_{L^\infty}$ in
\eqref{eq:frame}, and the mass and energy estimates through $d_f$; no
law is imposed on the parameters in this section.

\subsection{The linearized operator and the localized profiles}
\label{subsec:profiles}

The spectral properties and identities below are recalled from
\cite[Lemmas 3.1--3.2]{BGMY}.

\begin{lemma}[Properties of the linearized operator]
\label{lem:linearized-identities}
The operator $L=-\Delta+1-3Q^2$, with domain $H^2(\R^2)$, is
self-adjoint on $L^2(\R^2)$, and
\begin{equation}\label{eq:L-identities}
 \begin{alignedat}{2}
 \ker L&=\operatorname{span}\{Q_{y_1},Q_{y_2}\},&\qquad L\Lambda Q&=-2Q,\\
 (\Lambda Q,Q)&=0,&\qquad\Lambda^*&=-\Lambda .
 \end{alignedat}
\end{equation}
\end{lemma}

The exponential decay of $Q$ and of its derivatives, and the inversion
properties of $L$, are given in \cite[Lemmas 3.3 and 3.7--3.8]{BGMY}.
Let $\mathcal Y$ be the class of functions $g\in C^\infty(\R^2)$ such
that, for every multi-index $\beta$, there are $C_\beta,r_\beta>0$ with
\[
 |\partial^\beta g(y)|\leq C_\beta(1+|y|)^{r_\beta}e^{-|y|},
 \qquad y\in\R^2.
\]
By \cite[Lemma 3.9 and its proof]{BGMY}, \eqref{eq:P} has a unique smooth
solution $P$ which is even in $y_2$ and satisfies $P_{y_1}\in\mathcal Y$ and
$\lim_{y_1\to+\infty}P=\lim_{y_1\to+\infty}P_{y_2y_2}=0$.
It is bounded, it does not decay as $y_1\to-\infty$, and for every
multi-index $\beta$
\begin{equation}\label{eq:P-bounds}
 |\partial^\beta P(y)|\lesssim
 \begin{cases}
 e^{-3|y_2|/4}, & y_1\leq0,\\
 e^{-3|y|/4},   & y_1\geq0.
 \end{cases}
\end{equation}
Indeed, if $\beta_1\geq1$ this is contained in $P_{y_1}\in\mathcal Y$.
If $\beta=(0,k)$, the limit of $P$ at $y_1=+\infty$ gives
\[
 P(y)=-\int_{y_1}^\infty P_{y_1}(t,y_2)\dd t .
\]
Differentiating under the integral, for some $n\geq0$,
\[
 |\partial_{y_2}^kP(y)|
 \leq\int_{y_1}^{\infty}|\partial_{y_2}^kP_{y_1}(t,y_2)|\dd t
 \lesssim\int_{y_1}^{\infty}(1+|t|+|y_2|)^{n}e^{-\sqrt{t^2+y_2^2}}\dd t ,
\]
and the last integral is bounded by $C(1+|y_2|)^{n+1}e^{-|y_2|}$ for every
$y_1$, and by $C(1+|y|)^{n+1}e^{-|y|}$ if $y_1\geq0$.
In particular $P$, $\nabla P$, $\Lambda P$ and $LP$ are bounded.

Let $\chi\in C^\infty(\R)$ be nondecreasing with $\chi=0$ on
$(-\infty,-2]$ and $\chi=1$ on $[-1,\infty)$, and fix the cutoff
exponent $0<\gamma_b<1$ as in \cite[Section 4.1]{BGMY}. Set
\begin{equation}\label{eq:Qb}
 \begin{gathered}
 \chi_b(y_1)=\chi(|b|^{\gamma_b}y_1),\qquad
 P_b=\chi_bP,\qquad Q_b=Q+bP_b,\\
 \zeta_b=\chi_b+\gamma_b y_1(\chi_b)_{y_1},
 \qquad \partial_bQ_b=\zeta_bP.
 \end{gathered}
\end{equation}
The derivative $(\chi_b)_{y_1}$ is supported in
$-2|b|^{-\gamma_b}\leq y_1\leq-|b|^{-\gamma_b}$, so that
\[
 |\partial_{y_1}^j\chi_b|\lesssim|b|^{j\gamma_b},
 \qquad |y_1(\chi_b)_{y_1}|\lesssim1.
\]
With \eqref{eq:P-bounds}, the functions
$P_b$, $\nabla P_b$, $\Lambda P_b$ and $\zeta_bP$ are bounded uniformly
in $|b|\leq1$. Since $P_b$ is supported in $y_1\geq-2|b|^{-\gamma_b}$,
\begin{equation}\label{eq:global-profile}
 \norm{Q_b-Q}_{H^1}=|b|\norm{P_b}_{H^1}\lesssim|b|^{1-\gamma_b/2},
\end{equation}
and $b\mapsto Q_b\in H^1$ is continuous: at $b=0$ by
\eqref{eq:global-profile}, and at $b\neq0$ by dominated convergence, since
$P_{b'}$ and $\nabla P_{b'}$, $|b'|\geq|b|/2$, are bounded by a fixed
function of $L^2(\R^2)$.

Moreover $\chi_b-1$, $\zeta_b-1$ and
$y_1(\chi_b)_{y_1}$ vanish for $y_1\geq-|b|^{-\gamma_b}$. Hence, for every
$g$ with $|g(y)|\lesssim e^{-\delta|y|}$, $\delta>0$, and every integer
$n\geq1$,
\begin{equation}\label{eq:profile-projections}
 |(P_b-P,g)|+|((\zeta_b-1)P,g)|+|(\Lambda P_b-\Lambda P,g)|
 \lesssim e^{-\delta|b|^{-\gamma_b}/2}\lesssim|b|^n .
\end{equation}

The profile error is
\begin{equation}\label{eq:Psib}
 \Psi_b=(-\Delta Q_b+Q_b-Q_b^3)_{y_1}-b\Lambda Q_b .
\end{equation}
By \cite[Lemma 4.1]{BGMY}, for every fixed $k\geq0$ and $|b|$ small,
\begin{equation}\label{eq:Psib-bounds}
\begin{aligned}
 |\partial_{y_1}^k\Psi_b|
 &\lesssim |b|^{1+(k+1)\gamma_b}
  \mathbf1_{[-2|b|^{-\gamma_b},-|b|^{-\gamma_b}]}(y_1)e^{-|y_2|/2}\\
 &\quad+b^2\big(\mathbf1_{[-2|b|^{-\gamma_b},0]}(y_1)
                    +(1+|y_1|)e^{-|y_1|/2}\big)e^{-|y_2|/4}\\
 &\quad+|b|\mathbf1_{\{y_1\leq-|b|^{-\gamma_b}\}}
                       (1+|y|)^{C_k}e^{-|y|}.
\end{aligned}
\end{equation}
The last line contains the far-left term $b(\chi_b-1)\Lambda Q$. In
particular $|(\Psi_b,g)|\lesssim b^2$ for every $g$ as in
\eqref{eq:profile-projections}.

We also need the transverse derivatives
of $\Psi_b$ and the coefficient of $(\Psi_b,Q)$. Since
$-\Delta Q_b+Q_b-Q_b^3=bLP_b-3b^2QP_b^2-b^3P_b^3$,
\begin{equation}\label{eq:Psib-explicit}
\begin{aligned}
 \Psi_b&=b\big[(LP_b)_{y_1}-\Lambda Q\big]
       -b^2\big[\Lambda P_b+3(QP_b^2)_{y_1}\big]-b^3(P_b^3)_{y_1},\\
 (LP_b)_{y_1}-\Lambda Q&=(\chi_b-1)\Lambda Q+(\chi_b)_{y_1}LP
       -\big[2(\chi_b)_{y_1}P_{y_1}+(\chi_b)_{y_1y_1}P\big]_{y_1}.
\end{aligned}
\end{equation}
Here the second identity uses $(LP)_{y_1}=\Lambda Q$. Since $\chi_b$ does not
depend on $y_2$, two derivatives in $y_2$ do not change the powers of
$|b|$, and \eqref{eq:P-bounds} bounds $\partial_{y_2}^2$ of each term of
\eqref{eq:Psib-explicit} by a term of \eqref{eq:Psib-bounds} with $k=0$:
\[
 |\partial_{y_2}^2\Psi_b|\lesssim\text{the right side of
 \eqref{eq:Psib-bounds} with }k=0 .
\]
Here $((LP_b)_{y_1},Q)=-(P_b,LQ_{y_1})=0$ and $(\Lambda Q,Q)=0$. By
\eqref{eq:profile-projections}, the same bound for $P_b^2-P^2$, and the
projection identity \eqref{eq:c-projection},
\begin{equation}\label{eq:Psib-Q}
 \begin{aligned}
 (\Psi_b,Q)&=-b^2\big(\Lambda P+3(QP^2)_{y_1},Q\big)+O(|b|^3)\\
           &=-c\,(P,Q)\,b^2+O(|b|^3);
 \end{aligned}
\end{equation}
see also \cite[Lemma 4.4, Step 1]{BGMY}.

\begin{lemma}[The tail response $R$]\label{lem:R}
There is a unique $R\in\mathcal Y$ with
\[
 LR=3Q^2,\qquad (R,Q_{y_1})=(R,Q_{y_2})=0.
\]
It is radial and, with $S=1+R$,
\begin{equation}\label{eq:R-identities}
 L(R_{y_1})=6QQ_{y_1}S,\qquad (R,Q)=-\frac12\int Q,
\end{equation}
\begin{equation}\label{eq:mixed-cancellation}
 (\Lambda R,Q)-6\int QQ_{y_1}PS=0.
\end{equation}
\end{lemma}
\begin{proof}
The function $3Q^2$ is even in each variable, hence orthogonal to
$\ker L$. The Fredholm alternative and the decay statements of
\cite[Lemmas 3.7--3.8]{BGMY} give $R\in\mathcal Y$; by uniqueness and
the rotational invariance of $L$ and $Q^2$, $R$ is radial.
Differentiating $LR=3Q^2$,
\[
 L(R_{y_1})=(LR)_{y_1}+6QQ_{y_1}R=6QQ_{y_1}(1+R)=6QQ_{y_1}S.
\]
By $L\Lambda Q=-2Q$, the identity
$\int y\cdot\nabla(Q^3)=-2\int Q^3$ in $\R^2$, and $\int Q^3=\int Q$
(integrate $-\Delta Q+Q-Q^3=0$),
\[
 \begin{aligned}
 (R,Q)&=-\frac12(R,L\Lambda Q)=-\frac12(LR,\Lambda Q)\\
      &=-\frac32\Big(\int Q^3+\frac13\int y\cdot\nabla(Q^3)\Big)
       =-\frac12\int Q=-\kappa(P,Q).
 \end{aligned}
\]
Finally, by $(LP)_{y_1}=\Lambda Q$ and $\Lambda^*=-\Lambda$,
\[
 \begin{aligned}
 6\int QQ_{y_1}PS&=(P,L(R_{y_1}))=(LP,R_{y_1})\\
                 &=-((LP)_{y_1},R)=-(\Lambda Q,R)=(\Lambda R,Q);
 \end{aligned}
\]
there are no boundary terms, since $R\in\mathcal Y$ while $P$,
$\nabla P$ and $LP$ are bounded.
\end{proof}

\subsection{Geometric decomposition}\label{subsec:orthogonality}
Let $f$ be the tail of Section~\ref{sec:tail}; $f(t)$ is even in $x_2$.
In the whole paper $u$ denotes a solution of \eqref{eq:zk} whose datum is
even in $x_2$. Since \eqref{eq:zk} is invariant under $x_2\mapsto-x_2$,
uniqueness of the solution (Appendix~\ref{app:persistence}) shows that
$u(t)$ is even in $x_2$ for every $t$. We therefore center the soliton
on the axis $x_2=0$.

For $\la>0$, $x_1\in\R$ and $b$ small,
depending on time, let $s$ be defined by $\dd s/\dd t=\la^{-3}$ and set
\begin{equation}\label{eq:F-def}
\begin{gathered}
 y=\frac{x-(x_1,0)}{\la},\qquad
 F(s,y)=\la f\big(t,(x_1,0)+\la y\big),\qquad r=F(s,0),\\
 H=F-r,\qquad W=Q_b+rR,\qquad U=W+F,
\end{gathered}
\end{equation}
and define $\eps$ by
\begin{equation}\label{eq:decomposition}
 \la(u-f)\big(t,(x_1,0)+\la y\big)=W(s,y)+\eps(s,y).
\end{equation}
Thus $r=\la f(t,x_1,0)$ is the value of the rescaled tail at the
center and $H$ is its variation. Time arguments are suppressed in
identities at a fixed time. The parameters are fixed by the
orthogonality conditions of \cite[(4.4)]{BGMY},
\begin{equation}\label{eq:ortho}
 \begin{gathered}
 (\eps,g_k)=0\qquad(k=1,\dots,4),\\
 g_1=Q,\qquad g_2=\varphi Q_{y_2},\qquad
 g_3=\varphi\Lambda Q,\qquad g_4=\varphi Q_{y_1},
 \end{gathered}
\end{equation}
where $\varphi(y_1)=1+e^{y_1/\alpha_1}$ and $\alpha_1=1.01$. The tests
$g_k$ and their derivatives decay exponentially.

\smallskip\noindent\emph{The transverse condition.}
The functions $Q,R$ are radial, $\chi_b$ depends only on $y_1$ and $P$
is even in $y_2$; hence $W$ and $F$ are even in $y_2$, and so is $\eps$
in \eqref{eq:decomposition}, for every choice of $(\la,x_1,b)$. Since
$g_2$ is odd in $y_2$,
\[
 (\eps,g_2)=0\qquad\text{identically.}
\]
Thus the conditions $k=1,3,4$ determine $(\la,x_1,b)$, no transverse
translation parameter is needed, and all four conditions of
\cite[(4.4)]{BGMY} hold. The coercivity estimates of
\cite[Lemma 3.4(a) and Lemma 5.11]{BGMY}, which require the four
conditions, therefore apply to $\eps$ in Section~\ref{sec:energy}.

\smallskip
Let
\begin{equation}\label{eq:J0}
 J_0=\begin{pmatrix}
 (\Lambda Q,g_1)&(Q_{y_1},g_1)&-(P,g_1)\\
 (\Lambda Q,g_3)&(Q_{y_1},g_3)&-(P,g_3)\\
 (\Lambda Q,g_4)&(Q_{y_1},g_4)&-(P,g_4)
 \end{pmatrix}.
\end{equation}
Since $(\Lambda Q,Q)=(Q_{y_1},Q)=0$,
\[
 \det J_0=-(P,Q)\big[(\Lambda Q,\varphi\Lambda Q)(Q_{y_1},\varphi Q_{y_1})
 -(\Lambda Q,\varphi Q_{y_1})^2\big]<0 .
\]
Indeed, $(P,Q)>0$ by \eqref{eq:P}, and the bracket is positive by the
Cauchy--Schwarz inequality in $L^2(\varphi\dd y)$, $\Lambda Q$ and
$Q_{y_1}$ being linearly independent; see also
\cite[(3.4), Lemma 4.2]{BGMY}.

On $\R^3$ we use the norm
$|p|=|p_1|+|p_2|+|p_3|$ and the induced matrix norm.

\begin{lemma}\label{lem:decomposition}
There are $\nu_0,\varrho_0,C>0$ with the following properties. Let
$u\in C(I;H^1(\R^2))$ solve \eqref{eq:zk} on a time interval $I$, let
$f$ be the (smooth) tail of Section~\ref{sec:tail}, with $u$ and $f$
even in $x_2$.
\begin{enumerate}[label=(\roman*),leftmargin=*,itemsep=4pt]
\item Let $t\in I$, $\la^\sharp>0$ and $x_1^\sharp\in\R$ satisfy
\begin{equation}\label{eq:frame}
 \norm{\la^\sharp(u-f)\big(t,(x_1^\sharp,0)+\la^\sharp\,\cdot\,\big)-Q}_{L^2}
 +\la^\sharp\norm{f(t)}_{L^\infty}
 +(\la^\sharp)^2\norm{\nabla f(t)}_{L^\infty}\leq2\nu_0 .
\end{equation}
Then there is exactly one $(\la,x_1,b)$ with
\begin{equation}\label{eq:ball}
 \Big|\frac\la{\la^\sharp}-1\Big|+\frac{|x_1-x_1^\sharp|}{\la^\sharp}+|b|
 \leq\varrho_0
\end{equation}
such that $\eps$, defined by \eqref{eq:decomposition}, satisfies
\eqref{eq:ortho}; for it, the left side of \eqref{eq:ball} is at most
$C\nu_0\leq\varrho_0/4$.

If $\bar u$ is a second such solution
satisfying \eqref{eq:frame} at the same time $t$, with the same $f$ and
the same $(\la^\sharp,x_1^\sharp)$, then
\begin{equation}\label{eq:decomposition-Lipschitz}
 \frac{|\la-\bar\la|+|x_1-\bar x_1|}{\la^\sharp}
 +|b-\bar b|
 \leq C\norm{u(t)-\bar u(t)}_{L^2}.
\end{equation}
\item If \eqref{eq:frame} holds with $\nu_0$ in place of $2\nu_0$ for
every $t\in I$, with $\la^\sharp$ and $x_1^\sharp$ continuous on $I$,
then the parameters of \textup{(i)} are $C^1$ functions of $t\in I$
(with one-sided derivatives at the endpoints of $I$).
\end{enumerate}
\end{lemma}

\begin{proof}
\emph{Normalized equations.} Fix $t$ and put
\[
 \begin{aligned}
 v^\sharp&=\la^\sharp(u-f)\big(t,(x_1^\sharp,0)+\la^\sharp\,\cdot\,\big),\\
 F^\sharp&=\la^\sharp f\big(t,(x_1^\sharp,0)+\la^\sharp\,\cdot\,\big),
 \end{aligned}
\]
so that $\norm{v^\sharp-Q}_{L^2}+\norm{F^\sharp}_{W^{1,\infty}}\leq2\nu_0$.
For $p=(\lambda_1,\hat x_1,b)$ write $\la=\la^\sharp\lambda_1$ and
$x_1=x_1^\sharp+\la^\sharp\hat x_1$; then $|p-p_0|$, $p_0=(1,0,0)$, is the
left side of \eqref{eq:ball}, and \eqref{eq:decomposition} reads
\[
 \eps=\lambda_1 v^\sharp\big(\lambda_1\,\cdot+(\hat x_1,0)\big)-Q_b-\lambda_1 F^\sharp(\hat x_1,0)R .
\]
After the change of variables $z=\lambda_1 y+(\hat x_1,0)$, the conditions
$k=1,3,4$ of \eqref{eq:ortho} become $\mathfrak T(v^\sharp;p)=0$, where, for
$j\in\{1,3,4\}$,
\[
 \begin{aligned}
 \mathfrak T^j(v^\sharp;p)&=(v^\sharp,K_{j,p})-(Q_b,g_j)-\lambda_1 F^\sharp(\hat x_1,0)(R,g_j),\\
 K_{j,p}(z)&=\lambda_1^{-1}g_j\big(\lambda_1^{-1}(z-(\hat x_1,0))\big).
 \end{aligned}
\]
With $y=\lambda_1^{-1}(z-(\hat x_1,0))$,
\[
 \begin{aligned}
 \partial_{\lambda_1} K_{j,p}&=-\lambda_1^{-2}(\Lambda g_j)(y),&
 \partial_{\hat x_1}K_{j,p}&=-\lambda_1^{-2}(\partial_{y_1}g_j)(y),\\
 \partial_b(Q_b,g_j)&=(\zeta_bP,g_j)\qquad(b\ne0).
 \end{aligned}
\]
By \eqref{eq:global-profile}, $Q_b\to Q$ in $H^1$ as $b\to0$. The difference
quotients $(Q_b-Q)/b=P_b$ agree with $P$ on each compact set for small $|b|$.
Their local limit $P$ has a nonzero left limit and hence lies outside $L^2$.
For the scalar pairings, \eqref{eq:profile-projections} gives
\[
 \begin{aligned}
 \frac{(Q_b-Q,g_j)}{b}&=(P_b,g_j)=(P,g_j)+O(|b|),\\
 \partial_b(Q_b,g_j)&=(\zeta_bP,g_j)=(P,g_j)+O(|b|).
 \end{aligned}
\]
Thus $b\mapsto(Q_b,g_j)$ is $C^1$ through zero with derivative $(P,g_j)$ there.
The second derivatives of $K_{j,p}$ in $(\lambda_1,\hat x_1)$ are bounded
in $L^2$ for $|p-p_0|\leq\frac12$. Since $F^\sharp$ is $C^1$,
$\mathfrak T$ is $C^1$ in $p$ and affine in $v^\sharp$.

For $v^\sharp=Q$, $p=p_0$ and $F^\sharp=0$ its derivative is $J_0$, since
\[
 (Q,\Lambda g_j)=-(\Lambda Q,g_j),\qquad
 (Q,\partial_{y_1}g_j)=-(Q_{y_1},g_j).
\]
For
$|p-p_0|\leq\varrho_0\leq\frac12$,
\begin{equation}\label{eq:decomposition-Jacobian}
\begin{aligned}
 \norm{D_p\mathfrak T(v^\sharp;p)-J_0}
 &\leq C_1\big(\norm{v^\sharp-Q}_{L^2}+\norm{F^\sharp}_{W^{1,\infty}}+|p-p_0|\big),\\
 |\mathfrak T(v^\sharp;p_0)|&\leq C_1\nu_0 .
\end{aligned}
\end{equation}
Indeed, the three entries in the row indexed by $j$ of
$D_p\mathfrak T(v^\sharp;p)-J_0$ are
\[
 \begin{aligned}
 &(v^\sharp-Q,\partial_{\lambda_1} K_{j,p})+(Q,\partial_{\lambda_1} K_{j,p}-\partial_{\lambda_1} K_{j,p_0})
   -F^\sharp(\hat x_1,0)(R,g_j),\\
 &(v^\sharp-Q,\partial_{\hat x_1}K_{j,p})+(Q,\partial_{\hat x_1}K_{j,p}-\partial_{\hat x_1}K_{j,p_0})
   -\lambda_1 F^\sharp_{y_1}(\hat x_1,0)(R,g_j),\\
 &-((\zeta_b-1)P,g_j).
 \end{aligned}
\]
At $p=p_0$,
\[
 \mathfrak T^j(v^\sharp;p_0)=(v^\sharp-Q,g_j)-F^\sharp(0)(R,g_j),
\]
which gives the second bound after enlarging $C_1$.

\medskip\noindent
\emph{Contraction.} Choose $\varrho_0\leq\frac12$, then $\nu_0$, such
that
\[
 C_1\norm{J_0^{-1}}(2\nu_0+\varrho_0)\leq\tfrac12,\qquad
 8C_1\norm{J_0^{-1}}\nu_0\leq\varrho_0 .
\]
On $\bar B=\{|p-p_0|\leq\varrho_0\}$ the map
$\Theta_{v^\sharp}(p)=p-J_0^{-1}\mathfrak T(v^\sharp;p)$ satisfies
\[
 \begin{aligned}
 \norm{D_p\Theta_{v^\sharp}}&=\norm{J_0^{-1}(J_0-D_p\mathfrak T)}\leq\tfrac12,\\
 |\Theta_{v^\sharp}(p_0)-p_0|&\leq C_1\norm{J_0^{-1}}\nu_0\leq\tfrac{\varrho_0}8 .
 \end{aligned}
\]
Thus $\Theta_{v^\sharp}$ maps $\bar B$ into itself and is a contraction. Its
fixed point $p$ is the unique zero of $\mathfrak T(v^\sharp;\cdot)$ in
$\bar B$, and
\[
 |p-p_0|\leq2|\Theta_{v^\sharp}(p_0)-p_0|\leq2C_1\norm{J_0^{-1}}\nu_0
 \leq\varrho_0/4 .
\]

\medskip\noindent
\emph{Lipschitz bound.} Let $p,\bar p\in\bar B$ be the zeros
attached to $v^\sharp,\bar v^\sharp$, with the same $F^\sharp$. Then
\[
 \begin{aligned}
 |p-\bar p|
 &\leq|\Theta_{v^\sharp}(p)-\Theta_{v^\sharp}(\bar p)|
   +|\Theta_{v^\sharp}(\bar p)-\Theta_{\bar v^\sharp}(\bar p)|\\
 &\leq\tfrac12|p-\bar p|
   +\norm{J_0^{-1}}\sum_j|(v^\sharp-\bar v^\sharp,K_{j,\bar p})|.
 \end{aligned}
\]
Since
\[
 \norm{K_{j,\bar p}}_{L^2}=\norm{g_j}_{L^2},\qquad
 \norm{v^\sharp-\bar v^\sharp}_{L^2}=\norm{u(t)-\bar u(t)}_{L^2},
\]
this is \eqref{eq:decomposition-Lipschitz}.

\medskip\noindent
\emph{Regularity in time.} Fix $t_0\in I$ and freeze the frame at its
value at $t_0$. Since $u-f\in C(I;L^2)$ and $f\in C(I;W^{1,\infty})$,
the left side of \eqref{eq:frame} in the frozen frame, which is at most
$\nu_0$ at $t_0$, is at most $2\nu_0$ for $t$ near $t_0$; thus
\textup{(i)} applies in the frozen frame at these times.

For such $t$
let $v^\sharp(t)$, $F^\sharp(t)$ be defined with the frozen frame. The map
$(t,p)\mapsto\mathfrak T(v^\sharp(t);p)$ is $C^1$: $p\mapsto K_{j,p}\in H^2$ is
$C^1$, $f$ and $f_t$ are smooth, and $u-f\in C^1(I;H^{-2})$ because
\[
 \partial_t(u-f)=-\partial_{x_1}\big(\Delta(u-f)+u^3-f^3\big)
 \in C(I;H^{-2})
\]
by $H^1\hookrightarrow L^6$.

Since $D_p\mathfrak T$ is invertible on
$\bar B$, the implicit function theorem gives a $C^1$ curve of zeros
through the zero at $t_0$; for $t$ near $t_0$ it stays in $\bar B$,
hence it is the zero of \textup{(i)} in the frozen frame.

On the other hand, the zero of \textup{(i)} in the frame at time $t$ satisfies
\eqref{eq:ball} relative to the frozen frame with $\varrho_0/4+o(1)$ in
place of $\varrho_0$ as $t\to t_0$, by continuity of the frame. By
uniqueness the two zeros coincide.
\end{proof}

\begin{remark}\label{rem:decomposition-uniqueness}
Uniqueness is used in the following form. Let $(\la,x_1,b)$ be
parameters at a time $t$ for which $\eps$ satisfies \eqref{eq:ortho},
with $|b|\leq\varrho_0/2$. If a frame $(\la^\sharp,x_1^\sharp)$ satisfies
\eqref{eq:frame} at this time and
\[
 \Big|\frac\la{\la^\sharp}-1\Big|+\frac{|x_1-x_1^\sharp|}{\la^\sharp}
 \leq\frac{\varrho_0}2,
\]
then $(\la,x_1,b)$ is the triple given by
Lemma~\ref{lem:decomposition}\textup{(i)} in this frame. In particular,
this applies to the frame $(\la^\sharp,x_1^\sharp)=(\la,x_1)$ whenever
it satisfies \eqref{eq:frame}.
\end{remark}

If $\la,x_1,b$ are continuous on $I$, then $\eps\in C(I;H^1)$: indeed
$u-f\in C(I;H^1)$, translations and dilations act continuously on
$H^1$, $b\mapsto Q_b\in H^1$ is continuous by \eqref{eq:global-profile},
and $r=\la f(t,x_1,0)$ is continuous.

By
Lemma~\ref{lem:persistence} and the convention of
Section~\ref{sec:tail}, the solutions considered below are smooth:
$u,f\in C(I;H^m)$ for every $m$. This justifies the computations of the
next subsections, where the parameters are regarded as $C^1$ functions
of $s$.

\subsection{The equation of \texorpdfstring{$\eps$}{eps}}
\label{subsec:eps-equation}
Let $\la>0$, $x_1$, $b$ be $C^1$ functions of $s$, and set
\begin{equation}\label{eq:Mod}
 \Mod(s)=\left|\frac{\la_s}{\la}+b\right|
        +\left|\frac{(x_1)_s}{\la}-1\right|.
\end{equation}
The difference $u-f$ solves
\[
 \partial_t(u-f)+\partial_{x_1}\big(\Delta(u-f)+u^3-f^3\big)=0.
\]
Put
$V(s,y)=\la(u-f)\big(t,(x_1,0)+\la y\big)$, so that $u^3-f^3$ becomes
$\la^{-3}[(V+F)^3-F^3]$. Since $\dd t/\dd s=\la^3$,
\[
 V_s=\frac{\la_s}\la\Lambda V+\frac{(x_1)_s}\la V_{y_1}
 +\la^4\partial_t(u-f)\big(t,(x_1,0)+\la y\big),
\]
that is,
\begin{equation}\label{eq:u-equation}
 V_s-\frac{\la_s}\la\Lambda V-\frac{(x_1)_s}\la V_{y_1}
 +\big(\Delta V+(V+F)^3-F^3\big)_{y_1}=0 .
\end{equation}
The same computation for $F$ gives
\begin{equation}\label{eq:Fs}
 F_s=\frac{\la_s}\la\Lambda F+\frac{(x_1)_s}{\la}F_{y_1}
 +\la^4f_t\big(t,(x_1,0)+\la y\big).
\end{equation}

\begin{lemma}\label{lem:eps-equation}
Let $N(\eps)=(U+\eps)^3-U^3$,
\begin{equation}\label{eq:CW}
\begin{aligned}
 C_W={}&U^3-F^3-Q_b^3-3rQ^2S\\
 ={}&3rS(Q_b^2-Q^2)+3r^2Q_bS^2+r^3(S^3-1)\\
 &+\big[3Q_b^2+6rQ_bS+3r^2(S^2-1)\big]H+3(Q_b+rR)H^2,
\end{aligned}
\end{equation}
\begin{equation}\label{eq:GW}
 G_W=-r_sR-br\Lambda R-(C_W)_{y_1}.
\end{equation}
Then
\begin{equation}\label{eq:eps}
 \begin{aligned}
 \eps_s-\frac{\la_s}\la\Lambda\eps
  & =\big(-\Delta\eps+\eps-N(\eps)\big)_{y_1}\\
  &\quad +\Big(\frac{\la_s}{\la}+b\Big)\Lambda W+\Big(\frac{(x_1)_s}{\la}-1\Big)(W+\eps)_{y_1}
             -b_s\zeta_bP+\Psi_b+G_W .
 \end{aligned}
\end{equation}
\end{lemma}
\begin{proof}
Since $U=Q_b+rS+H$ and $F=r+H$, expanding the cubes gives the second
form of $C_W$:
\[
 U^3-Q_b^3-F^3=3Q_b^2(rS+H)+3Q_b(rS+H)^2+(rS+H)^3-(r+H)^3 .
\]
By $LR=3Q^2$ we have $-\Delta R+R=3Q^2S$. Hence
\[
 \begin{aligned}
 -\Delta W+W&=-\Delta Q_b+Q_b+3rQ^2S,\\
 -\Delta W-U^3+F^3&=(-\Delta Q_b+Q_b-Q_b^3)-W-C_W .
 \end{aligned}
\]
Inserting $V=W+\eps$ in \eqref{eq:u-equation} and using
\[
 W_s=b_s\zeta_bP+r_sR,\qquad (V+F)^3-F^3=N(\eps)+U^3-F^3,
\]
gives
\begin{align*}
 &\eps_s-\frac{\la_s}\la\Lambda\eps-\frac{(x_1)_s}\la\eps_{y_1}
  +\big(\Delta\eps+N(\eps)\big)_{y_1}\\
 &\quad=-b_s\zeta_bP-r_sR+\frac{\la_s}\la\Lambda W
   +\frac{(x_1)_s}\la W_{y_1}-\big(\Delta W+U^3-F^3\big)_{y_1}\displaybreak[1]\\
 &\quad=-b_s\zeta_bP-r_sR+\frac{\la_s}\la\Lambda W+\Big(\frac{(x_1)_s}{\la}-1\Big) W_{y_1}
   +(-\Delta Q_b+Q_b-Q_b^3)_{y_1}-(C_W)_{y_1}\\
 &\quad=-b_s\zeta_bP+\Big(\frac{\la_s}{\la}+b\Big)\Lambda W+\Big(\frac{(x_1)_s}{\la}-1\Big) W_{y_1}+\Psi_b+G_W .
\end{align*}
The last step uses \eqref{eq:Psib} and
$b\Lambda Q_b-b\Lambda W=-br\Lambda R$. Moving
$\frac{(x_1)_s}\la\eps_{y_1}=\Big(\frac{(x_1)_s}{\la}-1\Big)\eps_{y_1}+\eps_{y_1}$ and
$(\Delta\eps+N(\eps))_{y_1}$ to the right gives \eqref{eq:eps}.
\end{proof}

\subsection{Local norms and tail quantities}\label{subsec:tail-quantities}
We use the weight $\vartheta$ of \cite[(4.7)]{BGMY}, characterized up to
bounded changes by
\begin{equation}\label{eq:vartheta}
 \vartheta(y)=\Big(1-\frac1{\alpha_2^2}\Big)|y_2|+
 \begin{cases}|y_1|/\alpha_1,&y_1<-1,\\
 |y_1|/(200\alpha_1\alpha_2),&y_1\geq0,\end{cases}
 \qquad\alpha_2=1.005,
\end{equation}
with a nonnegative smooth interpolation on $[-1,0]$, and the local
norms
\begin{equation}\label{eq:M-norms}
 \M=\int\eps^2e^{-\vartheta},\qquad
 \Mt=\int(|\nabla\eps|^2+\eps^2)e^{-\vartheta}.
\end{equation}
Thus $\vartheta\geq0$, $|\nabla\vartheta|\lesssim1$ and
$\M\leq\norm\eps_{L^2}^2$.

Let $\langle y\rangle=(1+|y|^2)^{1/2}$. By
the decay of $Q$ \cite[(3.3)]{BGMY}, for every $\delta>0$ the tests and
their derivatives of order at most three are bounded by
$C_\delta\varphi(y_1)e^{-(1-\delta)|y|}$, and the choice of
$\alpha_1,\alpha_2$ gives
\[
 |y|-y_1^+/\alpha_1-\vartheta(y)\geq m|y|-C
 \qquad\text{for some }m>0,\qquad y_1^+=\max\{y_1,0\}.
\]
We fix a universal constant
$0<\iota<\min\{m/5,\sigma/8\}$, where $\sigma<\frac12$ is the weight
constant fixed in \eqref{eq:weight-constants} below; it depends only on
the constants $\tilde\delta$ and $\alpha_1$ of \cite{BGMY}, and its choice
does not involve $\iota$. Then
\begin{equation}\label{eq:test-decay}
 |\partial^\beta g_k(y)|\lesssim e^{-\vartheta(y)-4\iota\langle y\rangle},
 \qquad k=1,\dots,4,\quad|\beta|\leq3.
\end{equation}
At time $s$ the size of the profile correction and the rescaled physical
time derivative of the tail at the center are
\[
 q(s)=|b(s)|+|r(s)|,\qquad
 \theta(s)=\la(s)^4 f_t\big(t(s),x_1(s),0\big).
\]
With $H(s,y)=F(s,y)-r(s)$, measure the variation of the tail across the soliton by
\begin{equation}\label{eq:tail-quantities}
 \mathcal T_0(s)=\sum_{j+k\leq3}
 \norm{e^{-\iota\langle y\rangle}
       \partial_{y_1}^{j}\partial_{y_2}^{k} H(s,\cdot)}_{L^\infty_y}.
\end{equation}
In particular, by evaluation at $y=0$ and evenness in $y_2$,
\begin{equation}\label{eq:T0-use}
 |H(s,y)|\leq\mathcal T_0e^{\iota\langle y\rangle},\qquad
 |F_{y_1}(s,0)|\leq e^\iota\mathcal T_0,\qquad F_{y_2}(s,0)=0 .
\end{equation}

Only the part of $H$ odd in $y_1$ and even in $y_2$ pairs with
$Q^2Q_{y_1}$. The error after subtracting its linear term is
\[
 \mathcal T_Q(s)=
 \left|\int Q^2Q_{y_1}\big[H(s,y)-F_{y_1}(s,0)y_1\big]\dd y\right|.
\]
The constant and quadratic Taylor terms have zero pairing by parity.
The linear term satisfies
\[
 3\int y_1Q^2Q_{y_1}=-\int Q^3=-\int Q .
\]
Thus
\begin{equation}\label{eq:TQ-use}
 \left|3(Q^2H,Q_{y_1})+F_{y_1}(s,0)\int Q\right|=3\mathcal T_Q .
\end{equation}
Finally, differentiating $r(s)=\la f(t(s),x_1,0)$ with
$\dd t/\dd s=\la^3$ and $F_{y_1}(s,0)=\la^2 f_{x_1}(t(s),x_1,0)$ gives
\begin{equation}\label{eq:trace}
 \begin{aligned}
 r_s&=\frac{\la_s}\la r+\frac{(x_1)_s}\la F_{y_1}(s,0)+\theta\\
    &=\Big(\frac{\la_s}{\la}+b\Big)r-br+F_{y_1}(s,0)
      +\Big(\frac{(x_1)_s}{\la}-1\Big)F_{y_1}(s,0)+\theta .
 \end{aligned}
\end{equation}

\subsection{Mass and energy estimates}\label{subsec:conservation}
Recall $\alpha=\int u_0^2-\int Q^2$ and $E_0=E(u_0)$ from
\eqref{eq:kappa}. For a time interval $I$ let
\[
 d_f=\sup_{t\in I}\big(\norm{f(t)}_{H^1}+\norm{f(t)}_{L^4}\big).
\]

\begin{lemma}\label{lem:global-control}
There are $\alpha_0,C>0$ such that the following holds. Let $u$ be the
solution of \eqref{eq:zk} with datum $u_0$ on $I\ni0$, and assume that
at a time $t\in I$ the decomposition \eqref{eq:decomposition} holds with
$(\eps,Q)=0$, and
\[
 \alpha\leq\alpha_0,\qquad q+d_f\leq\alpha_0,\qquad\la\leq2.
\]
Then, at this time,
\begin{align}
 \norm\eps_{L^2}^2&\leq2\alpha+C(q+d_f),\label{eq:global-L2}\\
 \norm{\nabla\eps}_{L^2}^2
 &\leq C\big(\la^2|E_0|+q+\M+\la^{1/2}d_f\big).\label{eq:global-H1}
\end{align}
\end{lemma}
\begin{proof}
Write
\[
 \la u\big(t,(x_1,0)+\la y\big)=U+\eps,\qquad
 U-Q=(Q_b-Q)+rR+F.
\]
By scaling,
\[
 \norm F_{L^2}=\norm f_{L^2},\qquad
 \norm{\nabla F}_{L^2}=\la\norm{\nabla f}_{L^2},\qquad
 \norm F_{L^4}=\la^{1/2}\norm f_{L^4}.
\]
Using \eqref{eq:global-profile}, $(\eps,Q)=0$, $Q^2\lesssim e^{-\vartheta}$ and
\[
 |(Q,F)|\leq\norm Q_{L^{4/3}}\norm F_{L^4},\qquad
 \int Q^2F^2\leq\norm Q_{L^4}^2\norm F_{L^4}^2,
\]
we obtain
\begin{equation}\label{eq:h-bounds}
 \begin{alignedat}{2}
 \norm{U-Q}_{L^2}^2
   &\lesssim q+d_f^2,
 &\qquad \norm{\nabla(U-Q)}_{L^2}^2
   &\lesssim q+\la^2d_f^2,\\
 |(Q,U-Q+\eps)|&\lesssim q+\la^{1/2}d_f,
 & \int Q^2(U-Q+\eps)^2&\lesssim\M+q^2+\la d_f^2 .
 \end{alignedat}
\end{equation}

\smallskip\noindent\emph{Mass.}
The $L^2$ norm is invariant under the rescaling. Conservation of mass gives
$\int Q^2+\alpha=\int(U+\eps)^2$, that is,
\[
 \norm{U-Q+\eps}_{L^2}^2=\alpha-2(Q,U-Q+\eps)
 \leq\alpha+C(q+d_f),
\]
and \eqref{eq:global-L2} follows from
$\norm\eps_{L^2}^2\leq2\norm{U-Q+\eps}_{L^2}^2
 +2\norm{U-Q}_{L^2}^2$.

\smallskip\noindent\emph{Energy.}
Since $E(\la u(\la\,\cdot))=\la^2E(u)$, conservation of energy,
$E(Q)=0$ and $-\Delta Q-Q^3=-Q$ give
\[
 \begin{aligned}
 \la^2E_0=E(U+\eps)
 ={}&-(Q,U-Q+\eps)+\frac12\norm{\nabla(U-Q+\eps)}_{L^2}^2\\
 &-\frac32\int Q^2(U-Q+\eps)^2-\int Q(U-Q+\eps)^3-\frac14\int(U-Q+\eps)^4 .
 \end{aligned}
\]
The cubic term satisfies the pointwise bound
\[
 |Q(U-Q+\eps)^3|\leq\frac12\big(Q^2(U-Q+\eps)^2+(U-Q+\eps)^4\big).
\]
By the preceding mass estimate and the hypotheses $\alpha\leq\alpha_0$ and
$q+d_f\leq\alpha_0$, we have $\norm{U-Q+\eps}_{L^2}^2\leq C\alpha_0$.
Thus, for $\alpha_0$ sufficiently small, the Gagliardo--Nirenberg inequality gives
\[
 \int(U-Q+\eps)^4\leq C\norm{U-Q+\eps}_{L^2}^2\norm{\nabla(U-Q+\eps)}_{L^2}^2
             \leq\frac14\norm{\nabla(U-Q+\eps)}_{L^2}^2 .
\]
Hence, by \eqref{eq:h-bounds},
\[
 \begin{aligned}
 \norm{\nabla(U-Q+\eps)}_{L^2}^2
 &\lesssim\la^2|E_0|+|(Q,U-Q+\eps)|+\int Q^2(U-Q+\eps)^2\\
 &\lesssim\la^2|E_0|+q+\la^{1/2}d_f+\M+\la d_f^2 .
 \end{aligned}
\]
Since $\norm{\nabla\eps}_{L^2}^2\leq2\norm{\nabla(U-Q+\eps)}_{L^2}^2
 +2\norm{\nabla(U-Q)}_{L^2}^2$, $\la\leq2$ and $d_f\leq1$,
this gives \eqref{eq:global-H1}.
\end{proof}

\subsection{Modulation estimates}\label{subsec:modulation}
We shall use repeatedly the weighted Sobolev inequality
\cite[Lemma 4.3]{BGMY}: if $\vartheta_0>0$ satisfies
$|\nabla\vartheta_0|\leq K_0\vartheta_0$ for some $K_0\geq1$, then, for
$v\in H^1(\R^2)$,
\begin{equation}\label{eq:weighted-sobolev}
 \begin{aligned}
 \int v^4\vartheta_0&\leq3K_0^2\norm v_{L^2}^2\int(v^2+|\nabla v|^2)\vartheta_0,\\
 \int|v|^3\vartheta_0&\leq\sqrt3K_0\norm v_{L^2}\int(v^2+|\nabla v|^2)\vartheta_0 .
 \end{aligned}
\end{equation}

\begin{lemma}[Estimates for the modulation parameters]\label{lem:modulation}
Let $u,f$ be smooth solutions of \eqref{eq:zk}, even in $x_2$, with a
$C^1$ decomposition \eqref{eq:decomposition} satisfying
\eqref{eq:ortho} on $[s_1,s_2]$. Assume that, for a sufficiently small
universal $\hat\nu>0$,
\[
 \norm\eps_{L^2}+q+\mathcal T_0\leq\hat\nu .
\]
Then, on $[s_1,s_2]$,
\begin{align}
 \Mod(s)&\lesssim\M^{1/2}+q^2+\mathcal T_0+|\theta|+\norm\eps_{L^2}\Mt,
 \label{eq:rough}\\
 |b_s|&\lesssim\M+q^2+\mathcal T_0+|\theta|+\norm\eps_{L^2}\Mt,
 \label{eq:bs-improved}\\
 |r_s|&\lesssim(q+\mathcal T_0)\big(\M^{1/2}+\norm\eps_{L^2}\Mt\big)
 +q^2+\mathcal T_0+|\theta|.
 \label{eq:rs}
\end{align}
The projection on $Q$ satisfies
\begin{equation}\label{eq:projected}
 |b_s+cb^2+\kappa(r_s+2br)|
 \lesssim q\M^{1/2}+\M+\norm\eps_{L^2}\Mt
   +q^3+q\mathcal T_0+\mathcal T_0^2+\mathcal T_Q+|\theta|.
\end{equation}
\end{lemma}

Estimate \eqref{eq:projected} is the tail-forced version of
the estimate in \cite[Lemma 4.4]{BGMY},
\[
 |b_s+cb^2|\lesssim|b|\M^{1/2}+\M+\norm\eps_{L^2}\Mt+|b|^3 .
\]
In \eqref{eq:projected} the variation
$\mathcal T_0$ of the tail enters only quadratically or multiplied by
$q$; the terms linear in the tail are $\mathcal T_Q$ and $\theta$.

\begin{proof}
\emph{Step 1. Projected equations.}
Let $g\in\{g_1,g_3,g_4\}$. Orthogonality gives $(\eps_s,g)=0$,
and $\Lambda^*=-\Lambda$. Integrating the dispersive term by parts,
\[
 \big((-\Delta\eps+\eps-N(\eps))_{y_1},g\big)
 =-(\eps,Lg_{y_1})+\big(N(\eps)-3Q^2\eps,g_{y_1}\big).
\]
Taking the scalar product of \eqref{eq:eps} with $g$ yields
\begin{equation}\label{eq:M1}
 \begin{aligned}
 &\Big(\frac{\la_s}{\la}+b\Big)(\Lambda W,g)+\Big(\frac{(x_1)_s}{\la}-1\Big)(W_{y_1},g)-b_s(\zeta_bP,g)\\
 &\quad=(\eps,Lg_{y_1})+\frac{\la_s}{\la}(\eps,\Lambda g)+\Big(\frac{(x_1)_s}{\la}-1\Big)(\eps,g_{y_1})\\
 &\qquad-\big(N(\eps)-3Q^2\eps,g_{y_1}\big)-(\Psi_b,g)-(G_W,g).
 \end{aligned}
\end{equation}

\medskip\noindent
\emph{Step 2. Bounds on the three projections.}
The uniform bounds on $\Lambda P_b$, $\nabla P_b$ and the localized
pairings \eqref{eq:profile-projections} give
\begin{equation}\label{eq:M1-profile}
 \begin{aligned}
 (\Lambda W,g)&=(\Lambda Q,g)+O(q),\\
 (W_{y_1},g)&=(Q_{y_1},g)+O(q),\\
 (\zeta_bP,g)&=(P,g)+O(|b|^3),\\[3pt]
 (\Lambda W,Q)&=b(\Lambda P,Q)+r(\Lambda R,Q)+O(|b|^3),\\
 (W_{y_1},Q)&=O(|b|^3).
 \end{aligned}
\end{equation}
In the last two lines we used $(\Lambda Q,Q)=0$,
$(P,Q_{y_1})=(R,Q_{y_1})=0$. By \eqref{eq:test-decay}
and weighted Cauchy--Schwarz,
\begin{equation}\label{eq:M1-linear}
 |(\eps,Lg_{y_1})|+|(\eps,\Lambda g)|+|(\eps,g_{y_1})|
 \lesssim\M^{1/2},\qquad LQ_{y_1}=0 .
\end{equation}

\smallskip\indent\emph{The nonlinear term.} Use
\[
 U-Q=bP_b+rS+H,\qquad
 N(\eps)-3Q^2\eps=3(U^2-Q^2)\eps+3U\eps^2+\eps^3 .
\]
By \eqref{eq:T0-use}, $q+\mathcal T_0\leq1$ and the decay of the tests,
\[
 \begin{aligned}
 \big\|e^{\vartheta/2}(U^2-Q^2)g_{y_1}\big\|_{L^2}
     &\lesssim q+\mathcal T_0,\\
 \big\|e^{\vartheta}Ug_{y_1}\big\|_{L^\infty}
   +\big\|e^{\vartheta}g_{y_1}\big\|_{L^\infty}&\lesssim1 .
 \end{aligned}
\]
The three resulting integrals are controlled by Cauchy--Schwarz,
the definition of $\M$, and \eqref{eq:weighted-sobolev} with weight
$e^{-\vartheta}$, respectively. Thus
\begin{equation}\label{eq:M1-nonlinear}
 \big|\big(N(\eps)-3Q^2\eps,g_{y_1}\big)\big|
 \lesssim(q+\mathcal T_0)\M^{1/2}+\M+\norm\eps_{L^2}\Mt .
\end{equation}

\smallskip\indent\emph{The profile and tail terms.}
Equation~\eqref{eq:Psib-bounds} gives $|(\Psi_b,g)|\lesssim b^2$.
In \eqref{eq:CW}, every term is at least quadratic in $(b,r)$ or
contains $H$. In particular
\[
 \begin{aligned}
 |C_W|&\lesssim(q^2+\mathcal T_0)e^{2\iota\langle y\rangle},\\
 |(C_W,g_{y_1})|&\lesssim q^2+\mathcal T_0 .
 \end{aligned}
\]
Using $G_W=-r_sR-br\Lambda R-(C_W)_{y_1}$ and the trace identity
\eqref{eq:trace} gives
\begin{equation}\label{eq:rs-trace}
 \begin{aligned}
 |(G_W,g)|&\lesssim|r_s|+q^2+\mathcal T_0,\\
 |r_s|&\leq\Mod(s)\,(q+2\mathcal T_0)+q^2+2\mathcal T_0+|\theta|.
 \end{aligned}
\end{equation}

\medskip\noindent
\emph{Step 3. Estimates for the parameters.}
For $g=g_1,g_3,g_4$, the coefficient matrix in \eqref{eq:M1}
is $J_0+O(q)$ by \eqref{eq:M1-profile}. Its inverse is uniformly
bounded for $q$ small, since $J_0$ is invertible by \eqref{eq:J0}.

By \eqref{eq:M1-linear}--\eqref{eq:rs-trace},
$|\la_s/\la|\leq\Mod(s)+|b|$ and $\M^{1/2}\leq\norm\eps_{L^2}\leq1$, we obtain
\[
 \begin{aligned}
 \Mod(s)+|b_s|\leq{}&C(q+\mathcal T_0+\M^{1/2})(\Mod(s)+|b_s|)\\
 &+C\big(\M^{1/2}+q^2+\mathcal T_0+|\theta|+\norm\eps_{L^2}\Mt\big).
 \end{aligned}
\]
For $\hat\nu$ small, $q+\mathcal T_0+\M^{1/2}\leq\hat\nu$ allows us to
absorb the first term, giving \eqref{eq:rough}. Inserting it in
\eqref{eq:rs-trace} proves \eqref{eq:rs}.

\smallskip\indent For $g=Q$ the linear term $(\eps,LQ_{y_1})$ vanishes. By
\eqref{eq:M1}--\eqref{eq:rs-trace} and $(P,Q)>0$,
\[
 \begin{aligned}
 |b_s|\lesssim{}&\Mod(s)\,(q+\mathcal T_0+\M^{1/2})
 +(q+\mathcal T_0)\M^{1/2}+\M+\norm\eps_{L^2}\Mt\\
 &+q^2+\mathcal T_0+|\theta| .
 \end{aligned}
\]
Multiplying \eqref{eq:rough} by $q+\mathcal T_0+\M^{1/2}$ and using
$\mathcal T_0\M^{1/2}\leq(\mathcal T_0^2+\M)/2$ gives
\begin{equation}\label{eq:Mod-product}
 \Mod(s)\,(q+\mathcal T_0+\M^{1/2})
 \lesssim q\M^{1/2}+\M+q^3+q\mathcal T_0+\mathcal T_0^2
 +|\theta|+\norm\eps_{L^2}\Mt .
\end{equation}
Using $2q\M^{1/2}\leq q^2+\M$ and $q+\mathcal T_0\leq1$ yields
\eqref{eq:bs-improved}.

\medskip\noindent
\emph{Step 4. The leading terms in the $Q$ projection.}
By \eqref{eq:GW} and $(R,Q)=-\frac12\int Q$,
\[
 (G_W,Q)=\frac{r_s}{2}\int Q-br(\Lambda R,Q)+(C_W,Q_{y_1}).
\]
In \eqref{eq:CW}, expand $Q_b=Q+bP_b$. The terms of order $br$, $r^2$
and $H$ in the pairing are
\[
 \begin{aligned}
 (C_W,Q_{y_1})
 ={}&6br(QP_bS,Q_{y_1})+3r^2(QS^2,Q_{y_1})+3(Q^2H,Q_{y_1})\\
    &+O(q^3+q\mathcal T_0+\mathcal T_0^2).
 \end{aligned}
\]
Indeed, the remaining terms independent of $H$ have degree at least
three in $(b,r)$. The coefficient of $H$ differs from $3Q^2$ by
$O(q)$, and the coefficient of $H^2$ is bounded. Their pairings are
controlled by \eqref{eq:T0-use} and the decay of $Q_{y_1}$.

\smallskip\indent The $r^2$ term vanishes by parity. For the mixed term,
\eqref{eq:profile-projections} and \eqref{eq:mixed-cancellation} give
\[
 \begin{aligned}
 (QS^2,Q_{y_1})&=0,\\
 6br(QP_bS,Q_{y_1})
 &=6br(QPS,Q_{y_1})+O(q^3)\\
 &=br(\Lambda R,Q)+O(q^3).
 \end{aligned}
\]
Thus the mixed term cancels $-br(\Lambda R,Q)$ in $(G_W,Q)$. By
\eqref{eq:TQ-use}, the remaining linear pairing satisfies
\[
 3(Q^2H,Q_{y_1})=-F_{y_1}(s,0)\int Q+O(\mathcal T_Q).
\]
Consequently,
\[
 (G_W,Q)=\tfrac12\Big(\int Q\Big)\big(r_s-2F_{y_1}(s,0)\big)
       +O(q^3+q\mathcal T_0+\mathcal T_0^2+\mathcal T_Q).
\]

\smallskip\indent To express the center derivative in terms of $r_s$, use \eqref{eq:trace},
\[
 r_s-2F_{y_1}(s,0)=-(r_s+2br)
 +2\Big[\Big(\frac{\la_s}{\la}+b\Big)r
       +\Big(\frac{(x_1)_s}{\la}-1\Big)F_{y_1}(s,0)+\theta\Big].
\]
With $\frac12\int Q=\kappa(P,Q)$ and
$(\Psi_b,Q)=-c(P,Q)b^2+O(|b|^3)$ from \eqref{eq:Psib-Q},
the $Q$ equation \eqref{eq:M1} therefore gives
\[
 \begin{aligned}
 &(P,Q)\big[b_s+cb^2+\kappa(r_s+2br)\big]\\
 &\quad=\Big(\frac{\la_s}{\la}+b\Big)\Big[b(\Lambda P,Q)+r(\Lambda R,Q)+r\int Q\Big]
       \\
 &\qquad+\Big[\Big(\frac{(x_1)_s}{\la}-1\Big) F_{y_1}(s,0)+\theta\Big]\int Q\\
 &\qquad-\frac{\la_s}{\la}(\eps,\Lambda Q)-\Big(\frac{(x_1)_s}{\la}-1\Big)(\eps,Q_{y_1})
        +\big(N(\eps)-3Q^2\eps,Q_{y_1}\big)\\
 &\qquad+O\big(q^3+q\mathcal T_0+\mathcal T_0^2+\mathcal T_Q
                    +|b|^3(\Mod(s)+|b_s|)\big).
 \end{aligned}
\]
Using \eqref{eq:M1-linear}--\eqref{eq:M1-nonlinear}, the terms
containing $\eps$ are bounded by
\[
 C\Big[\Mod(s)\,\M^{1/2}+(q+\mathcal T_0)\M^{1/2}+\M+\norm\eps_{L^2}\Mt\Big].
\]
We now apply \eqref{eq:Mod-product} and \eqref{eq:bs-improved}, and
use $2\mathcal T_0\M^{1/2}\leq\mathcal T_0^2+\M$. Dividing by $(P,Q)>0$
gives \eqref{eq:projected}.
\end{proof}

\section{Energy estimates}\label{sec:energy}

We adapt the mixed energy--virial functional of \cite[Section 5]{BGMY}
to the background $U=Q_b+rR+F$. The linear mass weight $\phi_{1,B}$ of
\cite[Section~5.1]{BGMY} equals $y_1$ for $y_1\geq B$.
With this weight, the scaling term of \eqref{eq:eps} and the time
weight $s^p$ produce on the right the drift
\[
 \Big(\frac ps-\frac{\la_s}\la\Big)\int_{y_1>B}\phi_{1,B}\eps^2,\qquad -\frac{\la_s}\la\simeq b>0,
\]
which the dissipation $\int_{y_1>B}\phi_{1,B}'\eps^2=\int_{y_1>B}\eps^2$
does not absorb for $y_1\gg s$. We therefore use the mass weight
$w=\phi_{1,B}e^{\delta_w\la\varrho(y_1)}$ of \eqref{eq:mass-weight}, where
$\varrho$ vanishes for $y_1\leq B$ and equals $y_1$ for $y_1\geq2B$.
In the latter region the exponential depends on the physical distance
$\la y_1$ from the center, and
\[
 w_s-\frac{\la_s}\la y_1w'=-\frac{\la_s}\la w,\qquad w'\geq\delta_w\la w,
\]
so the drift is absorbed by the dissipation $\int w'\eps^2$ as soon as
$s\la$ is large and $b+\Mod(s)\ll\la$.

The hypotheses \eqref{eq:H} use the size of the tail on the core,
its global bound $\delta_F$ from \eqref{eq:deltaF}, and a forcing
bound $\mathcal S(s)$. Section~\ref{sec:construction} verifies them
along each prescribed law.

Throughout, primes on weights denote $\partial_{y_1}$, and $C(B)$ denotes a
constant depending on $B$; constants $C$ do not depend on $B$, $\delta_w$,
$\la$, $s$.

\subsection{Weights}\label{subsec:weights}
Let $\tilde\delta\in(0,1]$ be the constant of the coercivity estimate
\cite[Lemma 3.4(b), (3.5)]{BGMY}: for every $v\in H^1(\R^2)$, with the
tests $g_k$ of \eqref{eq:ortho},
\begin{equation}\label{eq:global-coercivity}
 (Lv,v)\geq\tilde\delta\norm v_{H^1}^2-\frac1{\tilde\delta}\sum_{k=1}^4(v,g_k)^2 .
\end{equation}
Let $B_0\geq1$ be such that the statements of
\cite[Lemmas 5.1--5.5, 5.10, 5.11]{BGMY} used below hold with $i=1$ for $B\geq B_0$.

Fix once and for all
\begin{equation}\label{eq:weight-constants}
 \begin{gathered}
 0<\sigma\leq\min\Big(\frac{\sqrt{\tilde\delta}}2,\frac1{2\alpha_1}\Big),\qquad
 \rho\in(\alpha_1^{-2},1),\\
 M_0\gg1\ \text{ with }\ \sigma\Big(M_0-\frac12\Big)>\frac1{\alpha_1},
 \end{gathered}
\end{equation}
and a nondecreasing $\mathfrak n\in C^\infty(\R)$ with $\mathfrak n=0$ on
$(-\infty,0]$, $\mathfrak n=1$ on $[1,\infty)$. For $B\geq B_0$ set
\[
 \begin{gathered}
 S_B(y_1)=\frac{e^{\sigma(y_1+M_0B)}}{1+e^{\sigma(y_1+M_0B)}},\qquad
 \mathfrak n_B(y_1)=\mathfrak n\Big(y_1+\frac B2+1\Big),\\
 \widetilde S_B=(1-\mathfrak n_B)S_B+\mathfrak n_B,
 \end{gathered}
\]
so that $\widetilde S_B=S_B$ for $y_1\leq-\frac B2-1$ and $\widetilde S_B=1$ for
$y_1\geq-\frac B2$. The gradient weight and the linear mass weight of
\cite[Section 5.1]{BGMY} are
\begin{equation}\label{eq:phi-psi}
 \begin{gathered}
 \psi_B=\widetilde S_B^{\,2},\\[2pt]
 \phi_{1,B}(y_1)=
 \begin{cases}
 e^{-B/(2\alpha_1)}e^{y_1/\alpha_1}
  +(1+e^{-B/(2\alpha_1)})\widetilde S_B(y_1),&y_1\leq B/2,\\[2pt]
 \text{the interpolation of \cite[Lemma 5.1]{BGMY}},&B/2\leq y_1\leq B,\\[2pt]
 y_1,&y_1\geq B.
 \end{cases}
 \end{gathered}
\end{equation}
Thus $\phi_{1,B}=1+e^{-B/(2\alpha_1)}\varphi$ on $|y_1|\leq B/2$, with the weight
$\varphi$ of \eqref{eq:ortho}, and on $[B/2,B]$, with constants independent
of $B$,
\begin{equation}\label{eq:interpolation}
 \phi_{1,B}'\asymp1,\qquad 1\leq\phi_{1,B}\leq B .
\end{equation}
Moreover
\begin{equation}\label{eq:SB-derivatives}
 S_B'=\sigma S_B(1-S_B),\qquad \frac{S_B}{1-S_B}=e^{\sigma(y_1+M_0B)},
\end{equation}
and, on $[-\frac B2-1,-\frac B2]$, by \eqref{eq:weight-constants},
\begin{equation}\label{eq:collar}
 1-\widetilde S_B+|\widetilde S_B'|\lesssim e^{-\sigma(M_0-\frac12)B}\leq e^{-B/\alpha_1}.
\end{equation}

\begin{lemma}[Estimates for the localized weights]\label{lem:weights}
For $B\geq B_0$:
\begin{enumerate}[label=(\roman*),leftmargin=*,itemsep=4pt]
\item On $\R$, the weights satisfy
\[
 0<\psi_B\leq\phi_{1,B},\qquad \psi_B'\geq0,\qquad
 0<\phi_{1,B}'\lesssim\phi_{1,B}.
\]
Moreover, $\psi_B=1$ and $\phi_{1,B}\geq1$ on $y_1\geq-B/2$.
\item The higher derivatives of $\phi_{1,B}$ satisfy, on $\R$,
\[
 \phi_{1,B}'''\leq\rho\,\phi_{1,B}',\qquad
 |\phi_{1,B}''|+|\phi_{1,B}'''|\lesssim\phi_{1,B}' .
\]
\item The derivative of $\psi_B$ satisfies, on $\R$,
\[
 \psi_B'\lesssim\min(\psi_B,\phi_{1,B}'),\qquad
 |y_1|\psi_B'\lesssim B\phi_{1,B}'.
\]
On $y_1<-B/2$, with
$R_{\psi_B}=(2\psi_B''\psi_B-(\psi_B')^2)/(4\psi_B)$, one has
\[
 |\psi_B'''|\leq\tfrac12\phi_{1,B}'+\psi_B',\qquad
 |R_{\psi_B}|\leq\sigma^2\psi_B .
\]
\item $\psi_B\leq C(B)\phi_{1,B}'$ on $\R$, $\phi_{1,B}\leq C(B)\phi_{1,B}'$ on
$y_1\leq B$, and, with $\vartheta$ of \eqref{eq:vartheta},
\begin{equation}\label{eq:vartheta-vs-weights}
 e^{-\vartheta}\lesssim e^{\frac B{2\alpha_1}}\phi_{1,B}',\qquad
 e^{-\vartheta}\lesssim\psi_B\qquad\text{on }\R.
\end{equation}
\item On $y_1\leq-B/2$, with
$A_B=1+e^{-B/(2\alpha_1)}\varphi-\phi_{1,B}$ (so that $A_B=0$ on $|y_1|\leq B/2$),
\begin{equation}\label{eq:left-ratios}
 \begin{aligned}
 \frac{(1-\psi_B)^2+(\psi_B')^2+A_B^2}{\phi_{1,B}'}
     &\lesssim e^{-\sigma(y_1+M_0B)},\\
 \frac{\psi_B^2+\phi_{1,B}^2}{\phi_{1,B}'}
     &\lesssim e^{\sigma(y_1+M_0B)} .
 \end{aligned}
\end{equation}
\end{enumerate}
\end{lemma}
\begin{proof}
(i)--(iv) are \cite[Lemmas 5.1--5.5]{BGMY}; on $[B/2,B]$ the second bound
of (iv) is \eqref{eq:interpolation}.

For (v), let first $y_1\leq-\frac B2-1$.
Then $\widetilde S_B=S_B$,
\[
 1-\psi_B=(1-S_B)(1+S_B),\qquad A_B=\big(1+e^{-\frac B{2\alpha_1}}\big)(1-S_B),\qquad
 \psi_B'=2S_BS_B',
\]
$\phi_{1,B}'\geq S_B'$ and $\phi_{1,B}'\geq\alpha_1^{-1}e^{-B/(2\alpha_1)}e^{y_1/\alpha_1}$. By
\eqref{eq:SB-derivatives},
\[
\begin{gathered}
 \frac{(1-\psi_B)^2+A_B^2}{\phi_{1,B}'}\leq\frac{8(1-S_B)}{\sigma S_B},\qquad
 \frac{(\psi_B')^2}{\phi_{1,B}'}\leq4S_B^2S_B'\leq\frac{4\sigma(1-S_B)}{S_B},\\
 \frac{\psi_B^2}{\phi_{1,B}'}\leq\frac{S_B^3}{\sigma(1-S_B)}\leq\frac{S_B}{\sigma(1-S_B)},
\end{gathered}
\]
and, since
$\sigma<1/\alpha_1$,
\[
 \frac{\phi_{1,B}^2}{\phi_{1,B}'}\leq2\alpha_1e^{-\frac B{2\alpha_1}}e^{\frac{y_1}{\alpha_1}}+\frac{8S_B^2}{S_B'}
 \lesssim e^{\sigma y_1}+\frac{S_B}{1-S_B}\lesssim e^{\sigma(y_1+M_0B)}.
\]
On $[-\frac B2-1,-\frac B2]$ we have $\phi_{1,B}'\gtrsim e^{-B/\alpha_1}$,
$\psi_B+\phi_{1,B}\lesssim1$, and by \eqref{eq:collar} and \eqref{eq:weight-constants}
the two ratios are bounded by
\[
 \begin{aligned}
 Ce^{-2\sigma(M_0-\frac12)B+B/\alpha_1}
     &\leq Ce^{-\sigma(M_0-\frac12)B}\lesssim e^{-\sigma(y_1+M_0B)},\\
 Ce^{B/\alpha_1}
     &\leq Ce^{\sigma(M_0-\frac12)B}\lesssim e^{\sigma(y_1+M_0B)}.
 \end{aligned}\qedhere
\]
\end{proof}

\subsection{The mass weight}\label{subsec:mass-weight}
Let
\begin{equation}\label{eq:mass-weight}
 \begin{gathered}
 \varrho(y_1)=y_1\,\mathfrak n\Big(\frac{y_1}B-1\Big),\qquad
 w(s,y_1)=\phi_{1,B}(y_1)e^{\delta_w\la(s)\varrho(y_1)},\\
 0<\delta_w\leq\tfrac1{16},\qquad 0<\la\leq2 .
 \end{gathered}
\end{equation}
Thus $\varrho=0$ on $y_1\leq B$, $\varrho=y_1$ on $y_1\geq2B$, and
\begin{equation}\label{eq:yfrak}
 \begin{gathered}
 0\leq\varrho\leq y_1^+,\qquad 0\leq\varrho'\leq C,\qquad
 |\varrho''|\leq\frac CB,\qquad |\varrho'''|\leq\frac C{B^2},\\
 0\leq y_1\varrho'-\varrho\leq CB\,\mathbf 1_{[B,2B]} .
 \end{gathered}
\end{equation}
Hence $w=\phi_{1,B}$ on $y_1\leq B$, and
$w=y_1e^{\delta_w\la y_1}=y_1e^{\delta_w(x-x(s))_1}$ on
$y_1\geq2B$, where $(x-x(s))_1=\la y_1$.

\begin{lemma}[Estimates for the outer weight]\label{lem:weight-w}
There are $B_1\geq B_0$ and $\delta_1\in(0,\frac1{16}]$ such that, for
$B\geq B_1$, $0<\delta_w\leq\delta_1$ and $0<\la\leq2$:
\begin{enumerate}[label=(\roman*),leftmargin=*,itemsep=4pt]
\item On $\R$ one has $w\geq\phi_{1,B}\geq\psi_B$ and $\phi_{1,B}'\leq w'\leq Cw$.
On the right,
\[
 \begin{aligned}
 w'&\geq w/y_1\geq1,\qquad w\leq y_1e^{y_1/8}
       &&(y_1\geq B),\\
 w'&\geq\delta_w\la w &&(y_1\geq2B).
 \end{aligned}
\]
\item $|w''|+|w'''|\leq Cw'$ and $w'-w'''\geq\frac{1-\rho}2w'$ on $\R$.
\item
\begin{equation}\label{eq:drift}
 \begin{aligned}
 w_s-\frac{\la_s}\la y_1w'
 &=-\frac{\la_s}\la
   \Big[\frac{y_1\phi_{1,B}'}{\phi_{1,B}}+\delta_w\la(y_1\varrho'-\varrho)\Big]w\\
 &=\begin{cases}
 -\dfrac{\la_s}\la y_1\phi_{1,B}',&y_1\leq B,\\[2pt]
 -\dfrac{\la_s}\la w,&y_1\geq2B .
 \end{cases}
 \end{aligned}
\end{equation}
and $|w_s-\frac{\la_s}\la y_1w'|\leq 2B|\frac{\la_s}\la|w'$ on $[B,2B]$.
\end{enumerate}
\end{lemma}
\begin{proof}
On $y_1\leq B$, $w=\phi_{1,B}$ and the claims are Lemma~\ref{lem:weights}(i)--(ii).
For $y_1\geq B$ we have $w=y_1e^{\delta_w\la\varrho}$ and
\[
 w'=e^{\delta_w\la\varrho}+\delta_w\la\varrho' w
 \geq e^{\delta_w\la\varrho}=w/y_1\geq1 .
\]
Also $w'/w\leq 1/B+C\delta_w\la$ and
$\delta_w\la\varrho\leq y_1/8$. On $y_1\geq2B$, $\varrho'=1$, so $w'\geq\delta_w\la w$.
This proves (i).

On $[B,2B]$, use $w\leq2Bw'$ and \eqref{eq:yfrak}. Differentiating
the formula for $w'$ gives
\[
 \begin{aligned}
 |w''|&\leq C\delta_w\la\big(w'+B^{-1}w\big)
          \leq C\delta_w\la w',\\
 |w'''|&\leq C\delta_w\la\big(|w''|+(B^{-1}+\delta_w\la)w'+B^{-2}w\big)
          \leq C\delta_w\la(B^{-1}+\delta_w\la)w'.
 \end{aligned}
\]
On $y_1\geq2B$, direct differentiation of $y_1e^{\delta_w\la y_1}$ gives
\[
 \frac{w''}{w'}=\delta_w\la\,\frac{2+\delta_w\la y_1}{1+\delta_w\la y_1},
 \qquad
 \frac{w'''}{w'}=(\delta_w\la)^2\frac{3+\delta_w\la y_1}{1+\delta_w\la y_1}.
\]
Since $\la\leq2$, choosing $\delta_1$ sufficiently small gives
$|w'''|\leq\rho w'$ throughout $y_1\geq B$. This proves (ii).

For (iii), differentiation at fixed $y_1$ gives
\[
 w_s=\frac{\la_s}\la\,\delta_w\la\varrho\,w,\qquad
 y_1w'=\Big(\frac{y_1\phi_{1,B}'}{\phi_{1,B}}+\delta_w\la y_1\varrho'\Big)w .
\]
On $y_1\geq B$ the ratio $y_1\phi_{1,B}'/\phi_{1,B}$ equals one.
For $y_1\geq2B$ the exponential terms cancel, giving \eqref{eq:drift}.
On $[B,2B]$, \eqref{eq:yfrak} gives
\[
 0\leq\big[1+\delta_w\la(y_1\varrho'-\varrho)\big]w
 \leq (1+\delta_w\la y_1\varrho')w=y_1w'\leq2Bw'.\qedhere
\]
\end{proof}

\subsection{Norms and pairings}\label{subsec:norms}
The squared energy norm, the dissipation and the norm of a source are
\begin{equation}\label{eq:N-norms}
 \N=\int\big(|\nabla\eps|^2\psi_B+\eps^2w\big),\qquad
 \Nt=\int\big(|\nabla\eps|^2+\eps^2\big)w',
\end{equation}
\begin{equation}\label{eq:Y-norm}
 \norm G_Y^2=\int w_Y\,\big(G^2+G_{y_1}^2+|\Delta G|^2\big),\qquad
 w_Y(y_1)=
 \begin{cases}e^{\sigma y_1},&y_1<0,\\ e^{y_1/2},&y_1\geq0.\end{cases}
\end{equation}
By \eqref{eq:vartheta-vs-weights} and Lemma~\ref{lem:weight-w}(i), the
localized norms \eqref{eq:M-norms} satisfy
\begin{equation}\label{eq:M-vs-N}
 \begin{aligned}
 \M&\leq\Mt\leq C\N,
 & \M&\leq Ce^{\frac B{2\alpha_1}}\!\int w'\eps^2,\\
 \Mt&\leq Ce^{\frac B{2\alpha_1}}\Nt,
 & \int w'\eps^2&\leq\min\{\Nt,C\N\} .
 \end{aligned}
\end{equation}
The weights enter the pairings only through the bound
\begin{equation}\label{eq:weight-ratio}
 \frac{\psi_B^2+(\psi_B')^2+w^2}{w'}\leq C(B)\,w_Y\qquad\text{on }\R .
\end{equation}
Indeed, on $y_1\leq-B/2$ use \eqref{eq:left-ratios} and
$\psi_B'\lesssim\psi_B$. On $[-B/2,B]$, the numerator is at most $C(B)$
and $w'=\phi_{1,B}'\geq c(B)>0$. On $y_1\geq B$, we have $\psi_B=1$,
$\psi_B'=0$, $w'\geq1$, and
\[
 \frac{w^2}{w'}\leq y_1 w\leq y_1^2e^{y_1/8}
 \leq Ce^{y_1/2}.
\]

We write $N(\eps)=(U+\eps)^3-U^3=3U^2\eps+3U\eps^2+\eps^3$ and
\begin{equation}\label{eq:J-def}
 \Jcal(\eps)=-\nabla\cdot(\psi_B\nabla\eps)+w\eps-\psi_BN(\eps) .
\end{equation}
We shall use repeatedly the weighted Sobolev inequality
\eqref{eq:weighted-sobolev} with $\vartheta_0=w'$, admissible by
Lemma~\ref{lem:weight-w}(ii): if $\norm\eps_{L^2}\leq1$,
\begin{equation}\label{eq:sobolev-w}
 \int w'\big(|\eps|^3+\eps^4\big)\leq C\norm\eps_{L^2}\Nt .
\end{equation}
By \cite[Lemma 3.3]{BGMY} and $\alpha_2>1$,
\begin{equation}\label{eq:Q-decay}
 \begin{gathered}
 \sum_{|\beta|\leq2}|\partial^\beta g(y)|\lesssim e^{-|y|/\alpha_2}
 \qquad(g\in\{Q,\Lambda Q,Q_{y_1}\}),\\
 \int_\R e^{-2a|y|}\dd y_2\leq\big(2|y_1|+a^{-1}\big)e^{-2a|y_1|}
 \qquad(a>0).
 \end{gathered}
\end{equation}

\begin{lemma}\label{lem:pairing}
Let $\eps\in H^2(\R^2)$ with $\Nt<\infty$ and $\norm\eps_{L^2}\leq1$, and let
$\norm U_{L^\infty}\leq C$.
\begin{enumerate}[label=(\roman*),leftmargin=*,itemsep=4pt]
\item For every smooth $G$ with $\norm G_Y+\norm G_{L^\infty}<\infty$,
\begin{gather}
 \int G\,\Jcal(\eps)=\int\eps\big[-\psi_B\Delta G-\psi_B'G_{y_1}+wG\big]-\int\psi_BGN(\eps),
 \label{eq:pairing-id}\\
 \Big|\int G\,\Jcal(\eps)\Big|\leq C(B)\big(\norm G_Y\Nt^{1/2}+\norm G_{L^\infty}\Nt\big).
 \label{eq:pairing-G}
\end{gather}
\item If $\eps$ satisfies \eqref{eq:ortho} and $g\in\{\Lambda Q,Q_{y_1}\}$, then
\begin{equation}\label{eq:pairing-Q}
 \Big|\int g\,\Jcal(\eps)\Big|\leq CB^2e^{-\frac B{2\alpha_2}}\Nt^{1/2}
 +C(B)\big(\norm{U^2-Q^2}_{L^\infty}\Nt^{1/2}+\Nt\big).
\end{equation}
\end{enumerate}
\end{lemma}
\begin{proof}
(i) Since the weights depend on $y_1$ only, $-\int G\nabla\cdot(\psi_B\nabla\eps)
=-\int\eps\,\nabla\cdot(\psi_B\nabla G)$, which is \eqref{eq:pairing-id}. By the
Cauchy--Schwarz inequality and \eqref{eq:weight-ratio},
\[
\begin{aligned}
 &\Big|\int\eps\big[-\psi_B\Delta G-\psi_B'G_{y_1}+wG-3\psi_BU^2G\big]\Big|\\
 &\qquad\leq C\Big(\int w'\eps^2\Big)^{1/2}
 \Big(\int\frac{\psi_B^2(|\Delta G|^2+G^2)+(\psi_B')^2G_{y_1}^2+w^2G^2}{w'}\Big)^{1/2}\\
 &\qquad\leq C(B)\norm G_Y\Nt^{1/2} .
\end{aligned}
\]
By Lemma~\ref{lem:weights}(iv), $\psi_B\leq C(B)w'$, so \eqref{eq:sobolev-w} gives
$\int\psi_B|G|(3|U|\eps^2+|\eps|^3)\leq C(B)\norm G_{L^\infty}\Nt$.

(ii) By \eqref{eq:L-identities}, $Lg\in\operatorname{span}\{Q\}$; hence
$(\eps,Lg)=0$ and $(\eps,\varphi g)=0$ by \eqref{eq:ortho}. Subtracting
$(\eps,-\Delta g+g-3Q^2g)$ and
$e^{-B/(2\alpha_1)}(\eps,\varphi g)$ from \eqref{eq:pairing-id} and using
$A_B=1+e^{-B/(2\alpha_1)}\varphi-\phi_{1,B}$, we obtain
\begin{equation}\label{eq:pairing-cancel}
\begin{aligned}
 \int g\,\Jcal(\eps)={}&\int\eps\Big[(1-\psi_B)(\Delta g+3Q^2g)
 -\psi_B'g_{y_1}-(A_B+\phi_{1,B}-w)g\Big]\\
 &-3\int\psi_B(U^2-Q^2)g\,\eps-\int\psi_Bg\big(3U\eps^2+\eps^3\big).
\end{aligned}
\end{equation}
Here $w=\phi_{1,B}$ on $y_1\leq B$; in particular the first bracket vanishes
on $|y_1|\leq B/2$. On $y_1<-B/2$, \eqref{eq:left-ratios}, \eqref{eq:Q-decay} and
$\sigma<1/\alpha_2$ give
\[
 \begin{aligned}
 &\int_{y_1<-B/2}
 \frac{\big[(1-\psi_B)(\Delta g+3Q^2g)-\psi_B'g_{y_1}-A_Bg\big]^2}{\phi_{1,B}'}\,\dd y\\
 &\qquad\lesssim e^{-\sigma M_0B}\int_{B/2}^\infty(1+t)e^{(\sigma-2/\alpha_2)t}\dd t\\
 &\qquad\lesssim Be^{-\sigma(M_0-\frac12)B-B/\alpha_2}\leq Be^{-B/\alpha_2}.
 \end{aligned}
\]
On $y_1>B/2$, $|A_B+\phi_{1,B}-w|\leq3+e^{(y_1-B/2)/\alpha_1}+w$, where $w\leq B$ on
$[B/2,B]$ and $w\leq y_1e^{y_1/8}$ on $y_1\geq B$, and $w'\gtrsim1$.
Since $\frac1{\alpha_1}<\frac1{\alpha_2}$ and $\frac14<\frac1{\alpha_2}$,
\[
\begin{aligned}
 \int_{y_1>\frac B2}\frac{(A_B+\phi_{1,B}-w)^2g^2}{w'}
 &\lesssim\int_{B/2}^\infty(1+t)\Big[B^2+e^{\frac2{\alpha_1}(t-\frac B2)}\Big]e^{-\frac{2t}{\alpha_2}}\dd t
\\
 &\quad +\int_B^\infty(1+t)\,t^2e^{\frac t4-\frac{2t}{\alpha_2}}\dd t\\
 &\lesssim B^3e^{-\frac B{\alpha_2}} .
\end{aligned}
\]
Thus the first integral in \eqref{eq:pairing-cancel} is bounded by
$CB^2e^{-B/(2\alpha_2)}(\int w'\eps^2)^{1/2}$. The second is bounded by
$C(B)\norm{U^2-Q^2}_{L^\infty}\Nt^{1/2}$, by \eqref{eq:weight-ratio} and
$\int w_Y\,g^2<\infty$, and the third by $C(B)\Nt$ as in (i).
\end{proof}

\subsection{Profiles, source and modulation coefficients}\label{subsec:energy-inputs}
\begin{lemma}\label{lem:profile-Y}
There is $b^*>0$ such that, for $|b|\leq b^*$,
\begin{equation}\label{eq:profile-Y}
\begin{gathered}
 \norm G_Y+\norm G_{L^\infty}\leq C\quad\text{for }
 G\in\big\{\zeta_bP,\ \Lambda(\chi_bP),\ \partial_{y_1}(\chi_bP),\ R,\ \Lambda R,\ R_{y_1}\big\},\\
 \norm{\Psi_b}_Y\leq Cb^2,\qquad\norm{\Psi_b}_{L^\infty}\leq C|b|^{1+\gamma_b}.
\end{gathered}
\end{equation}
\end{lemma}
\begin{proof}
The derivatives of the cutoff are supported in
$[-2|b|^{-\gamma_b},-|b|^{-\gamma_b}]$, where
$|\partial_{y_1}^j\chi_b|+|y_1\partial_{y_1}^{j+1}\chi_b|\leq C_j$. With \eqref{eq:P-bounds},
$P_{y_1}\in\mathcal Y$ (which bounds $y_1\partial^\beta P_{y_1}$) and $R\in\mathcal Y$, this
gives, for the six functions $G$, uniformly in $b$,
\[
 \sum_{|\beta|\leq2}|\partial^\beta G(y)|\lesssim
 \begin{cases}e^{-|y_2|/2},&y_1<0,\\ e^{-|y|/2},&y_1\geq0,\end{cases}
\]
in particular $\norm G_{L^\infty}\leq C$, and therefore
\[
 \norm G_Y^2\lesssim\int_{y_1<0}e^{\sigma y_1}e^{-|y_2|}\dd y
 +\int_{y_1\geq0}e^{\frac{y_1}2}e^{-|y|}\dd y\leq C .
\]
The integral over $y_1<0$ does not see the length of the cutoff interval.
For $\Psi_b$ we apply \eqref{eq:Psib-bounds}, \eqref{eq:Psib-explicit} to $\Psi_b$,
$\partial_{y_1}\Psi_b$, $\partial_{y_1}^2\Psi_b$ and $\partial_{y_2}^2\Psi_b$:
\[
\begin{aligned}
 \norm{\Psi_b}_Y^2
 &\lesssim (|b|^{2+2\gamma_b}+b^2)\int_{-\infty}^{-|b|^{-\gamma_b}}e^{\sigma y_1}\dd y_1
 +b^4\Big[\int_{-\infty}^0 e^{\sigma y_1}\dd y_1
           +\int_0^\infty(1+y_1)^2e^{-y_1/2}\dd y_1\Big]\\
 &\lesssim b^2e^{-\sigma|b|^{-\gamma_b}}+b^4\lesssim b^4,
\end{aligned}
\]
and $\norm{\Psi_b}_{L^\infty}\lesssim|b|^{1+\gamma_b}+b^2+|b|e^{-|b|^{-\gamma_b}/2}\lesssim|b|^{1+\gamma_b}$.
\end{proof}

The global size of the tail is measured by
\begin{equation}\label{eq:deltaF}
 \begin{aligned}
 \delta_F
 &=\norm F_{L^\infty_y}+\la^{-1}\norm{\nabla_yF}_{L^\infty_y}
                      +\la^4\norm{f_t(t)}_{L^\infty_x}\\
 &=\la\norm{f(t)}_{L^\infty_x}+\la\norm{\nabla_xf(t)}_{L^\infty_x}
                      +\la^4\norm{f_t(t)}_{L^\infty_x}.
 \end{aligned}
\end{equation}
For $\la\leq2$ and $q+\delta_F\leq1$ it controls the background: since
$U-Q=bP_b+rR+F$ and $|r|=|F(s,0)|\leq\delta_F$,
\begin{equation}\label{eq:U-bounds}
 \norm U_{W^{1,\infty}}\leq C,\qquad
 \norm{U^2-Q^2}_{W^{1,\infty}}\leq C(q+\delta_F),\qquad
 \norm H_{W^{1,\infty}}\leq4\delta_F .
\end{equation}

\begin{lemma}\label{lem:source}
Let $0<\la\leq2$, $|b|\leq b^*$, $q+\delta_F\leq1$ and $\mathcal T_0\leq1$. Then
$G_W+r_sR=-br\Lambda R-(C_W)_{y_1}$ satisfies
\begin{equation}\label{eq:source-Y}
 \norm{G_W+r_sR}_Y\leq C\big(q^2+\mathcal T_0\big),\qquad
 \norm{G_W+r_sR}_{L^\infty}\leq C(q+\delta_F).
\end{equation}
\end{lemma}
\begin{proof}
By the second line of \eqref{eq:CW} and $Q_b^2-Q^2=2bQP_b+b^2P_b^2$, $C_W$ is
a sum of terms $c_{G,k}\,GH^k$, $k\in\{0,1,2\}$, where $G$ is a product of
factors $Q,P_b,R,S$ containing at least one of $Q,P_b,R$, and
\[
 |c_{G,k}|\leq Cq^2\ \ (k=0),\qquad|c_{G,k}|\leq C\ \ (k=1,2).
\]
By \eqref{eq:P-bounds}, $Q,R\in\mathcal Y$ and the bounds on $\chi_b$, uniformly
in $b$,
\[
 \sum_{|\beta|\leq3}|\partial^\beta G(y)|^2\lesssim
 \begin{cases}e^{-|y_2|},&y_1<0,\\ e^{-|y|},&y_1\geq0.\end{cases}
\]
By the definition of $\mathcal T_0$ in \eqref{eq:tail-quantities},
\[
 \sum_{|\alpha|\leq2}\big|\partial^\alpha\partial_{y_1}(GH^k)\big|^2
 \lesssim\mathcal T_0^{2k}e^{2k\iota\langle y\rangle}
           \sum_{|\beta|\leq3}|\partial^\beta G|^2.
\]
Since $\langle y\rangle\leq1+|y_1|+|y_2|$ and $4\iota<\sigma/2\leq\frac14$,
\[
 \norm{\partial_{y_1}(GH^k)}_Y^2
 \lesssim\mathcal T_0^{2k}\Big[
    \int_{y_1<0}e^{(\sigma-4\iota)y_1-(1-4\iota)|y_2|}\dd y
   +\int_{y_1\geq0}e^{y_1/2-(1-4\iota)|y|}\dd y\Big]
 \lesssim\mathcal T_0^{2k}.
\]
The weight $e^{\sigma y_1}$ supplies the integrability in $y_1$ on the left,
where $P_b$ does not decay. With $\norm{\Lambda R}_Y\leq C$ this gives the
first bound in \eqref{eq:source-Y}. For the second, every term of $C_W$
contains $r$ or $H$, the functions $G$ are bounded in $W^{1,\infty}$
uniformly in $b$, and $\norm H_{W^{1,\infty}}\leq4\delta_F$ by \eqref{eq:U-bounds}.
\end{proof}

No smallness of the unlocalized interaction $3bP_bH^2$ beyond
$\delta_F\ll1$ is needed: the supremum of $G_W+r_sR$ enters \eqref{eq:pairing-G} only
in front of $\Nt$.

\medskip
Let $C_0\geq1$, $\nu^*\in(0,1]$, and let $\mathcal S=\mathcal S(s)\geq0$. The
hypotheses of this section are, at a time $s$,
\begin{equation}\tag{H}\label{eq:H}
 \begin{aligned}
 \text{(H1)}\quad &0<\la\leq2,\qquad 0\leq b\leq\nu^*\la,\qquad
                           s\la\geq(\nu^*)^{-1},\\[2pt]
 \text{(H2)}\quad &\norm\eps_{L^2}\leq\nu^*,\qquad \N\leq(\nu^*\la)^2,\\[2pt]
 \text{(H3)}\quad &\mathcal S\leq\nu^*\la,\qquad
                       q^2+\mathcal T_0+|\theta|\leq C_0\mathcal S,\\[2pt]
 \text{(H4)}\quad &\delta_F\leq\nu^* .
 \end{aligned}
\end{equation}
In particular $\mathcal S\leq2\nu^*$, $q\leq(2C_0\nu^*)^{1/2}$, $\frac1s\leq2\nu^*$ and
$\N\leq4(\nu^*)^2$.

\begin{lemma}[Modulation bounds in the energy norms]\label{lem:mod-energy}
Let $u,f$ be smooth solutions of \eqref{eq:zk}, even in $x_2$, with a
$C^1$ decomposition \eqref{eq:decomposition} satisfying \eqref{eq:ortho}
on an interval. Suppose that at time $s$ the bounds \eqref{eq:H} hold,
with $\nu^*$ sufficiently small depending only on $C_0$. Then, with
$C=C(C_0)$,
\begin{equation}\label{eq:mod-local}
\begin{aligned}
 \Mod(s)  &\leq C\big(\mathcal S+e^{B/(4\alpha_1)}\Nt^{1/2}\big),\\
 |b_s| &\leq C\big(\mathcal S+\nu^* e^{B/(4\alpha_1)}\Nt^{1/2}\big),\\
 |r_s| &\leq C\big(\mathcal S+\mathcal S^{1/2}e^{B/(4\alpha_1)}\Nt^{1/2}\big).
\end{aligned}
\end{equation}
The corresponding pointwise bound is
\begin{equation}\label{eq:mod-energy}
 \Mod(s)+|b_s|+|r_s|+\left|\frac{\la_s}{\la}\right|\leq C\nu^*\la .
\end{equation}
Consequently, for every $\epsilon\in(0,1]$,
\begin{align}
 \Mod(s)\,\Nt^{1/2}&\leq\mathcal S^2+Ce^{\frac B{4\alpha_1}}\Nt,\label{eq:K1}\\
 \big(\mathcal S+|b_s|+|r_s|\big)\Nt^{1/2}
 &\leq\epsilon\Nt+\frac C\epsilon\mathcal S^2+C(\nu^*)^{1/2}e^{\frac B{4\alpha_1}}\Nt .\label{eq:K2}
\end{align}
\end{lemma}
\begin{proof}
For $\nu^*$ small,
\[
 \norm\eps_{L^2}+q+\mathcal T_0
 \leq\nu^*+(2C_0\nu^*)^{1/2}+2C_0\nu^*\leq\hat\nu,
 \qquad |b|\leq b^* .
\]
Thus Lemma~\ref{lem:modulation} applies. By (H3),
$q+\mathcal T_0\leq2C_0\mathcal S^{1/2}$. Equations \eqref{eq:rough},
\eqref{eq:bs-improved} and \eqref{eq:rs} give
\[
 \begin{aligned}
 \Mod(s)  &\lesssim\M^{1/2}+\mathcal S+\Mt,\\
 |b_s| &\lesssim\mathcal S+\Mt,\\
 |r_s| &\lesssim\mathcal S+\mathcal S^{1/2}\big(\M^{1/2}+\Mt\big).
 \end{aligned}
\]
By \eqref{eq:M-vs-N} and (H2),
\[
 \begin{aligned}
 \M^{1/2}&\leq Ce^{B/(4\alpha_1)}\Nt^{1/2},\\
 \Mt&\leq(C\N)^{1/2}\big(Ce^{B/(2\alpha_1)}\Nt\big)^{1/2}
         \leq C\nu^* e^{B/(4\alpha_1)}\Nt^{1/2},
 \end{aligned}
\]
which is \eqref{eq:mod-local}. Using instead $\M\leq\Mt\leq C\N$,
$\N^{1/2}\leq\nu^*\la$ and $\mathcal S\leq\nu^*\la$, we get
$\Mod(s)+|b_s|+|r_s|\leq C\nu^*\la$, and
$|\frac{\la_s}\la|\leq b+\Mod(s)$; this is \eqref{eq:mod-energy}. Finally
\eqref{eq:K1}--\eqref{eq:K2} follow from \eqref{eq:mod-local},
$C\mathcal S\Nt^{1/2}\leq\epsilon\Nt+\frac{C^2}{4\epsilon}\mathcal S^2$ and
$\mathcal S^{1/2}\leq(2\nu^*)^{1/2}$.
\end{proof}

The coefficient $\Mod(s)$ is linear in the radiation, and \eqref{eq:K1} is
useful only in front of a small factor: this is the role of the
orthogonality conditions in \eqref{eq:pairing-Q}. The coefficients $b_s$,
$r_s$ and the sources are quadratic or carry $\mathcal S^{1/2}$, and
\eqref{eq:K2} absorbs them against any constant $C(B)$.

\subsection{The functional and the monotonicity formula}\label{subsec:functional}
Set
\begin{equation}\label{eq:functional}
 \begin{aligned}
 \Fcal&=\int\Big[|\nabla\eps|^2\psi_B+\eps^2w-\tfrac12\Vcal(\eps)\psi_B\Big],\\
 \Vcal(\eps)&=(U+\eps)^4-U^4-4U^3\eps .
\end{aligned}
\end{equation}
At fixed $s$ and $U$, the derivative in the direction $\eta$ is
$2\int\eta\,\Jcal(\eps)$.

\begin{proposition}\label{prop:monotonicity}
Fix $p>0$ and $C_0\geq1$. There exist constants
\[
 B\geq B_1,\qquad 0<\delta_w\leq\delta_1,\qquad
 0<\nu^*\leq\hat\nu,\qquad \mu_{\Fcal},C>0,
\]
depending only on $p$ and $C_0$, with the following properties.

Let $u,f$ be smooth solutions of \eqref{eq:zk}, even in $x_2$.
Suppose that on $[s_1,s_2]$, $s_1>0$, the solution $u$ admits a $C^1$
decomposition \eqref{eq:decomposition} satisfying \eqref{eq:ortho}.
Assume \eqref{eq:H} throughout this interval with this $C_0$ and a
continuous function $\mathcal S\colon[s_1,s_2]\to[0,1]$.
Then \eqref{eq:mod-energy} holds on $[s_1,s_2]$ and:
\begin{enumerate}[label=(\roman*),leftmargin=*,itemsep=4pt]
\item \emph{Coercivity.} For $s\in[s_1,s_2]$,
\[
 \mu_{\Fcal}\,\N(s)\leq\Fcal(s)\leq C\N(s).
\]
\item \emph{Monotonicity.} $\N$ is continuous on $[s_1,s_2]$, $s\mapsto s^p\Fcal$ is
absolutely continuous and, for almost every $s$,
\begin{equation}\label{eq:monotonicity}
 \frac{\dd}{\dd s}\big(s^p\Fcal\big)+\mu_{\Fcal}\,s^p\Nt\leq Cs^p\mathcal S^2 .
\end{equation}
\item \emph{Integrated bound.} For $s\in[s_1,s_2]$,
\begin{equation}\label{eq:energy-decay}
 s^p\N(s)+\int_{s_1}^ss'^{\,p}\Nt(s')\dd s'
 \leq Cs_1^p\N(s_1)+C\int_{s_1}^ss'^{\,p}\mathcal S(s')^2\dd s' .
\end{equation}
\end{enumerate}
\end{proposition}

Choose $B$ first, then $\delta_w=\delta_1$, and finally $\nu^*$ small enough
for Lemma~\ref{lem:mod-energy} and the estimates below.
(H1) makes the damping $w'\geq\delta_w\la w$ dominate the drift
\eqref{eq:drift} and the time weight; (H2)--(H3) give $\Mod(s)\ll\la$ through
\eqref{eq:mod-energy}; (H4) is the smallness of the tail. The finiteness and
continuity of $\N$ do not require \eqref{eq:H}: see
Lemma~\ref{lem:N-continuity}. If $\eps(s_1)=0$,
then \eqref{eq:energy-decay} reads
$\N(s)\leq Cs^{-p}\int_{s_1}^ss'^{\,p}\mathcal S^2\dd s'$.

\begin{proof}[Proof of (i) and (iii)]
Since $|\Vcal(\eps)|\lesssim U^2\eps^2+\eps^4$, the weighted Sobolev
inequality \eqref{eq:weighted-sobolev} with $\vartheta_0=\psi_B$
(Lemma~\ref{lem:weights}(iii)) and \eqref{eq:U-bounds} give
\[
 \Big|\int\Vcal(\eps)\psi_B\Big|
 \lesssim\int(|\nabla\eps|^2+\eps^2)\psi_B\leq C\N.
\]
This proves the upper bound. For the lower bound, write
\[
 \begin{aligned}
 \Fcal={}&\int\big[|\nabla\eps|^2\psi_B+\eps^2w-3Q^2\eps^2\psi_B\big]\\
 &-\frac12\int\big[\Vcal(\eps)-6U^2\eps^2\big]\psi_B
      -3\int(U^2-Q^2)\eps^2\psi_B.
 \end{aligned}
\]
Since $|\Vcal(\eps)-6U^2\eps^2|\lesssim|\eps|^3+\eps^4$, the last two
integrals are bounded by $C(\norm\eps_{L^2}+q+\delta_F)\N\leq C(\nu^*)^{1/2}\N$.

Two
integrations by parts give
\begin{equation}\label{eq:L-weighted}
\begin{aligned}
 \big(L(\eps\sqrt{\psi_B}),\eps\sqrt{\psi_B}\big)
 &=\int\big(|\nabla\eps|^2+\eps^2-3Q^2\eps^2\big)\psi_B-\int R_{\psi_B}\eps^2,\\
 \norm{\eps\sqrt{\psi_B}}_{H^1}^2&=\int\big(|\nabla\eps|^2+\eps^2\big)\psi_B-\int R_{\psi_B}\eps^2 .
\end{aligned}
\end{equation}
Since $1-\sqrt{\psi_B}=1-\widetilde S_B$ is supported in $\{y_1<-B/2\}$, where
$(1-\widetilde S_B)^2/\psi_B\lesssim e^{-2\sigma(y_1+M_0B)}$ by
\eqref{eq:SB-derivatives}--\eqref{eq:collar}, and
$|g_k|\leq2|g_k/\varphi|\lesssim e^{-|y|/\alpha_2}$ there by \eqref{eq:Q-decay}
($\varphi\leq2$ on $y_1<0$; for $k=2$ the pairing vanishes by parity),
\eqref{eq:ortho} gives
\[
 \begin{aligned}
 |(\eps\sqrt{\psi_B},g_k)|
 &=|((1-\sqrt{\psi_B})\eps,g_k)|\\
 &\leq\Big(\int\eps^2\psi_B\Big)^{1/2}
 \Big(\int_{y_1<-\frac B2}\frac{(1-\widetilde S_B)^2}{\psi_B}g_k^2\Big)^{1/2}
\\
 &\lesssim e^{-B/\alpha_1}\Big(\int\eps^2\psi_B\Big)^{1/2}.
 \end{aligned}
\]
Applying \eqref{eq:global-coercivity} to $\eps\sqrt{\psi_B}$, with
\eqref{eq:L-weighted}, $|R_{\psi_B}|\leq\sigma^2\psi_B\leq\frac{\tilde\delta}4\psi_B$ and
$B$ large,
\[
 \begin{aligned}
 \int\big(|\nabla\eps|^2+\eps^2-3Q^2\eps^2\big)\psi_B
 &\geq\Big(\tilde\delta-\sigma^2-\frac C{\tilde\delta}e^{-2B/\alpha_1}\Big)
        \int\big(|\nabla\eps|^2+\eps^2\big)\psi_B\\
 &\geq\frac{\tilde\delta}2\int\big(|\nabla\eps|^2+\eps^2\big)\psi_B .
 \end{aligned}
\]
Adding $\int\eps^2(w-\psi_B)\geq0$ (Lemma~\ref{lem:weight-w}(i)) and using
$\tilde\delta\leq1$, the first integral in the decomposition of $\Fcal$ is
at least $\frac{\tilde\delta}2\N$. Hence
$\Fcal\geq(\frac{\tilde\delta}2-C(\nu^*)^{1/2})\N\geq\frac{\tilde\delta}4\N$, which is (i) with
$\mu_{\Fcal}\leq\tilde\delta/4$.

Integrating \eqref{eq:monotonicity} on $[s_1,s]$ and
using (i) at $s$ and at $s_1$ gives (iii).
\end{proof}

\subsection{Proof of the monotonicity formula}\label{subsec:f1}
We assume the hypotheses of Proposition~\ref{prop:monotonicity}. By
\eqref{eq:H} and \eqref{eq:U-bounds},
\begin{equation}\label{eq:smallness}
 \norm\eps_{L^2}+q+\delta_F\leq C(\nu^*)^{1/2},\qquad\norm U_{W^{1,\infty}}\leq C,\qquad
 \norm{U^2-Q^2}_{W^{1,\infty}}\leq C(\nu^*)^{1/2}.
\end{equation}
The computations below are formal; they are justified by
Lemma~\ref{lem:N-continuity}, which applies since
$\int w(s_1)\eps(s_1)^2\leq\N(s_1)<\infty$ by (H2).

\medskip\noindent\emph{Differentiation in the moving frame.}
For the quartic term in \eqref{eq:functional}, the chain rule gives
\begin{equation}\label{eq:V-gradient}
\begin{aligned}
 \tfrac14\partial_s\Vcal(\eps)
 &=N(\eps)\eps_s+\big[N(\eps)-3U^2\eps\big]U_s,\\
 \tfrac14\nabla\Vcal(\eps)
 &=N(\eps)\nabla\eps+\big[N(\eps)-3U^2\eps\big]\nabla U .
\end{aligned}
\end{equation}
Using $\Lambda=1+y\cdot\nabla$ and
$\eps N(\eps)+U[N(\eps)-3U^2\eps]=\Vcal(\eps)$ in the second line yields
\[
 N(\eps)\Lambda\eps
 =\Vcal(\eps)+\tfrac14y\cdot\nabla\Vcal(\eps)
       -\big[N(\eps)-3U^2\eps\big]\Lambda U .
\]
Split $\eps_s=(\eps_s-\frac{\la_s}{\la}\Lambda\eps)
+\frac{\la_s}{\la}\Lambda\eps$ in the first line. Then
\begin{equation}\label{eq:V-moving}
\begin{aligned}
 &\partial_s\Vcal(\eps)-\frac{\la_s}{\la}
       \big(4\Vcal(\eps)+y\cdot\nabla\Vcal(\eps)\big)\\
 &\qquad=4N(\eps)\left(\eps_s-\frac{\la_s}{\la}\Lambda\eps\right)
   +4\big[N(\eps)-3U^2\eps\big]
       \left(U_s-\frac{\la_s}{\la}\Lambda U\right).
\end{aligned}
\end{equation}
Since $U=W+F$, \eqref{eq:Fs} gives
\[
 U_s=W_s+\frac{\la_s}{\la}\Lambda F
          +\frac{(x_1)_s}{\la}F_{y_1}+\la^4 f_t\big(t,(x_1,0)+\la y\big),
 \qquad \Lambda U=\Lambda W+\Lambda F .
\]
Thus the terms involving $\Lambda F$ in $-\tfrac12\psi_B\partial_s\Vcal(\eps)$ cancel pointwise,
\[
 \underbrace{-2\frac{\la_s}{\la}\psi_B\big[N(\eps)-3U^2\eps\big]\Lambda F}
             _{\text{from }U_s}
 \;+\;
 \underbrace{2\frac{\la_s}{\la}\psi_B\big[N(\eps)-3U^2\eps\big]\Lambda F}
             _{\text{from }N(\eps)\Lambda\eps}
 =0 .
\]
Since $W_s=b_s\zeta_bP+r_sR$, the remaining terms are
\begin{equation}\label{eq:background}
 U_s-\frac{\la_s}{\la}\Lambda U
 =b_s\zeta_bP+r_sR-\frac{\la_s}{\la}\Lambda W
  +\frac{(x_1)_s}{\la}F_{y_1}+\la^4 f_t\big(t,(x_1,0)+\la y\big).
\end{equation}

For the gradient term,
$\nabla\Lambda\eps=2\nabla\eps+(y\cdot\nabla)\nabla\eps$.
Since $\nabla\cdot(\psi_B y)=2\psi_B+y_1\psi_B'$,
integration by parts gives the factor $2\psi_B-y_1\psi_B'$ for both
$|\nabla\eps|^2$ and $\Vcal(\eps)$. In the mass term,
$\nabla\cdot(wy)=2w+y_1w'$ gives $w_s-(\la_s/\la)y_1w'$.
Thus \eqref{eq:V-moving} and the product rule give

\begin{equation}\label{eq:energy-identity}
 s^{-p}\frac{\dd}{\dd s}\big(s^p\Fcal\big)=f_1+f_2+f_3,
\end{equation}
\begin{equation}\label{eq:f123-def}
\begin{aligned}
 f_1&=2\int\Big(\eps_s-\frac{\la_s}\la\Lambda\eps\Big)\Jcal(\eps),\\
 f_2&=\int\Big[\frac{\la_s}\la(2\psi_B-y_1\psi_B')+\frac ps\psi_B\Big]\Big(|\nabla\eps|^2-\frac12\Vcal(\eps)\Big)
     +\int\Big[w_s-\frac{\la_s}\la y_1w'+\frac psw\Big]\eps^2,\\
 f_3&=-2\int\psi_B\Big(U_s-\frac{\la_s}\la\Lambda U\Big)\big[N(\eps)-3U^2\eps\big].
\end{aligned}
\end{equation}

\begin{lemma}[The dissipative term]\label{lem:f1}
Let $\mu_1=\frac1{32}\min\{\mu_0,1-\rho\}$, with $\mu_0$ the constant of
\eqref{eq:virial}. For $B$ large, then $\nu^*$ small depending on $B$ and $\delta_w$,
\begin{equation}\label{eq:f1-bound}
 f_1\leq-2\mu_1\Nt+C(B)\mathcal S^2 .
\end{equation}
\end{lemma}
\begin{proof}
For $G\in\{Q,\chi_bP,R\}$ write
\[
 \mathcal I_G=\int\Lambda G\,\Jcal(\eps),\qquad
 \mathcal I_P=\mathcal I_{\chi_bP}.
\]
Since $W-Q=b\chi_bP+rR$, \eqref{eq:eps} gives
\begin{equation}\label{eq:f1-split}
\begin{aligned}
 f_1={}&f_{1,1}+2\Big(\frac{\la_s}{\la}+b\Big)(\mathcal I_Q+b\mathcal I_P+r\mathcal I_R)\\
 &+2\Big(\frac{(x_1)_s}{\la}-1\Big)\int(W+\eps)_{y_1}\Jcal(\eps)
 -2\int(b_s\zeta_bP+r_sR)\Jcal(\eps)\\
 &+2\int(\Psi_b+G_W+r_sR)\Jcal(\eps),\\
 f_{1,1}={}&2\int\partial_{y_1}\big(-\Delta\eps+\eps-N(\eps)\big)\Jcal(\eps).
\end{aligned}
\end{equation}

\medskip\noindent\emph{Step 1. The identity for $f_{1,1}$.}
By \eqref{eq:J-def},
\[
 \Jcal(\eps)=\psi_B\big(-\Delta\eps+\eps-N(\eps)\big)
             -\psi_B'\eps_{y_1}+(w-\psi_B)\eps .
\]
Integration by parts in $y_1$ therefore gives
\[
 \begin{aligned}
 f_{1,1}={}&-\int\psi_B'\big(-\Delta\eps+\eps-N(\eps)\big)^2\\
 &+2\int\big(-\Delta\eps+\eps-N(\eps)\big)
     \Big[(\psi_B'\eps_{y_1})_{y_1}-
                 \big((w-\psi_B)\eps\big)_{y_1}\Big].
 \end{aligned}
\]
The terms quadratic in the second derivatives are
\[
 -\int\psi_B'\big[(\Delta\eps)^2+2\eps_{y_1y_1}\Delta\eps\big]
 =-\int\psi_B'\big[3\eps_{y_1y_1}^2
        +4\eps_{y_1y_1}\eps_{y_2y_2}+\eps_{y_2y_2}^2\big].
\]
Integrating first in $y_2$ and then in $y_1$ gives
\[
 \begin{aligned}
 \int\psi_B'\eps_{y_1y_1}\eps_{y_2y_2}
 &=-\int\psi_B'\eps_{y_1y_1y_2}\eps_{y_2}
  =\int\psi_B'\eps_{y_1y_2}^2+\int\psi_B''\eps_{y_1y_2}\eps_{y_2}\\
 &=\int\psi_B'\eps_{y_1y_2}^2-\tfrac12\int\psi_B'''\eps_{y_2}^2.
 \end{aligned}
\]
The other term containing $\psi_B''$ is
\[
 -2\int\psi_B''\eps_{y_1}\Delta\eps
   =\int\psi_B'''\big(\eps_{y_1}^2-\eps_{y_2}^2\big).
\]
Together these identities give the coefficients $3,4,1$ and the correction
$\int\psi_B'''|\nabla\eps|^2$.

Integrating by parts in the remaining terms
without $N(\eps)$ and using \eqref{eq:V-gradient} in the nonlinear terms gives
\begin{align}
 f_{1,1}={}&-\int\psi_B'\big(3\eps_{y_1y_1}^2+4\eps_{y_1y_2}^2+\eps_{y_2y_2}^2\big)
 -\int(3w'+\psi_B'-\psi_B''')\eps_{y_1}^2\notag\\
 &-\int(w'+\psi_B'-\psi_B''')\eps_{y_2}^2-\int(w'-w''')\eps^2\notag\displaybreak[3]\\
 &-\frac12\int(w'-\psi_B')\big[\Vcal(\eps)-4\eps N(\eps)\big]
 -2\int(w-\psi_B)U_{y_1}\big[N(\eps)-3U^2\eps\big]\notag\\
 &-\int\psi_B'\big[N(\eps)^2-2N(\eps)(-\Delta\eps+\eps)\big]
 +2\int\psi_B'\eps_{y_1}\partial_{y_1}N(\eps).
\label{eq:f11}
\end{align}
Since $\Vcal(\eps)-4\eps N(\eps)=-6U^2\eps^2-8U\eps^3-3\eps^4$ and
$N(\eps)-3U^2\eps=3U\eps^2+\eps^3$, writing $U^2=Q^2+(U^2-Q^2)$ we get
\begin{equation}\label{eq:Q-form}
\begin{aligned}
 f_{1,1}+\mathcal Q(\eps)
 ={}&3\int(w'-\psi_B')(U^2-Q^2)\eps^2
        -3\int(w-\psi_B)(U^2-Q^2)_{y_1}\eps^2\\
 &+\int(w'-\psi_B')\Big(4U\eps^3+\tfrac32\eps^4\Big)
             -2\int(w-\psi_B)U_{y_1}\eps^3\\
 &-\int\psi_B'\big[N(\eps)^2-2N(\eps)(-\Delta\eps+\eps)\big]
             +2\int\psi_B'\eps_{y_1}\partial_{y_1}N(\eps).
\end{aligned}
\end{equation}
The quadratic form is
\[
\begin{aligned}
 \mathcal Q(\eps)={}&\int\psi_B'
       \big(3\eps_{y_1y_1}^2+4\eps_{y_1y_2}^2+\eps_{y_2y_2}^2\big)\\
 &+\int(3w'+\psi_B'-\psi_B''')\eps_{y_1}^2
  +\int(w'+\psi_B'-\psi_B''')\eps_{y_2}^2\\
 &+\int\big[w'-w'''-3(w'-\psi_B')Q^2+6(w-\psi_B)QQ_{y_1}\big]\eps^2.
\end{aligned}
\]
\medskip\noindent\emph{Step 2. Positivity of $\mathcal Q$.}
We claim that, for $B$ large,
\begin{equation}\label{eq:Q-positive}
 \mathcal Q(\eps)\geq4\mu_1\Big[\int\psi_B'|D^2\eps|^2+\Nt\Big].
\end{equation}
\smallskip\indent\emph{Left region $\{y_1<-B/2\}$.} Here $w=\phi_{1,B}$. By
Lemma~\ref{lem:weights}(ii)--(iii),
\[
 3\phi_{1,B}'+\psi_B'-\psi_B'''\geq\frac52\phi_{1,B}',\qquad
 \phi_{1,B}'+\psi_B'-\psi_B'''\geq\frac12\phi_{1,B}',\qquad
 \phi_{1,B}'-\phi_{1,B}'''\geq(1-\rho)\phi_{1,B}' .
\]
Moreover $|\phi_{1,B}'-\psi_B'|\lesssim\phi_{1,B}'$, and
$|\phi_{1,B}-\psi_B|\leq2\leq2\alpha_1e^{\frac B{2\alpha_1}}e^{\frac{|y_1|}{\alpha_1}}\phi_{1,B}'$ by
\eqref{eq:phi-psi}; with \eqref{eq:Q-decay} and $\alpha_1-\alpha_2=\frac1{200}$,
\[
 3|\phi_{1,B}'-\psi_B'|Q^2+6|\phi_{1,B}-\psi_B||QQ_{y_1}|
 \lesssim\Big(e^{-\frac B{\alpha_2}}+e^{\frac B{2\alpha_1}-\frac B2(\frac2{\alpha_2}-\frac1{\alpha_1})}\Big)\phi_{1,B}'
 \lesssim e^{-\frac B{200\alpha_1\alpha_2}}\phi_{1,B}' .
\]
\smallskip\indent\emph{Right region $\{y_1>B/2\}$.} Here $\psi_B=1$, $w'-w'''\geq\frac{1-\rho}2w'$
by Lemma~\ref{lem:weight-w}(ii), and $w\lesssim\max\{B,y_1\}w'$ by
\eqref{eq:interpolation} and Lemma~\ref{lem:weight-w}(i), so that
\[
 3w'Q^2+6w|QQ_{y_1}|\lesssim Be^{-\frac B{\alpha_2}}w' .
\]
\smallskip\indent\emph{Central region $\{|y_1|\leq B/2\}$.} Here $\psi_B=1$ and
$w=1+e^{-B/(2\alpha_1)}\varphi$, so the integrand of $\mathcal Q$ is
$e^{-B/(2\alpha_1)}$ times that of the localized virial form. By
\cite[Lemmas 5.11 and B.11]{BGMY} with $i=1$, for $B$ sufficiently large and every $v\in H^1(\R^2)$
satisfying \eqref{eq:ortho},
\begin{equation}\label{eq:virial}
\begin{aligned}
 &\int_{|y_1|\leq\frac B2}\Big[(3v_{y_1}^2+v_{y_2}^2)\varphi'
 +\big(\varphi'-\varphi'''-3Q^2\varphi'+6QQ_{y_1}\varphi\big)v^2\Big]\\
 &\qquad\geq\mu_0\int_{|y_1|\leq\frac B2}\big(|\nabla v|^2+v^2\big)\varphi'
 -Ce^{\frac B{4\alpha_1}}\int v^2\phi_{1,B}' .
\end{aligned}
\end{equation}
Applying \eqref{eq:virial} to $\eps$, multiplying by $e^{-B/(2\alpha_1)}$, and
adding the three regions, with
$3\eps_{y_1y_1}^2+4\eps_{y_1y_2}^2+\eps_{y_2y_2}^2\geq|D^2\eps|^2$,
\[
 \begin{aligned}
 \mathcal Q(\eps)
 &\geq\int\psi_B'|D^2\eps|^2+\min\Big\{\mu_0,\frac{1-\rho}2\Big\}\Nt\\
 &\quad-C\Big(e^{-\frac B{200\alpha_1\alpha_2}}+Be^{-\frac B{\alpha_2}}+e^{-\frac B{4\alpha_1}}\Big)\Nt ,
 \end{aligned}
\]
which gives \eqref{eq:Q-positive} for $B$ large.

\medskip\noindent\emph{Step 3. The remainders.}
On $y_1\leq B$, $|w-\psi_B|+|w'-\psi_B'|\leq C(B)w'$ by
Lemma~\ref{lem:weights}(iii)--(iv). On $y_1>B$ the profiles decay,
$|\partial^\beta(Q,P,R)|\lesssim e^{-y_1/2}$ for $|\beta|\leq1$, so that by
\eqref{eq:smallness}
\[
 \begin{aligned}
 |(U^2-Q^2)_{y_1}|&\lesssim(\nu^*)^{1/2}e^{-y_1/2}+|F_{y_1}|,\\
 |U_{y_1}|&\lesssim e^{-y_1/2}+|F_{y_1}|,\qquad
 |F_{y_1}|\leq\la\delta_F\leq\la\nu^*,
 \end{aligned}
\]
while, by Lemma~\ref{lem:weight-w}(i),
\[
 w\leq y_1 w'\quad(y_1\geq B),\qquad
 w\la\leq\max\big\{4B,\delta_w^{-1}\big\}w'\quad(y_1\geq B).
\]
It follows on $\R$ that
\[
 |w-\psi_B|\big(|(U^2-Q^2)_{y_1}|+(\nu^*)^{1/2}|U_{y_1}|\big)
 \leq C(B)\delta_w^{-1}(\nu^*)^{1/2}w'.
\]
Together with \eqref{eq:sobolev-w}, this bounds the sum of the absolute values of
the first two lines on the right of \eqref{eq:Q-form} by
$C(B)\delta_w^{-1}(\nu^*)^{1/2}\Nt$. Indeed,
\[
 w|F_{y_1}|
 \leq \frac{w'}{\delta_w\la}\,\la\delta_F
 =\frac{\delta_F}{\delta_w}\,w'
 \qquad (y_1\geq 2B).
\]

On the support of $\psi_B'$, contained in $\{y_1<-B/2\}$,
\[
 |U|+|U_{y_1}|\lesssim e^{-B/(2\alpha_2)}+(\nu^*)^{1/2}.
\]
Since $N(\eps)=3U^2\eps+3U\eps^2+\eps^3$, on this set
\[
 \begin{aligned}
 |N(\eps)|&\lesssim |U|^2|\eps|+|U|\eps^2+|\eps|^3,\\
 |\partial_{y_1}N(\eps)|&\lesssim (|U|+|U_{y_1}|)^2(|\eps|+|\eps_{y_1}|)
    +(|U|+|U_{y_1}|)(\eps^2+|\eps\eps_{y_1}|)+\eps^2|\eps_{y_1}|.
 \end{aligned}
\]
The weighted inequalities of \cite[Lemma 5.10]{BGMY} with $i=1$ give
\begin{equation}\label{eq:sobolev2}
\begin{aligned}
 \int\psi_B'(\eps^2|\nabla\eps|^2+\eps^4)
 &\leq C(B)\norm\eps_{L^2}^{2}
     \bigg[\int\psi_B'(|D^2\eps|^2+\eps^2)
              +\int\phi_{1,B}'(|\nabla\eps|^2+\eps^2)\bigg],\\
 \int\psi_B'\eps^6
 &\leq C(B)\norm\eps_{L^2}^{4}
     \bigg[\int\psi_B'(|D^2\eps|^2+\eps^2)
              +\int\phi_{1,B}'(|\nabla\eps|^2+\eps^2)\bigg].
\end{aligned}
\end{equation}
Using $\psi_B'\lesssim\phi_{1,B}'\leq w'$ and \eqref{eq:sobolev2},
we have
\[
 \begin{aligned}
 \int\psi_B'N(\eps)^2
 &\lesssim \Big[(e^{-B/(2\alpha_2)}+(\nu^*)^{1/2})^4+C(B)\norm\eps_{L^2}^2\Big]
    \bigg[\int\psi_B'|D^2\eps|^2+\Nt\bigg],\\
 \int\psi_B'|N(\eps)|\big(|D^2\eps|+|\eps|\big)
 &\lesssim \Big[e^{-B/\alpha_2}+\nu^*+C(B)\norm\eps_{L^2}\Big]
    \bigg[\int\psi_B'|D^2\eps|^2+\Nt\bigg]
 \end{aligned}
\]
by Cauchy--Schwarz. In both estimates the last factor can be taken
as the bracket on the right of \eqref{eq:sobolev2}.
The second estimate also holds for
$\int\psi_B'|\eps_{y_1}||\partial_{y_1}N(\eps)|$.
The absolute value of the last line in \eqref{eq:Q-form} is therefore
bounded by
\[
 C\big(e^{-B/\alpha_2}+C(B)(\nu^*)^{1/2}\big)
     \bigg[\int\psi_B'|D^2\eps|^2+\Nt\bigg].
\]
For $B$ large, then $\nu^*$ small, \eqref{eq:Q-form}, \eqref{eq:Q-positive} and
these bounds give
\begin{equation}\label{eq:f11-bound}
 f_{1,1}\leq-3\mu_1\Big[\int\psi_B'|D^2\eps|^2+\Nt\Big].
\end{equation}

\medskip\noindent\emph{Step 4. The forcing terms.}
We use Lemmas~\ref{lem:pairing}, \ref{lem:profile-Y}, \ref{lem:source},
\ref{lem:mod-energy} and \eqref{eq:smallness}.

\smallskip\indent\emph{(a) The soliton.} By \eqref{eq:pairing-Q}, then \eqref{eq:K1} and $\Mod(s)\leq C\nu^*$,
\[
\begin{aligned}
 &2\Big|\Big(\frac{\la_s}{\la}+b\Big)\mathcal I_Q+\Big(\frac{(x_1)_s}{\la}-1\Big)\int Q_{y_1}\Jcal(\eps)\Big|\\
 &\quad\leq\Mod(s)\Big[CB^2e^{-\frac B{2\alpha_2}}\Nt^{1/2}+C(B)(\nu^*)^{1/2}\Nt^{1/2}+C(B)\Nt\Big]\\
 &\leq C(B)\mathcal S^2+\Big[CB^2e^{-\frac B{2\alpha_2}+\frac B{4\alpha_1}}+C(B)(\nu^*)^{1/2}\Big]\Nt .
\end{aligned}
\]

\smallskip\indent\emph{(b) The profile correction.} Apply \eqref{eq:pairing-G} to
$\Lambda(\chi_bP)$, $\Lambda R$, $(\chi_bP)_{y_1}$ and $R_{y_1}$.
By \eqref{eq:profile-Y} and \eqref{eq:K1},
\[
 \begin{aligned}
 &2\Big|\Big(\frac{\la_s}{\la}+b\Big)(b\mathcal I_P+r\mathcal I_R)
      +\Big(\frac{(x_1)_s}{\la}-1\Big)\int(W-Q)_{y_1}\Jcal(\eps)\Big|\\
 &\quad\leq C(B)\,q\Mod(s)\big(\Nt^{1/2}+\Nt\big)\\
 &\leq C(B)\mathcal S^2+C(B)(\nu^*)^{1/2}\Nt .
 \end{aligned}
\]

\smallskip\indent\emph{(c) The parameter derivatives.} By \eqref{eq:profile-Y}, \eqref{eq:pairing-G}, \eqref{eq:K2} and
\eqref{eq:mod-energy}, for every $\epsilon\in(0,1]$,
\[
 \begin{aligned}
 2\Big|\int(b_s\zeta_bP+r_sR)\Jcal(\eps)\Big|&\leq C(B)\big(|b_s|+|r_s|\big)\big(\Nt^{1/2}+\Nt\big)\\
 &\leq\epsilon\Nt+\frac{C(B)}\epsilon\mathcal S^2+C(B)(\nu^*)^{1/2}\Nt .
 \end{aligned}
\]

\smallskip\indent\emph{(d) The residual.} By \eqref{eq:profile-Y},
\eqref{eq:source-Y} and (H3),
\[
 \norm{\Psi_b+G_W+r_sR}_Y\leq C\mathcal S,\qquad
 \norm{\Psi_b+G_W+r_sR}_{L^\infty}\leq C(\nu^*)^{1/2}.
\]
Hence
\[
 \begin{aligned}
 2\Big|\int(\Psi_b+G_W+r_sR)\Jcal(\eps)\Big|&\leq C(B)\mathcal S\Nt^{1/2}+C(B)(\nu^*)^{1/2}\Nt\\
 &\leq\epsilon\Nt+\frac{C(B)}\epsilon\mathcal S^2+C(B)(\nu^*)^{1/2}\Nt .
 \end{aligned}
\]

\smallskip\indent\emph{(e) The transport term.} By \eqref{eq:V-gradient} and integration by parts,
\begin{equation}\label{eq:transport}
 \begin{aligned}
 \int\eps_{y_1}\Jcal(\eps)
 &=-\frac12\int\psi_B'|\nabla\eps|^2-\frac12\int w'\eps^2\\
 &\quad+\frac14\int\psi_B'\Vcal(\eps)
          +\int\psi_BU_{y_1}\big[N(\eps)-3U^2\eps\big].
 \end{aligned}
\end{equation}
Consequently
\[
 2\left|\frac{(x_1)_s}{\la}-1\right|
 \left|\int\eps_{y_1}\Jcal(\eps)\right|
 \leq C(B)\Mod(s)\,\Nt\leq C(B)\nu^*\Nt .
\]

Take $\epsilon=\mu_1/4$, choose $B$ so large that
$CB^2e^{-B/(2\alpha_2)+B/(4\alpha_1)}\leq\mu_1/4$, and finally choose
$\nu^*$ sufficiently small. The terms in
(a)--(e) are bounded by $\mu_1\Nt+C(B)\mathcal S^2$, and \eqref{eq:f11-bound} gives
\eqref{eq:f1-bound}.
\end{proof}

\begin{lemma}[The scaling drift]\label{lem:f2}
For $\nu^*$ small, depending on $B$ and $\delta_w$,
\begin{equation}\label{eq:f2-bound}
 f_2+f_3\leq\mu_1\Nt+\mathcal S^2 .
\end{equation}
\end{lemma}
\begin{proof}
By \eqref{eq:mod-energy} and (H1),
$|\frac{\la_s}\la|+\frac1s\leq C\nu^*$, where $\frac1s=\frac\la{s\la}\leq2\nu^*$.

\par\smallskip\noindent\emph{Gradient and potential terms.} By Lemma~\ref{lem:weights}(iii)--(iv),
$3\psi_B+|y_1|\psi_B'\leq C(B)\phi_{1,B}'\leq C(B)w'$; with
$|\Vcal(\eps)|\lesssim\eps^2+\eps^4$ and \eqref{eq:sobolev-w}, the first integral in
$f_2$ is at most $C(B)\nu^*\Nt$.

\par\smallskip\noindent\emph{Mass drift on $y_1\leq0$.} Here $w=\phi_{1,B}$, $w_s=0$, and since
$b\geq0$ and $y_1\leq0$,
\[
 -\frac{\la_s}\la y_1\phi_{1,B}'=b y_1\phi_{1,B}'-\Big(\frac{\la_s}{\la}+b\Big) y_1\phi_{1,B}'
 \leq\Mod(s)\,|y_1|\phi_{1,B}' .
\]
Since $\sup_{y_1\leq0}y_1^2\phi_{1,B}'\leq C(B)$ and $\phi_{1,B}\leq C(B)\phi_{1,B}'$, by
\eqref{eq:K1},
\[
 \int_{y_1\leq0}\Big[\frac ps\phi_{1,B}-\frac{\la_s}\la y_1\phi_{1,B}'\Big]\eps^2
 \leq C(B)\nu^*\Nt+C(B)\Mod(s)\norm\eps_{L^2}\Nt^{1/2}
 \leq C(B)\nu^*\big(\Nt+\mathcal S^2\big).
\]

\par\smallskip\noindent\emph{Mass drift on $0\leq y_1\leq2B$.} By \eqref{eq:drift} and
$w\leq C(B)w'$ there,
\[
 \left|w_s-\frac{\la_s}\la y_1w'\right|+\frac psw
 \leq C(B)\left(\left|\frac{\la_s}\la\right|+\frac1s\right)w'
 \leq C(B)\nu^* w'.
\]

\par\smallskip\noindent\emph{Mass drift on $y_1\geq2B$.} By \eqref{eq:drift},
$w\leq(\delta_w\la)^{-1}w'$, (H1) and \eqref{eq:mod-energy},
\[
 w_s-\frac{\la_s}\la y_1w'+\frac psw=\Big(\frac ps-\frac{\la_s}\la\Big)w
 \leq\frac1{\delta_w}\Big(\frac p{s\la}+\frac{b+\Mod(s)}\la\Big)w'
 \leq\frac{C\nu^*}{\delta_w}w' .
\]

\par\smallskip\noindent\emph{The background.} By \eqref{eq:background}, $\norm{\zeta_bP}_{L^\infty}+\norm R_{L^\infty}
+\norm{\Lambda W}_{L^\infty}\leq C$, \eqref{eq:mod-energy} and (H4),
\[
 \begin{aligned}
 \Big\|U_s-\frac{\la_s}\la\Lambda U\Big\|_{L^\infty}
 &\leq C\Big(|b_s|+|r_s|+\Big|\frac{\la_s}\la\Big|\Big)
       +(1+\Mod(s))\norm{\nabla F}_{L^\infty}+\la^4\norm{f_t}_{L^\infty}
 \leq C\nu^*,\\
 |f_3|&\leq C\nu^*\int\psi_B(3|U|\eps^2+|\eps|^3)
         \leq C(B)\nu^*\Nt.
 \end{aligned}
\]

Altogether $f_2+f_3\leq C(B)\delta_w^{-1}\nu^*(\Nt+\mathcal S^2)$, which is
\eqref{eq:f2-bound} for $\nu^*$ small.
\end{proof}

\begin{proof}[Proof of Proposition~\ref{prop:monotonicity} (ii)]
Fix $B$ as in Lemma~\ref{lem:f1} and in the proof of (i),
$\delta_w=\delta_1$, and then $\nu^*$ small. By \eqref{eq:energy-identity},
\eqref{eq:f1-bound} and \eqref{eq:f2-bound},
\[
 s^{-p}\frac{\dd}{\dd s}\big(s^p\Fcal\big)\leq-\mu_1\Nt+C\mathcal S^2
\]
for almost every $s$, which is \eqref{eq:monotonicity} with
$\mu_{\Fcal}=\min\{\tilde\delta/4,\mu_1\}$. The absolute continuity of
$s^p\Fcal$ and the continuity of $\N$ are part of
Lemma~\ref{lem:N-continuity}.
\end{proof}

\subsection{Justification of the identities}\label{subsec:justification}
Starting from a finite weighted moment at $s_1$, we use bounded approximations
to $w$ to justify the energy identity and prove continuity of $\N$.

\begin{lemma}[The outer mass term]\label{lem:N-continuity}
Let $B\geq B_1$, $0<\delta_w\leq\delta_1$ and $p\geq0$. Let $u,f$ be smooth
solutions of \eqref{eq:zk}, even in $x_2$, such that $u$ admits a $C^1$
decomposition \eqref{eq:decomposition} on $I=[s_1,s_2]$, $s_1>0$. Assume
\[
 0<\la\leq2,\qquad |b|\leq b^*,\qquad q+\delta_F\leq1,\qquad
 \mathcal T_0\leq1\qquad\text{on }I
\]
and $\int w(s_1)\eps(s_1)^2<\infty$.
Then \eqref{eq:cap-finiteness} holds, $\N$ is finite and continuous on $I$,
$s\mapsto s^p\Fcal$ is absolutely continuous on $I$, and
\eqref{eq:energy-identity} holds for almost every $s\in I$, with
$f_1,f_2,f_3$ given by \eqref{eq:f123-def}, \eqref{eq:f1-split}, \eqref{eq:f11},
\eqref{eq:pairing-id} and \eqref{eq:transport}. Neither \eqref{eq:ortho} nor
\eqref{eq:H} is used.
\end{lemma}

\begin{proof}
The solutions $u,f$ are
smooth, with values in $H^m$ for every $m$ (Lemma~\ref{lem:persistence}), and
the parameters are $C^1$ with $\min_I\la>0$. As in \eqref{eq:global-profile},
\eqref{eq:P-bounds} gives $\norm{b\chi_bP}_{H^4}\lesssim|b|^{1-\gamma_b/2}$ and the
continuity of $b\mapsto Q_b-Q\in H^4$. Hence $\eps\in C(I;H^4)$, $\eps$
and $\nabla\eps$ are $C^1$ in $s$ with values in $L^2_{\rm loc}$,
$\eps_s-\frac{\la_s}\la\Lambda\eps$ is given by \eqref{eq:eps}, and $\eps$, $\nabla\eps$,
$U$, $\nabla U$ are bounded on $I\times\R^2$. The constants $C_I$ below depend on
these bounds, on $B$, $\delta_w$ and on $I$, but not on $n$.

\medskip\noindent\emph{Bounded weights.}
Let $\Theta(s,y_1)\geq0$ be such that $\Theta$, $\Theta_s$, $y_1\Theta'$, $\Theta'$,
$\Theta''$, $\Theta'''$ are bounded and continuous on $I\times\R$, and
$\Theta\leq C\phi_{1,B}$ on $y_1\leq0$. Let
$\mathfrak n_j(y)=\mathfrak n(2-|y|/j)$. Then
\[
 \mathfrak n_j=1\quad(|y|\leq j),\qquad
 \mathfrak n_j=0\quad(|y|\geq2j),\qquad
 |y\cdot\nabla\mathfrak n_j|\lesssim\mathbf 1_{\{|y|\geq j\}}.
\]
Differentiating
$\int\Theta\mathfrak n_j\eps^2$, integrating the scaling term by parts and letting
$j\to\infty$, we get
\begin{equation}\label{eq:moving-frame}
 \frac{\dd}{\dd s}\int\Theta\eps^2
 =\int\Big(\Theta_s-\frac{\la_s}\la y_1\Theta'\Big)\eps^2
 +2\int\Theta\eps\Big(\eps_s-\frac{\la_s}\la\Lambda\eps\Big).
\end{equation}
The bound $\Theta\leq C\phi_{1,B}$ on the left makes the pairing with
$b_s\zeta_bP$ absolutely convergent, also at $b=0$, since
$\int\phi_{1,B}^2P^2<\infty$. The same argument applies to $\int\psi_B|\nabla\eps|^2$ and to
$\int\psi_B\Vcal(\eps)$: by \eqref{eq:eps} and \eqref{eq:background}, the right-hand
side of the pointwise identity \eqref{eq:V-moving} is integrable against
$\psi_B$, uniformly on $I$, although $\partial_s\Vcal(\eps)$ and
$y\cdot\nabla\Vcal(\eps)$ need not be. Consequently, if $w$ is replaced by such a $\Theta$ in
\eqref{eq:functional} and \eqref{eq:J-def}, then $s\mapsto s^p\Fcal$ is $C^1$ on $I$,
and \eqref{eq:energy-identity}, \eqref{eq:f1-split}, \eqref{eq:f11},
\eqref{eq:pairing-id} and \eqref{eq:transport} hold with $\Theta$ in place of
$w$: every integration by parts involves $\eps\in H^4$ and bounded weights.

\medskip\noindent\emph{Caps.}
By Lemma~\ref{lem:weight-w}, $w>0$ and $|\partial_{y_1}^kw|\leq Cw$ for
$k=1,2,3$. Hence the caps $w_n=\frac{nw}{n+w}$, $n\geq1$, satisfy
\eqref{eq:caps} of Lemma~\ref{lem:kato}(ii). Pointwise, for $k=1,2,3$,
\[
 \begin{alignedat}{2}
  w_n&\uparrow w, &\qquad w_n'&=\frac{n^2}{(n+w)^2}w'\uparrow w',\\
  |\partial_{y_1}^kw_n|&\leq Cw_n\leq Cn, &
  \partial_{y_1}^kw_n&\longrightarrow\partial_{y_1}^kw.
 \end{alignedat}
\]
These weights are admissible in \eqref{eq:moving-frame}. On $y_1\leq0$ we have
$w_n\leq w=\phi_{1,B}$ and $|y_1|\phi_{1,B}'\leq C(B)$. On $y_1\geq B$,
$w\geq y_1$, so $1+y_1\leq C(B)w$ throughout $y_1\geq0$. Since
$|w_s|\leq C_Iy_1^+w$ and $w'\leq Cw$, it follows that
\[
 |y_1w_n'|+|(w_n)_s|\leq C_I(1+y_1^+)\frac{n^2w}{(n+w)^2}+C(B)\leq C_In^2 .
\]
On $y_1\geq2B$, the combined drift for $w_n$ equals
$-(\la_s/\la)n^2w/(n+w)^2$. On the whole line, \eqref{eq:drift} and
$n^2w/(n+w)^2\leq w_n$ give
\begin{equation}\label{eq:cap-drift}
 \Big|(w_n)_s-\frac{\la_s}\la y_1w_n'\Big|
 =\frac{n^2}{(n+w)^2}\Big|w_s-\frac{\la_s}\la y_1w'\Big|\leq C_I(1+w_n) .
\end{equation}
By \eqref{eq:eps},
\[
 \eps_s-\frac{\la_s}\la\Lambda\eps=-\partial_{y_1}\big(\Delta\eps+V\,\eps\big)+G,\qquad
 V=3U^2+3U\eps+\eps^2-\frac{(x_1)_s}{\la},
\]
where, by \eqref{eq:eps},
\[
 G=\Big(\frac{\la_s}{\la}+b\Big)\Lambda W+\Big(\frac{(x_1)_s}{\la}-1\Big) W_{y_1}-b_s\zeta_bP+\Psi_b+G_W .
\]
 Since $w_n\in W^{3,\infty}(\R)$, $V\in W^{1,\infty}(\R^2)$
and $\eps\in H^4$, \eqref{eq:kato} with $\delta=1$ gives
\[
 -2\int w_n\eps\,\partial_{y_1}\big(\Delta\eps+V\,\eps\big)
 =-\int w_n'\big(3\eps_{y_1}^2+\eps_{y_2}^2\big)
 +\int\big(w_n'''+V\,w_n'-V_{y_1}w_n\big)\eps^2 ,
\]
and $|w_n'''+V\,w_n'-V_{y_1}w_n|\leq C_Iw_n$. By
\eqref{eq:Q-decay}, Lemmas~\ref{lem:profile-Y} and~\ref{lem:source},
$\norm G_Y\leq C_I$; since $w\leq Cw^2/w'\leq C(B)w_Y$ by
Lemma~\ref{lem:weight-w}(i) and \eqref{eq:weight-ratio},
\[
 2\Big|\int w_n\eps G\Big|\leq\int w_n\eps^2+\int wG^2\leq\int w_n\eps^2+C(B)\norm G_Y^2 .
\]
Inserting these facts in \eqref{eq:moving-frame} with $\Theta=w_n$,
\[
 \frac{\dd}{\dd s}\int w_n\eps^2+\int w_n'\big(3\eps_{y_1}^2+\eps_{y_2}^2\big)
 \leq C_I\Big(1+\int w_n\eps^2\Big)\qquad\text{on }I .
\]
By the Gronwall inequality, uniformly in $n$, and monotone convergence,
\begin{equation}\label{eq:cap-finiteness}
 \sup_{s\in I}\int w\eps^2+\int_I\Nt\,\dd s<\infty ,
\end{equation}
where we also used $w'\leq Cw$. In particular $\Nt(s)<\infty$ for almost
every $s$.

\medskip\noindent\emph{Removal of the caps.}
Let $\Fcal_n$ be \eqref{eq:functional} with $w_n$ in place of $w$.
Only $\int w_n\eps^2$ depends on $n$. For this term the preceding
spatial integrations by parts give
\[
 \begin{aligned}
 s^{-p}\frac{\dd}{\dd s}\Big(s^p\!\int w_n\eps^2\Big)
 ={}&-\int w_n'\big(3\eps_{y_1}^2+\eps_{y_2}^2\big)
     +2\int w_n\eps G\\
 &+\int\Big[(w_n)_s-\frac{\la_s}{\la}y_1w_n'
                  +\frac ps w_n\Big]\eps^2\\
 &+\int\big(w_n'''+Vw_n'-V_{y_1}w_n\big)\eps^2 .
 \end{aligned}
\]
On $I\times\R^2$ the integrands converge pointwise. In particular,
\eqref{eq:cap-drift} gives convergence of the combined drift to
$w_s-(\la_s/\la)y_1w'$ and bounds its absolute value by $C_I(1+w)$.
For the remaining terms,
\[
 \begin{aligned}
 0\leq w_n'|\nabla\eps|^2
     &\leq w'|\nabla\eps|^2,\\
 \big(|w_n'''|+|V|w_n'+|V_{y_1}|w_n+\tfrac ps w_n\big)\eps^2
     &\leq C_I w\eps^2,\\
 2w_n|\eps G|&\leq w\eps^2+wG^2 .
 \end{aligned}
\]
By \eqref{eq:cap-finiteness} and $\eps\in C(I;L^2)$, both $(1+w)\eps^2$ and
$w'|\nabla\eps|^2$ belong to $L^1(I\times\R^2)$. For the forcing we have
$\int wG^2\leq C(B)\norm G_Y^2\leq C_I$ on $I$.

Integrate the identity for $s^p\Fcal_n$ between $s'$ and $s''$ in $I$.
Dominated convergence applies to the preceding integrands, since $s^p$ is
bounded on $I$. At either endpoint $s$,
$\int w_n(s)\eps(s)^2\uparrow\int w(s)\eps(s)^2$.
The terms containing only $\psi_B$ are independent of $n$. Hence
\[
 s''^{\,p}\Fcal(s'')-s'^{\,p}\Fcal(s')
     =\int_{s'}^{s''} s^p(f_1+f_2+f_3)\,\dd s ,
\]
where the $f_1$ pairing in \eqref{eq:f123-def} is evaluated after spatial
integration by parts, as in \eqref{eq:f1-split}, \eqref{eq:f11},
\eqref{eq:pairing-id} and \eqref{eq:transport}. The integrand belongs to
$L^1(I)$, so $s\mapsto s^p\Fcal$ is absolutely continuous and
\eqref{eq:energy-identity} holds almost everywhere.

Finally, $\eps\in C(I;H^1)$ and $U$ is bounded and continuous. Thus
$\int\psi_B[|\nabla\eps|^2-\frac12\Vcal(\eps)]$ is continuous.
Subtracting it from $\Fcal$ gives continuity of $\int w\eps^2$, hence of $\N$.
\end{proof}

Lemma~\ref{lem:N-continuity} completes the proof of
Proposition~\ref{prop:monotonicity}.

\section{Explicit laws and the bootstrap construction}\label{sec:construction}

We prescribe the power laws and the logarithmic endpoint law and choose a tail
for each. The bootstrap argument follows ideas of Martel, Merle and
Rapha\"el \cite[Section~3]{MMR3} and Manatova \cite[Section~V]{Manatova1}.

\subsection{Explicit laws and matched tails}\label{subsec:explicit-laws}

Let $z$ be smooth on $[x_0/8,\infty)$, with $z(x_0)=0$ and $z'(x_1)>0$
throughout this interval. Set $\varpi=z'$. Along
\[
 \la=e^{-z(x_1)},\qquad (x_1)_s=\la,\qquad b=\la\varpi(x_1),\qquad r=\la h(x_1),
\]
one has
\[
 \la_s=-b\la,\qquad b_s=\la^2(\varpi'-\varpi^2),\qquad
 r_s+2br=\la^2(h'+\varpi h).
\]
Hence
\begin{equation}\label{eq:power-matching}
 \begin{aligned}
 b_s+cb^2+\kappa(r_s+2br)&=-e^{-2z}\,\Xi,\\
 \Xi&:=-\big[\kappa(h'+\varpi h)+(c-1)\varpi^2+\varpi'\big].
 \end{aligned}
\end{equation}
The tail $h$ is chosen so that the residual $\Xi$ vanishes, or is small. The
linearization of the parameter equation \eqref{eq:At} at this curve has the rate
\[
 \mu:=2(c-1)+\frac{\varpi'}{\varpi^2}+\frac{\kappa h}{\varpi}.
\]
We write $\xi=x_1/x_0$ and $\ell=1+|\log\xi|$, as in Section~\ref{sec:tail}.

\medskip\noindent\textbf{Power laws.}
For $\nu>\frac12$ let
\begin{equation}\label{eq:Astar}
 A_*=\frac\nu{2\nu-1}\in\Big(\frac12,\infty\Big),\qquad
 \nu=\frac{A_*}{2A_*-1},
\end{equation}
\begin{equation}\label{eq:power-law}
 \varpi=\frac{A_*}{x_1},\qquad z=A_*\log\xi,\qquad e^{-z}=\xi^{-A_*},\qquad
 \frac{\varpi'}{\varpi^2}=-\frac1{A_*}.
\end{equation}
Then $-[(c-1)\varpi^2+\varpi']=A_*[1-(c-1)A_*]x_1^{-2}$. For $\nu\ne1$, that is
$A_*\ne1$, we take
\begin{equation}\label{eq:th-astar}
 h=\frac{a_*}{x_1},\qquad
 a_*=\frac{A_*[1-(c-1)A_*]}{\kappa(A_*-1)}
 =\frac{\nu\big((3-c)\nu-1\big)}{\kappa(2\nu-1)(1-\nu)},
\end{equation}
for which $h'+\varpi h=(A_*-1)a_*x_1^{-2}$ and $\Xi=0$. For $\nu=1$ we take
\begin{equation}\label{eq:th-resonance}
 h=\frac{(2-c)(1+\log\xi)}{\kappa x_1},
\end{equation}
for which $\kappa(h'+\varpi h)=\kappa x_1^{-1}(x_1h)'=(2-c)x_1^{-2}$ and $\Xi=0$.
In these cases
\begin{equation}\label{eq:th-mu}
 \mu=
 \begin{cases}
 \displaystyle\frac{(c-1)(A_*-1)^2+2-c}{A_*(A_*-1)}, &\nu\ne1,\\[4pt]
 (c-1)+(2-c)z, &\nu=1.
 \end{cases}
\end{equation}
Since $1<c<2$, we have $\mu>0$ for $\frac12<\nu<1$, $\mu\geq c-1$ for $\nu=1$ and
$z\geq0$, and $\mu<0$ for $\nu>1$.

\medskip\noindent\textbf{The logarithmic endpoint.}
For $a>0$ and $0<\zeta<\frac12$ let
\begin{equation}\label{eq:th-end-data}
 \begin{aligned}
 \varpi&=a\zeta x_1^{\zeta-1},
 & z&=a(x_1^\zeta-x_0^\zeta),\\
 x_1\varpi&=\zeta(z+ax_0^\zeta),
 & \frac{\varpi'}{\varpi^2}&=-\frac{1-\zeta}{x_1\varpi},
 \end{aligned}
\end{equation}
and take the two-term tail
\begin{equation}\label{eq:th-end-tail}
 h=-\frac{c-1}\kappa\varpi+\frac{(2-c)(1-\zeta)}{\kappa x_1}.
\end{equation}
Since $\varpi'=-(1-\zeta)\varpi/x_1$,
\[
 \begin{aligned}
 \kappa(h'+\varpi h)
 &=-(c-1)(\varpi'+\varpi^2)
   +(2-c)(1-\zeta)\Big(\frac\varpi{x_1}-\frac1{x_1^2}\Big)\\
 &=-(c-1)\varpi^2-\varpi'-\frac{(2-c)(1-\zeta)}{x_1^2}.
 \end{aligned}
\]
For $ax_0^\zeta\geq1$ and $z\geq0$,
$(z+ax_0^\zeta)^2\geq(ax_0^\zeta)^{1/2}(1+z)^{3/2}$. Therefore
\begin{equation}\label{eq:th-end-residual}
 \begin{aligned}
 \Xi&=\frac{(2-c)(1-\zeta)}{x_1^2},\\
 \frac\Xi{\varpi^2}
 &=\frac{(2-c)(1-\zeta)}{\zeta^2(z+ax_0^\zeta)^2}
 \leq\frac{(2-c)(1-\zeta)}{\zeta^2(ax_0^\zeta)^{1/2}}(1+z)^{-3/2}.
 \end{aligned}
\end{equation}
For fixed $a>0$ and $0<\zeta<\tfrac12$, take $x_0$ sufficiently large that
$ax_0^\zeta\geq 2(1-\zeta)/\zeta$. Then
\begin{equation}\label{eq:th-end-mu}
 \mu=(c-1)\Big[1-\frac{1-\zeta}{\zeta(z+ax_0^\zeta)}\Big]\geq\frac{c-1}2
 \qquad(z\geq0).
\end{equation}

\medskip\noindent\emph{Remark (Exact matching and the two-term tail).}
Since $(e^{a x_1^\zeta})'=\varpi e^{a x_1^\zeta}$, the profiles for which
$\Xi=0$ are
\[
 h(x_1)+ e^{-a x_1^\zeta}
 \left[C+\frac{(2-c)(1-\zeta)}{\kappa}
              \int_1^{x_1}\frac{e^{a y^\zeta}}{y^2}\,\dd y\right],
 \qquad C\in\R,
\]
where $h$ is the two-term tail in \eqref{eq:th-end-tail}. Applying
$\kappa(\partial_{x_1}+\varpi)$ to the correction gives
$(2-c)(1-\zeta)x_1^{-2}$, precisely the residual in \eqref{eq:th-end-residual}.
Moreover, by l'H\^opital's rule,
\[
 \lim_{x_1\to\infty}
 \frac{\displaystyle\int_1^{x_1}e^{a y^\zeta}y^{-2}\,\dd y}
      {e^{a x_1^\zeta}x_1^{-1-\zeta}}
 =\lim_{x_1\to\infty}\frac{1}{a\zeta-(1+\zeta)x_1^{-\zeta}}
 =\frac1{a\zeta}.
\]
Thus the first term omitted from \eqref{eq:th-end-tail} is asymptotic to
$\frac{(2-c)(1-\zeta)}{\kappa a\zeta}x_1^{-1-\zeta}$.

\medskip\noindent\textbf{Symbol bounds.}
For $x_1\geq x_0/8$ and every $j\geq0$, with $\mathcal C_j$ independent of
$x_0$,
\[
 |h^{(j)}(x_1)|\leq\mathcal C_j\,\varpi(x_1)\,x_1^{-j}\,\ell(x_1)^d,\qquad
 d=1\ \ (\nu=1),\qquad d=0\ \ \text{otherwise}.
\]
For the power laws with $\nu\ne1$, we have $h=(a_*/A_*)\varpi$. For $\nu=1$ we use
\[
 \big|\partial_{x_1}^j[(1+\log\xi)x_1^{-1}]\big|
 \leq\mathcal C_jx_1^{-1-j}\ell.
\]
At the endpoint $|\varpi^{(j)}|\leq j!\,\varpi x_1^{-j}$ and $x_1^{-1}\leq\varpi$
once $a\zeta(x_0/8)^\zeta\geq1$.

\subsection{The bootstrap}\label{subsec:bootstrap}

Fix a target and put $\varpi_0=\varpi(x_0)$. The decay exponent
$\gamma$ and logarithmic factor $\ell^d$ describe the tail.
The constants $A_0,\theta_0$ bound its initial scales in
\eqref{eq:law-data}, and $\mu_*$ is a positive lower bound for
$|\mu|$ on $x_1\geq x_0$. Their values are
\[
 \begin{array}{l@{\qquad}ccccc}
 \text{Target}&\gamma&A_0&\theta_0&d&\mu_*\\[2pt]\hline
 \rule{0pt}{3ex}\text{Power},\ \nu\ne1
   &1&\min\{A_*,1\}&1/2&0&|\mu|\\[3pt]
 \text{Power},\ \nu=1
   &1&1&1/2&1&c-1\\[3pt]
 \text{Logarithmic endpoint}
   &1-\zeta&1&(1-2\zeta)/2&0&(c-1)/2
 \end{array}
\]
Constants below may depend on the target, the profiles and the
cutoffs. They are uniform in $x_0$. For each target,
\begin{equation}\label{eq:law}
 \varpi=\varpi_0\xi^{-\gamma},\qquad z'=\varpi,\qquad z(x_0)=0,\qquad
 \frac{\varpi'}{\varpi^2}=-\frac\gamma{x_1\varpi},
\end{equation}
and, for $x_0$ large,
\begin{equation}\label{eq:law-data}
 x_0\varpi_0\geq A_0>\frac12,\qquad \varpi_0^2x_0\leq x_0^{-\theta_0}.
\end{equation}
Indeed, for the powers and the endpoint, respectively,
\[
 \begin{array}{lll}
 x_0\varpi_0=A_*, &\qquad&
 \varpi_0^2x_0=A_*^2x_0^{-1}\leq x_0^{-1/2},\\[3pt]
 x_0\varpi_0=a\zeta x_0^\zeta\geq1, &&
 \varpi_0^2x_0=(a\zeta)^2 x_0^{-(1-2\zeta)}
                 \leq x_0^{-(1-2\zeta)/2}.
 \end{array}
\]

Since $x_1\varpi=x_0\varpi_0\xi^{1-\gamma}$ is nondecreasing, for $x_1\geq x_0$,
\begin{equation}\label{eq:law-elementary}
 \begin{gathered}
 x_1\varpi\geq A_0,\qquad A_0\log\xi\leq z\leq\varpi_0(x_1-x_0),\qquad
 \ell\leq1+\frac z{A_0},\\
 \frac{A_0}{x_0}\leq\varpi_0\leq x_0^{-1/2},\qquad
 \int_{x_0}^\infty e^{-2z(x)}\dd x\leq\frac{x_0}{2A_0-1}.
 \end{gathered}
\end{equation}
By Section~\ref{subsec:explicit-laws}, with the sign $+$ for $\nu\leq1$ and the
endpoint (the \emph{attracting} cases) and $-$ for $\nu>1$ (the \emph{repelling}
case),
\begin{equation}\label{eq:tail-conditions}
 \begin{gathered}
 |h^{(j)}|\leq\mathcal C_j\varpi x_1^{-j}\ell^d
           \qquad\Big(x_1\geq\frac{x_0}8\Big),\\
 \sup_{x_1\geq x_0}(1+z)^{3/2}\frac{|\Xi|}{\varpi^2}=o(1),\qquad
 \pm\mu\geq\mu_*\qquad(x_1\geq x_0),
 \end{gathered}
\end{equation}
as $x_0\to\infty$; the residual vanishes for the power laws. In particular, for $x_1\geq x_0$,
\begin{equation}\label{eq:h-sizes}
 \Big|\frac{\kappa h}\varpi\Big|+\Big|\frac{\kappa h'}{\varpi^2}\Big|+|\mu|
 \leq C\ell^d.
\end{equation}

\smallskip\noindent\textbf{Scales, tail and data.}
Put
\begin{equation}\label{eq:derived}
 s_0=\frac1{\varpi_0},\qquad \tau=\frac{s}{s_0},\qquad
 c_*=\frac{A_0}{A_0+\gamma}\in\Big(\frac13,1\Big).
\end{equation}
The first bound in \eqref{eq:tail-conditions} is \eqref{eq:symbol-class}, and
\eqref{eq:law-data} gives \eqref{eq:tail-hyp} for $x_0$ large. Let $f$ be the
solution of \eqref{eq:zk} with the datum $f_0$ of \eqref{eq:tail-def}; recall
$\xt=(\varpi_0^2x_0)^{-1/2}\geq x_0^{\theta_0/2}$.
Proposition~\ref{prop:tail} with $C_1=10/(3c_*-1)$ gives the tail estimates on
$[0,10s_0/(3c_*-1)]$. For $|\varsigma|\leq\frac12$ set
\begin{equation}\label{eq:data}
 \begin{gathered}
 u_0^\varsigma=f_0+Q_{b_0}\big(\cdot-(x_0,0)\big)+h(x_0)R\big(\cdot-(x_0,0)\big),
 \qquad b_0=\varpi_0(1+\varsigma),\\
 (\la,x_1,b)(s_0)=(1,x_0,b_0),\qquad r(s_0)=h(x_0),\qquad\eps(s_0)=0.
 \end{gathered}
\end{equation}
These data are even in $x_2$, belong to $H^\infty$, and are continuous in
$\varsigma$ with values in $H^1$; the second line is their decomposition
\eqref{eq:decomposition} at $t=0$, since $f_0(x_0,0)=h(x_0)$. The time $s$ is
normalized by $s(0)=s_0$, that is $s(t)=s_0+\int_0^t\la^{-3}\dd t'$. By
\eqref{eq:tail-H1}, \eqref{eq:global-profile} and $|h(x_0)|\leq C\varpi_0$,
\begin{equation}\label{eq:data-close}
 \norm{u_0^\varsigma(\cdot+(x_0,0))-Q}_{H^1}
 \leq C\big[(\varpi_0^2x_0)^{1/4}+\varpi_0^{1/2}\big]\longrightarrow0
 \qquad(x_0\to\infty).
\end{equation}

\medskip\noindent\textbf{Bootstrap bounds.}
Along a decomposition \eqref{eq:decomposition}--\eqref{eq:ortho}, with
$\varpi,z,\xi,\ell$ evaluated at $x_1=x_1(s)$, let
\begin{equation}\label{eq:variables}
 \begin{gathered}
 \omega=\la\varpi(x_1),\qquad A=\frac b\omega,\qquad
 \mathcal E=b_s+cb^2+\kappa(r_s+2br),\\
 m_\la=\frac{\la_s}{\la}+b,\qquad v_\la=\frac{(x_1)_s}{\la}-1 .
 \end{gathered}
\end{equation}
On the curve of
Section~\ref{subsec:explicit-laws}, $A=1$, $m_\la=v_\la=0$ and
$\mathcal E=-e^{-2z}\Xi$. The energy estimate is used with
\begin{equation}\label{eq:S0}
 p=\frac94,\qquad \mathcal S=\omega^2\ell^{2d},
\end{equation}
and the errors in the parameter equations are measured by
\begin{equation}\label{eq:majorant}
 \begin{gathered}
 \mathcal R_*(0)=s_0^{-1/4}+
 \begin{cases}
  0, &\text{power laws},\\
  \dfrac{(2-c)(1-\zeta)}{\zeta^2(ax_0^\zeta)^{1/2}}, &\text{logarithmic endpoint},
 \end{cases}\\
 \mathcal R_*(z)=\frac{\mathcal R_*(0)}{(1+z)^{3/2}},\qquad
 \delta_*=\left[\frac8{\mu_*}
          +2\sqrt2\Big(\frac2{\mu_*}+\frac8{\mu_*^{5/2}}\Big)\right]\mathcal R_*(0).
 \end{gathered}
\end{equation}
The initial width $\delta_*$ and $\mathcal R_*(0)$ tend to zero as $x_0\to\infty$.
The function $\mathcal R_*$ is decreasing and
$\int_0^\infty\mathcal R_*\dd z=2\mathcal R_*(0)$. For constants
$C_E\geq1$ and $\delta_0>0$ chosen below, the bootstrap bounds are
\begin{equation}\tag{BS1}\label{BS1}
 x_1\geq x_0,\qquad \frac12\leq\la e^z\leq2,\qquad
 \frac{c_*}2\leq s\omega\leq2,
\end{equation}
\begin{equation}\tag{BS2}\label{BS2}
 \N\leq C_Es_0^{-3}\tau^{-p},\qquad\norm\eps_{H^1}\leq\delta_0,
\end{equation}
\begin{equation}\tag{BS3}\label{BS3}
 |A-1|\leq \frac{\delta_*}{(1+z)^{3/2}}.
\end{equation}
The choice of $p$ meets two requirements. By \eqref{eq:M-vs-N},
\eqref{BS1}--\eqref{BS2} and the bound on $\ell$ in \eqref{eq:bootstrap-time} below,
\[
 \begin{aligned}
 \frac{\M^{1/2}}{\omega}
 &\lesssim s\,\N^{1/2}
  \leq \sqrt{C_E}\,s_0^{-1/2}\tau^{1-p/2},\\
 \int_{s_0}^{s}s'^{\,p}\mathcal S(s')^2\,\dd s'
 &\lesssim s_0^{p-3}\int_1^\tau
       (\tau')^{p-4}(1+\log\tau')^{4d}\,\dd\tau'.
 \end{aligned}
\]
The first estimate gives decay for $p>2$. The integral in $\tau'$ is
bounded uniformly for $p<3$. With $p=9/4$, the gain in the first
estimate is $\tau^{-1/8}$.

\par\smallskip\noindent\emph{Order of the constants.}
First choose $C_0$ from the tail estimate \eqref{eq:C0}. With $p=9/4$
and this $C_0$, Proposition~\ref{prop:monotonicity} fixes $B,\delta_w,\nu^*$,
with $\nu^*$ sufficiently small for Lemma~\ref{lem:mod-energy}.
Lemma~\ref{lem:closing-eps} supplies a constant $C'$ independent of
$C_E,\delta_0,x_0$. We may take $C'\geq1$ and put
\[
 C_E=4C',\qquad
 \delta_0=\frac12\min\left\{\nu^*,\hat\nu,\frac{\nu_0}{2},
                                    \frac{\norm{\nabla Q}_{L^2}}{2}\right\}.
\]
Here $\hat\nu$ is the threshold in Lemma~\ref{lem:modulation}, and
$\nu_0,\varrho_0$ are those in Lemma~\ref{lem:decomposition}.
Finally, with $C_E$ and $\delta_0$ fixed, take $x_0$ sufficiently large
depending on the preceding choices. In particular, we require
\begin{equation}\label{eq:constants}
 \begin{gathered}
 \delta_*\leq\min\left\{\frac1{16},\frac{c_*}{48},
                          \frac{\mu_*}{4(c-1)}\right\},
 \qquad 2\big(\delta_*+3\mathcal R_*(0)\big)\leq\frac1{20},\\
 7\mathcal R_*(0)\leq\frac{c_*}{16},\qquad
 4\varpi_0\leq\min\left\{\frac{\varrho_0}2,b^*\right\},
 \end{gathered}
\end{equation}
where $b^*$ is the profile threshold in Section~\ref{sec:energy}.
Thus \eqref{BS3} implies $|A-1|\leq1/16$ and
$\omega/2\leq b\leq2\omega$.

\medskip\noindent\textbf{Decay of the scale and the bound on physical time.}
On every interval $[s_0,s_1]$ where \eqref{BS1} holds,
\begin{equation}\label{eq:bootstrap-time}
 \begin{gathered}
 \la\leq2\tau^{-c_*},\qquad \frac{c_*}4e^z\leq\tau\leq4e^{z/c_*},\\
 \ell\leq1+\frac z{A_0}\leq C(1+\log\tau),\qquad
 t(s)<\frac{8s_0}{3c_*-1}<\frac{10s_0}{3c_*-1} .
 \end{gathered}
\end{equation}
Indeed $\xi\leq e^{z/A_0}$ by \eqref{eq:law-elementary}, and
$e^z\leq2/\la$ by \eqref{BS1}. Hence
\[
 \varpi=\varpi_0\xi^{-\gamma}
 \geq\varpi_0 e^{-\gamma z/A_0}
 \geq\varpi_0(\la/2)^{\gamma/A_0}.
\]
Since $s\varpi_0=\tau$ and $1+\gamma/A_0=1/c_*$, we obtain
\[
 \tau\,2^{-\gamma/A_0}\la^{1/c_*}\leq s\la\varpi\leq2,
 \qquad \la\leq2\tau^{-c_*}.
\]
The two bounds on $\tau$ follow by using $\la\asymp e^{-z}$ in \eqref{BS1},
\[
 \frac{c_*}{2}\leq s\la\varpi\leq 2\tau e^{-z},\qquad
 \frac{\tau}{2}e^{-z/c_*}\leq s\la\varpi\leq2.
\]
Lastly, $\dd t/\dd s=\la^3$, $t(s_0)=0$ and $3c_*>1$ give
\[
 t(s)\leq 8s_0\int_1^\tau (\tau')^{-3c_*}\dd\tau'
       <\frac{8s_0}{3c_*-1}.
\]

\begin{proposition}[Bootstrap for the power laws and the logarithmic endpoint]\label{thm:construction}
For $x_0$ sufficiently large, there exists $\varsigma$ with
\[
 \varsigma=0\quad\text{in the attracting cases},\qquad
 |\varsigma|<\delta_*\quad\text{in the repelling case},
\]
such that the solution of \eqref{eq:zk} with datum \eqref{eq:data}
has finite maximal time $T$. It admits the decomposition
\eqref{eq:decomposition}--\eqref{eq:ortho} on $[0,T)$ with the initial
values \eqref{eq:data}. Furthermore $s([0,T))=[s_0,\infty)$, and
\eqref{BS1}--\eqref{BS3} hold throughout this interval. As $s\to\infty$,
\begin{enumerate}[label=(\roman*),leftmargin=*,itemsep=4pt]
\item the parameters satisfy
\[
 A\to1,\qquad \la e^{z(x_1)}\to\la_\infty\in(0,\infty),\qquad
 \frac{(x_1)_s}{\la}\to1;
\]
\item $x_1$ increases to $+\infty$, $\la\to0$, and $t\uparrow T$;
\item the radiation and the physical derivatives satisfy
\[
 \begin{gathered}
 \norm{\nabla\eps(s)}_{L^2(\R^2)}\longrightarrow0,\qquad
 \eps(s)\longrightarrow0\quad\text{in }H^1_{\mathrm{loc}}(\R^2),\\
 \la\norm{\nabla u}_{L^2}\to\norm{\nabla Q}_{L^2},\qquad
 \la\norm{u_{x_1}}_{L^2}\to\norm{Q_{x_1}}_{L^2}.
 \end{gathered}
\]
\end{enumerate}
\end{proposition}

In the following subsections, let $[s_0,s_1]$ be an interval on which the
$C^1$ decomposition with the initial values \eqref{eq:data} exists and
\eqref{BS1}--\eqref{BS3} hold, with $\varsigma=0$ in the attracting cases and
$|\varsigma|\leq\delta_*$ in the repelling case.
Constants $C$ are independent of $C_E$ unless stated. The case $s_1=s_0$ is allowed. Derivatives at $s_0$ and
at $s_1$ are one-sided, unless the decomposition is defined on a neighborhood;
the estimates of Lemmas~\ref{lem:regime-energy} and~\ref{lem:errors} and the
inequality \eqref{eq:outgoing} are pointwise in $s$, and hold at every
$s\in[s_0,s_1]$ at which the parameters are differentiable.

\subsection{Consequences of the bootstrap bounds}\label{subsec:consequences}

\begin{lemma}[Tail estimates for the bootstrap]\label{lem:tail-input}
At a decomposition time $s$ assume
\[
 x_1\geq x_0,\qquad\frac12\leq\la e^z\leq2,\qquad|b|\leq2\omega,\qquad
 0\leq t\leq 10s_0/(3c_*-1).
\]
For $x_0$ large, with $\varpi,\xi,\ell,z$ evaluated at $x_1$:
\begin{enumerate}[label=(T\arabic*),ref=(T\arabic*),leftmargin=*,itemsep=4pt]
\item\label{tail:T1} $q\leq C\omega\ell^d$,\qquad $\mathcal T_0\leq C\omega^2\ell^d$,\qquad
 $\mathcal T_Q+|\theta|\leq C\omega^2\varpi_0e^{-z}$;
\item\label{tail:T2} $\dfrac{|f(t,x_1,0)-h(x_1)|}{\varpi}
 +\dfrac{|f_{x_1}(t,x_1,0)-h'(x_1)|}{\varpi^2}
 \leq C\varpi_0^{3/2}(1+z)^{-3/2}$;
\item\label{tail:T3} $\delta_F\leq C\varpi_0$;
\item\label{tail:T4} $\sup_{t\geq0}\big(\norm{f(t)}_{H^1}+\norm{f(t)}_{L^4}\big)
 \leq C(\varpi_0^2x_0)^{1/4}$; in particular $d_f\leq C(\varpi_0^2x_0)^{1/4}$ in
 Lemma~\ref{lem:global-control}.
\end{enumerate}
In particular there is $C_0\geq1$, depending only on the target, such that
\begin{equation}\label{eq:C0}
 q^2+\mathcal T_0+\mathcal T_Q+|\theta|\leq C_0\,\omega^2\ell^{2d}.
\end{equation}
\end{lemma}
\begin{proof}
\ref{tail:T4} is \eqref{eq:tail-H1}. For the rest, recall
$\mathcal P_0=\{x_1\geq x_0/4,\ |x_2|\leq2\xt\}$. Since
$\varpi_0x_0^{-j}(x_0/x_1)^{\gamma+j}=\varpi(x_1)x_1^{-j}$,
\eqref{eq:tail-global}--\eqref{eq:tail-plateau} read, for $0\leq t\leq 10s_0/(3c_*-1)$,
\begin{equation}\label{eq:core-bounds}
 \begin{aligned}
 &\norm{\partial_{x_1}^j\partial_{x_2}^kf(t)}_{L^\infty}
   \leq C\varpi_0x_0^{-j}\xt^{-k},\qquad\norm{f_t(t)}_{L^\infty}\leq C\varpi_0^3
   &&(j+k\leq3),\\
 &|\partial_{x_1}^jf(t,x)|\leq C\varpi(x_1)x_1^{-j}\ell(x_1)^d
   &&(x\in\mathcal P_0,\ j\leq3),\\
 &|\partial_{x_1}^j\partial_{x_2}^kf(t,x)|
   \leq C\varpi_0^6x_0^{-j}\xt^{-k}\Big(\frac{x_0}{x_1}\Big)^5
   &&(x\in\mathcal P_0,\ k\geq1,\ j+k\leq3),\\
 &|\partial_{x_1}^j(f(t,x)-h(x_1))|
   \leq C\varpi_0^2x_0^{-1-j}\Big(\frac{x_0}{x_1}\Big)^{3\gamma+\frac12+j}
   &&(x\in\mathcal P_0,\ j\leq1).
 \end{aligned}
\end{equation}
We use repeatedly \eqref{eq:law-elementary}, $\la\leq2e^{-z}\leq2$,
$x_0^{-1}\leq\varpi_0/A_0$ and $\xt^{-2}=\varpi_0^2x_0$.

\smallskip\noindent\emph{Proof of \ref{tail:T2}.} The point $(x_1,0)$ lies in $\mathcal P_0$. Dividing the
last line of \eqref{eq:core-bounds} by $\varpi=\varpi_0\xi^{-\gamma}$ for $j=0$,
and by $\varpi^2$ for $j=1$,
\[
 \frac{|f-h|}\varpi+\frac{|f_{x_1}-h'|}{\varpi^2} \leq C\Big[\frac{\varpi_0}{x_0}\xi^{-2\gamma-\frac12} +\frac1{x_0^2}\xi^{-\gamma-\frac32}\Big] \leq C\frac{\varpi_0}{x_0}\xi^{-2\gamma-\frac12},
\]
since $x_0^{-1}\leq\varpi_0/A_0$ and $\gamma\leq1$.
Moreover $1+z\leq3x_0\varpi_0\xi$, so that
\[
 \frac{\varpi_0}{x_0}\xi^{-2\gamma-\frac12}(1+z)^{3/2}
 \leq C\varpi_0^{5/2}x_0^{1/2}\xi^{1-2\gamma}\leq C\varpi_0^{3/2}.
\]

\par\smallskip\noindent\emph{Bounds near and far from the soliton.} Write
$x'=(x_1+\la y_1,\la y_2)$, so that
$\partial_y^\beta F(s,y)=\la^{1+|\beta|}(\partial^\beta f)(t,x')$, and let
\[
 \mathcal C=\Big\{y:\ |y_1|\leq\frac{x_1}{2\la},\ |y_2|\leq\frac{2\xt}\la\Big\}.
\]
For $y\in\mathcal C$, $x'\in\mathcal P_0$ and $\frac12\xi\leq x_1'/x_0\leq\frac32\xi$,
hence $\varpi(x_1')\leq2\varpi$ and $\ell(x_1')\leq2\ell$. By
\eqref{eq:core-bounds},
\begin{equation}\label{eq:core}
 \sum_{1\leq|\beta|\leq3}|\partial_y^\beta F(s,y)|\leq C\omega^2\ell^d,\qquad
 \sum_{|\beta|=2}|\partial_y^\beta F(s,y)|\leq C\omega^2\frac\la{x_0}
 \qquad(y\in\mathcal C).
\end{equation}
For $1\leq j\leq3$, the pure $y_1$ derivatives satisfy
\[
 |\partial_{y_1}^j F|
 \leq C\la^{1+j}\varpi x_1^{-j}\ell^d
 = C\omega^2\ell^d\left(\frac{\la}{x_1}\right)^{j-1}
                         \frac1{x_1\varpi}.
\]
Here $x_1\varpi\geq A_0$, $\la\leq2\leq x_1$, and $\ell^d\leq\xi$
for $\xi\geq1$. In particular, when $j=2$, the factor
$\ell^d/x_1$ is at most $1/x_0$. For $k\geq1$ and $j+k\leq3$,
the plateau gives
\[
 |\partial_{y_1}^j\partial_{y_2}^kF| \leq C\la^{1+j+k}\varpi_0^6 x_0^{-j}\xt^{-k}\xi^{-5} \leq C\omega^2\la^{j+k-1}\varpi_0^4 .
\]
We used $\omega^2=\la^2\varpi_0^2\xi^{-2\gamma}$,
$x_0,\xt\geq1$ and $2\gamma\leq2$. Since $\varpi_0^4\leq x_0^{-2}$,
this proves both bounds in \eqref{eq:core}.

Outside $\mathcal C$, one has $|y|\geq\xt/\la$, since $2\xt\leq x_0$
for $x_0$ large. The global estimate in \eqref{eq:core-bounds} gives
\[
 |r|+\sum_{|\beta|\leq3}|\partial_y^\beta F(s,y)|\leq C\la\varpi_0.
\]
The exponential weight supplies the additional small factor
\begin{equation}\label{eq:exterior}
 \la\varpi_0 e^{-\iota\xt/(2\la)}\leq\omega^2\varpi_0e^{-z}.
\end{equation}
Indeed $\la^{-1}\geq e^z/2\geq(1+z)/2$, whereas
\[
 \la\varpi^2e^{-z}
 \geq\tfrac12\varpi_0^2 e^{-(2+2\gamma/A_0)z}
 \geq\tfrac12\varpi_0^2 e^{-(2+2/A_0)z}.
\]
As $\xt\geq x_0^{\theta_0/2}$ and $\varpi_0\geq A_0/x_0$, we may take
$x_0$ large enough that
\[
 \frac{\iota\xt}{4}\geq
 \max\left\{2+\frac2{A_0},\,\log\frac2{\varpi_0^2}\right\}.
\]
It follows that
$e^{-\iota\xt/(2\la)}\leq e^{-\iota\xt(1+z)/4}
 \leq\la\varpi^2e^{-z}$, giving \eqref{eq:exterior}.

\par\smallskip\noindent\emph{Proof of \ref{tail:T1}.}
At $(x_1,0)$, the second line of \eqref{eq:core-bounds} with $j=0$ gives
$|r|=\la|f(t,x_1,0)|\leq C\la\varpi\ell^d$. Since $\omega=\la\varpi$ and $\ell^d\geq1$,
\[
 q=|b|+|r|\leq 2\omega+C\omega\ell^d\leq C\omega\ell^d.
\]

For $y\in\mathcal C$, convexity gives $[0,y]\subset\mathcal C$, so \eqref{eq:core} yields
\[
 |H(s,y)|=|F(s,y)-F(s,0)|
 =\left|\int_0^1 y\cdot\nabla_y F(s,\rho y)\,\dd\rho\right|
 \leq C\omega^2\ell^d|y|.
\]
For $1\leq|\beta|\leq3$, $\partial_y^\beta H=\partial_y^\beta F$.
Using \eqref{eq:exterior} and
$e^{-\iota\langle y\rangle}(1+|y|)\leq Ce^{-\iota|y|/2}$, we obtain
\[
 e^{-\iota\langle y\rangle}\sum_{|\beta|\leq3}|\partial_y^\beta H(s,y)|
 \leq\begin{cases}
 C\omega^2\ell^d,&y\in\mathcal C,\\
 C\la\varpi_0e^{-\iota\xt/(2\la)}\leq C\omega^2\varpi_0e^{-z},&y\notin\mathcal C.
 \end{cases}
\]
Thus $\mathcal T_0\leq C\omega^2\ell^d$.

For $\mathcal T_Q$, the segment $[0,y]$ is contained in $\mathcal C$
when $y\in\mathcal C$. Since $F_{y_2}(s,0)=0$, Taylor's formula and
\eqref{eq:core} give
\[
 |H(s,y)-F_{y_1}(s,0)y_1| \leq \tfrac12 |y|^2\sup_{\mathcal C}|\nabla_y^2 F| \leq C\omega^2\frac{\la}{x_0}|y|^2 \leq C\omega^2\varpi_0e^{-z}|y|^2 .
\]
On the complement, $|H(s,y)-F_{y_1}(s,0)y_1|\leq C\la\varpi_0(1+|y|)$.
Since $Q^2|Q_{y_1}|(1+|y|)^2\leq Ce^{-5|y|/2}$ and $\iota\leq1$,
\[
 \mathcal T_Q\leq C\omega^2\varpi_0e^{-z}
 +C\la\varpi_0\int_{|y|\geq\xt/\la}e^{-5|y|/2}\dd y
 \leq C\omega^2\varpi_0e^{-z}+C\la\varpi_0e^{-2\xt/\la}
 \leq C\omega^2\varpi_0e^{-z}.
\]
To bound $\theta=\la^4f_t(t,x_1,0)$, evaluate
$f_t=-f_{x_1x_1x_1}-f_{x_1x_2x_2}-3f^2f_{x_1}$ at the center.
The three terms in \eqref{eq:core-bounds} give
\[
 \frac{|\theta|}{\omega^2}
 \leq C\la^2\left[
      \frac{\ell^d}{\varpi x_1^3}
      +\varpi_0^6\xi^{2\gamma-5}
      +\frac{\varpi\ell^{3d}}{x_1}\right],
\]
where the middle term uses $x_0^{-1}\xt^{-2}=\varpi_0^2$.
Since $x_1\varpi\geq A_0$, $\ell^d\leq\xi$,
$\ell^{3d}\lesssim\xi^{1+\gamma}$ and $\varpi_0^5x_0\leq1$,
\[
 \frac{\ell^d}{\varpi x_1^3}\lesssim x_0^{-2},\qquad
 \varpi_0^6\xi^{2\gamma-5}\leq\frac{\varpi_0}{x_0},\qquad
 \frac{\varpi\ell^{3d}}{x_1}
 =\frac{\varpi_0}{x_0}\xi^{-1-\gamma}\ell^{3d}
 \lesssim\frac{\varpi_0}{x_0}.
\]
Using $x_0^{-1}\leq\varpi_0/A_0$ and $\la\leq2e^{-z}$ now yields
$|\theta|\leq C\omega^2\varpi_0e^{-z}$. This completes \ref{tail:T1}, and
\eqref{eq:C0} follows since $\varpi_0e^{-z}\leq1\leq\ell$.

\par\smallskip\noindent\emph{Proof of \ref{tail:T3}.} By \eqref{eq:deltaF} and the first line of
\eqref{eq:core-bounds},
\[
 \delta_F=\la\norm{f(t)}_{L^\infty}+\la\norm{\nabla f(t)}_{L^\infty}
 +\la^4\norm{f_t(t)}_{L^\infty}\leq C\la\varpi_0\leq C\varpi_0.\qedhere
\]
\end{proof}

\begin{lemma}\label{lem:regime-energy}
On $[s_0,s_1]$, for $x_0$ large:
\begin{enumerate}[label=(\roman*),leftmargin=*,itemsep=4pt]
\item The parameters and the physical time satisfy
 \[
 \begin{gathered}
 \frac{c_*}{2s}\leq\omega\leq\frac2s,\qquad
 \frac\omega2\leq b\leq2\omega,\qquad \frac b\la\leq\frac2{s_0},\\
 s\la\geq\frac{c_*s_0}2,\qquad t<10s_0/(3c_*-1).
 \end{gathered}
 \]
 Lemma~\ref{lem:tail-input} applies, and
 \[
 \begin{gathered}
 q\leq C\omega\ell^d\leq C\varpi_0,\qquad
 \mathcal S\leq C\varpi_0^2\la,\\
 q^2+\mathcal T_0+\mathcal T_Q+|\theta|\leq C_0\mathcal S.
 \end{gathered}
 \]
\item The hypothesis $\norm\eps_{L^2}+q+\mathcal T_0\leq\hat\nu$ of
 Lemma~\ref{lem:modulation} and the hypotheses {\rm(H1)--(H4)} of
 Proposition~\ref{prop:monotonicity} hold, with the constant $C_0$ of
 \eqref{eq:C0} and $\mathcal S=\omega^2\ell^{2d}$, which is continuous with values
 in $[0,1]$.
\end{enumerate}
\end{lemma}
\begin{proof}
(i) By \eqref{BS1}, \eqref{BS3} and \eqref{eq:bootstrap-time},
\[
 \frac{c_*}{2s}\leq\omega\leq\frac2s,\qquad
 |A-1|\leq\frac1{16},\qquad
 \frac b\la=A\varpi\leq2\varpi_0,\qquad
 s\la=\frac{s\omega}{\varpi}\geq\frac{c_*}{2\varpi_0}.
\]
The bound on physical time is \eqref{eq:bootstrap-time}. Thus Lemma~\ref{lem:tail-input} applies. Its estimate \ref{tail:T1} and
\eqref{eq:C0} give $q\lesssim\omega\ell^d$ and
$q^2+\mathcal T_0+\mathcal T_Q+|\theta|\leq C_0\mathcal S$. Also
\[
 \begin{aligned}
 \mathcal S/\la
 &=\la\varpi^2\ell^{2d}
 \leq2\varpi_0^2 e^{-z}(1+z/A_0)^{2d}\leq C\varpi_0^2,\\
 \omega\ell^d
 &\leq2\varpi_0e^{-z}(1+z/A_0)^d\leq C\varpi_0.
 \end{aligned}
\]

\smallskip\noindent(ii) By (i) and \eqref{BS2},
\[
 \norm\eps_{L^2}+q+\mathcal T_0\leq\delta_0+C\varpi_0\leq\hat\nu.
\]
For (H1), we have
\[
 0<\la\leq2,\qquad 0\leq b\leq2\varpi_0\la\leq\nu^*\la,\qquad
 s\la\geq\frac{c_*s_0}2\geq\frac1{\nu^*}.
\]
For (H2), use
$\la\geq c_*/(2\tau)$, $p>2$, and \eqref{BS2}:
\[
 \norm\eps_{L^2}\leq\delta_0\leq\nu^*,\qquad
 \frac{\N}{\la^2}\leq \frac{4C_E}{c_*^2}s_0^{-3}\tau^{2-p}
 \leq\frac{4C_E}{c_*^2}s_0^{-3}\leq(\nu^*)^2 .
\]
For (H3), part (i) gives
\[
 \mathcal S\leq C\varpi_0^2\la\leq\nu^*\la,\qquad
 \mathcal S\leq1,\qquad q^2+\mathcal T_0+|\theta|\leq C_0\mathcal S.
\]
Finally, $\delta_F\leq C\varpi_0\leq\nu^*$ by \ref{tail:T3}, which gives (H4).
\end{proof}

\begin{lemma}[Improved radiation bounds]\label{lem:closing-eps}
There is $C'$, depending on the target but not on $C_E$, such that, for
$x_0$ large, on $[s_0,s_1]$
\begin{equation}\label{eq:energy-gain}
 \N\leq C's_0^{-3}\tau^{-p},\qquad\norm\eps_{H^1}\leq\frac{\delta_0}2.
\end{equation}
\end{lemma}
\begin{proof}
Since $\eps(s_0)=0$, Lemma~\ref{lem:regime-energy}(ii) and \eqref{eq:energy-decay}, applied on
$[s_0,s_1]$ in place of $[s_1,s_2]$, give
\[
 \N(s)\leq Cs^{-p}\int_{s_0}^ss'^{\,p}\mathcal S(s')^2\dd s'.
\]
By
Lemma~\ref{lem:regime-energy}(i) and \eqref{eq:bootstrap-time},
$\mathcal S^2=\omega^4\ell^{4d}\leq Cs^{-4}(1+\log\tau)^{4d}$, and $p-4=-\frac74$, so
\[
 s^{-p}\int_{s_0}^ss'^{\,p}\mathcal S^2\dd s'
 \leq Cs^{-p}s_0^{p-3}\int_1^\infty(\tau')^{-7/4}(1+\log\tau')^{4d}\dd\tau'
 \leq Cs_0^{-3}\tau^{-p}.
\]
This is the first bound of \eqref{eq:energy-gain}.

For the second we apply
Lemma~\ref{lem:global-control}. Mass and energy are locally Lipschitz on $H^1$
and $E(Q)=0$, so \eqref{eq:data-close} gives
\[
 |\alpha|+|E_0|\leq C\big[(\varpi_0^2x_0)^{1/4}+\varpi_0^{1/2}\big].
\]
By \ref{tail:T4}, \ref{tail:T1} and \eqref{eq:M-vs-N},
\[
 d_f\leq C(\varpi_0^2x_0)^{1/4},\qquad q\leq C\varpi_0,\qquad
 \la\leq2,\qquad \M\leq C\N\leq CC's_0^{-3}.
\]
For $x_0$ large, $\alpha\leq\alpha_0$ and
$q+d_f\leq\alpha_0$; since $(\eps,Q)=0$ by \eqref{eq:ortho},
\eqref{eq:global-L2}--\eqref{eq:global-H1} yield
\[
 \norm\eps_{H^1}^2\leq C\big[(\varpi_0^2x_0)^{1/4}+\varpi_0^{1/2}+s_0^{-3}\big]
 \leq\frac{\delta_0^2}4
\]
for $x_0$ large.
\end{proof}

With $C_E=4C'$, \eqref{eq:energy-gain} improves \eqref{BS2} to
\begin{equation}\tag{BS2$'$}\label{BS2p}
 \N\leq C's_0^{-3}\tau^{-p}=\frac{C_E}4s_0^{-3}\tau^{-p},\qquad
 \norm\eps_{H^1}\leq\frac{\delta_0}2.
\end{equation}

\subsection{The parameter equations}\label{subsec:deviation}

Below, $f,f_{x_1}$ are evaluated at $(t(s),x_1(s),0)$ and $h,\varpi,z$ at
$x_1(s)$. By \eqref{eq:variables} and \eqref{eq:law},
\[
 \begin{gathered}
 \frac{\la_s}\la=-A\omega+m_\la,\qquad z_s=(1+v_\la)\omega,\\
 \frac{\omega_s}\omega=-A\omega+m_\la-(1+v_\la)\frac{\gamma\omega}{x_1\varpi},
 \end{gathered}
\]
and, since $r=\omega f/\varpi$ and $F_{y_1}(s,0)=\omega^2f_{x_1}/\varpi^2$, the
identity \eqref{eq:trace} reads
\[
 r_s+2br=(A\omega+m_\la)\,\omega\frac f\varpi
 +(1+v_\la)\,\omega^2\frac{f_{x_1}}{\varpi^2}+\theta.
\]
Inserting $b_s=\mathcal E-cb^2-\kappa(r_s+2br)$ in
$A_s=b_s/\omega-A\omega_s/\omega$, we obtain
\begin{equation}\label{eq:deviation}
 \begin{aligned}
 A_s={}&\omega\Big[(1-c)A^2-\frac{\kappa Af}\varpi
 -(1+v_\la)\Big(\frac{\kappa f_{x_1}}{\varpi^2}-\frac{\gamma A}{x_1\varpi}\Big)\Big]
 \\[-1pt]
 &\quad -m_\la\Big(A+\frac{\kappa f}\varpi\Big)+\frac{\mathcal E-\kappa\theta}\omega,\\[3pt]
 (\log\la+z)_s={}&-z_s(A-1)+m_\la+v_\la\omega A.
 \end{aligned}
\end{equation}
\smallskip\noindent\emph{Expansion about $A=1$.}
For $|v_\la|<1$, $z_s=(1+v_\la)\omega>0$. Dividing the first equation
in \eqref{eq:deviation} by $z_s$ gives
\[
 \begin{aligned}
 \frac{A_s}{z_s}
 &=\frac{(1-c)A^2-\kappa Af/\varpi}{1+v_\la}
    -\frac{\kappa f_{x_1}}{\varpi^2}+\frac{\gamma A}{x_1\varpi}\\
 &\quad-\frac{m_\la}{\omega}\,\frac{A+\kappa f/\varpi}{1+v_\la}
       +\frac{\mathcal E-\kappa\theta}{(1+v_\la)\omega^2}.
 \end{aligned}
\]
Here $\mathcal E$ is the modulation error estimated in \eqref{eq:projected}.
Insert $f=h+(f-h)$, $f_{x_1}=h'+(f_{x_1}-h')$ and
$(1+v_\la)^{-1}=1-v_\la/(1+v_\la)$. The terms determined by the
prescribed tail and $A$ give
\[
 \begin{aligned}
 &(1-c)A^2-\Big(\frac{\kappa h}{\varpi}-\frac{\gamma}{x_1\varpi}\Big)A
                 -\frac{\kappa h'}{\varpi^2}\\
 &\quad=(1-c)-\frac{\kappa h}{\varpi}+\frac{\gamma}{x_1\varpi}
                 -\frac{\kappa h'}{\varpi^2}\\
 &\qquad-\Big[2(c-1)+\frac{\kappa h}{\varpi}
                      -\frac{\gamma}{x_1\varpi}\Big](A-1)
                 -(c-1)(A-1)^2\\
 &\quad=\frac{\Xi}{\varpi^2}-\mu(A-1)-(c-1)(A-1)^2,
 \end{aligned}
\]
where the last equality uses $\varpi'=-\gamma\varpi/x_1$ and
\eqref{eq:power-matching}. Thus the constant term is precisely the
residual of the prescribed law. Multiplying by $z_s$ yields
\begin{equation}\label{eq:At}
 \begin{aligned}
 (A-1)_s&=z_s\Big[-\mu(A-1)-(c-1)(A-1)^2+\frac\Xi{\varpi^2}+\Rcal\Big],\\
 \Rcal&=-\frac{v_\la}{1+v_\la}\Big[(1-c)A^2-\frac{\kappa Ah}\varpi\Big]
 -\frac{\kappa A}{1+v_\la}\,\frac{f-h}\varpi
 -\kappa\,\frac{f_{x_1}-h'}{\varpi^2}\\
 &\quad-\frac{m_\la}\omega\,\frac{A+\kappa f/\varpi}{1+v_\la}
 +\frac{\mathcal E-\kappa\theta}{(1+v_\la)\omega^2}.
 \end{aligned}
\end{equation}

\begin{lemma}\label{lem:errors}
On $[s_0,s_1]$, for $x_0$ large,
\begin{equation}\label{eq:errors}
 |v_\la|+\frac{|m_\la|}\omega+\frac{|\mathcal E|+|\theta|}{\omega^2}
 +|\Rcal|+\frac{|\Xi|}{\varpi^2}\leq\mathcal R_*(z).
\end{equation}
In particular $|v_\la|\leq\frac14$, $(x_1)_s\geq\frac34\la$ and
$z_s\geq\frac34\omega$.
\end{lemma}
\begin{proof}
By \eqref{eq:M-vs-N}, \eqref{BS2} and Lemma~\ref{lem:regime-energy}(i),
\[
 \M+\Mt\leq CC_Es_0^{-3}\tau^{-9/4},\qquad
 \frac1\omega\leq\frac{2s_0\tau}{c_*},\qquad \norm\eps_{L^2}\leq1.
\]
In particular, for $\sqrt{C_E}s_0^{-1/2}\leq1$,
\[
 \frac{\M^{1/2}}{\omega}
 \lesssim\sqrt{C_E}s_0^{-1/2}\tau^{-1/8},\qquad
 \frac{\Mt}{\omega^2}
 \lesssim C_Es_0^{-1}\tau^{-1/4}
 \lesssim\sqrt{C_E}s_0^{-1/2}\tau^{-1/8}.
\]
The rough modulation
estimate \eqref{eq:rough}, with \ref{tail:T1} and $\omega\leq2\varpi_0\leq1$,
therefore gives
\[
 \begin{aligned}
 |v_\la|+\frac{|m_\la|}{\omega}
 &\lesssim\frac{\M^{1/2}+q^2+\mathcal T_0+|\theta|+\Mt}{\omega}\\
 &\lesssim\sqrt{C_E}s_0^{-1/2}\tau^{-1/8}+\omega\ell^{2d}.
 \end{aligned}
\]
For the projected equation \eqref{eq:projected}, use
$q\lesssim\omega\ell^d$ and $\mathcal T_0\lesssim\omega^2\ell^d$:
\[
 \begin{aligned}
 \frac{|\mathcal E|+|\theta|}{\omega^2}
 &\lesssim\frac{q\M^{1/2}+\Mt+q^3+q\mathcal T_0+
                   \mathcal T_0^2+\mathcal T_Q+|\theta|}{\omega^2}\\
 &\lesssim \sqrt{C_E}s_0^{-1/2}\tau^{-1/8}\ell^d
                 +\omega\ell^{3d}+\varpi_0e^{-z}.
 \end{aligned}
\]
For $x_0$ sufficiently large the bound on $|v_\la|$ is less than $1/4$
uniformly on the interval. In \eqref{eq:At} the coefficients of
$v_\la$ and $m_\la/\omega$ are then bounded by $C\ell^d$, by
\eqref{eq:h-sizes}, \ref{tail:T2}, and $|A|\leq2$. Hence
\[
 |\Rcal|\lesssim
 \ell^d\left(|v_\la|+\frac{|m_\la|}{\omega}\right)
 +\frac{|\mathcal E|+|\theta|}{\omega^2}
 +\varpi_0^{3/2}(1+z)^{-3/2}.
\]
To compare with the prescribed error, \eqref{eq:bootstrap-time} gives
$\tau^{-1/8}\lesssim e^{-z/8}$, $\omega\leq2\varpi_0e^{-z}$ and
$\ell\leq1+z/A_0$. Thus
\[
 \begin{aligned}
 \tau^{-1/8}\ell^{2d}&\lesssim (1+z)^{-3/2},\\
 \omega\ell^{3d}+\varpi_0e^{-z}
       &\lesssim \varpi_0(1+z)^{-3/2}.
 \end{aligned}
\]
Since $\varpi_0=s_0^{-1}$, adding the estimate on $|\Xi|/\varpi^2$
in \eqref{eq:tail-conditions} bounds the whole left side of
\eqref{eq:errors} by
\[
  \frac{C\sqrt{C_E}s_0^{-1/2}}{(1+z)^{3/2}}+\frac{|\Xi|}{\varpi^2}
 \leq\mathcal R_*(z),
\]
using \eqref{eq:th-end-residual} at the endpoint, $\Xi=0$ for the power laws,
and $C\sqrt{C_E}\leq s_0^{1/4}$. Now $(x_1)_s=(1+v_\la)\la$
and $z_s=(1+v_\la)\omega$ give the final two inequalities.
\end{proof}

\begin{lemma}[Improved parameter bounds and the outgoing boundary]\label{lem:closing-parameters}
On $[s_0,s_1]$, for $x_0$ large:
\begin{enumerate}[label=(\roman*),leftmargin=*,itemsep=4pt]
\item $e^{-1/20}\leq\la e^z\leq e^{1/20}$ and
 $\frac34c_*\leq s\omega\leq\frac32$;
\item in the attracting cases, $|A-1|\leq\dfrac{\delta_*}{2(1+z)^{3/2}}$;
\item in the repelling case, at every $s$ with
 $|A(s)-1|=\frac{\delta_*}{(1+z(s))^{3/2}}$,
\begin{equation}\label{eq:outgoing}
 \frac{\dd}{\dd s}\Big[|A-1|-\delta_*(1+z)^{-3/2}\Big]\geq5z_s\mathcal R_*(z)>0.
\end{equation}
\end{enumerate}
\end{lemma}
\begin{proof}
\emph{The scale.} By \eqref{eq:deviation}, \eqref{eq:errors}, $|A|\leq2$,
$\omega\leq\frac43z_s$ and \eqref{BS3},
\[
 \begin{aligned}
 |(\log\la+z)_s|
 &\leq z_s|A-1|+\frac43z_s\Big(\frac{|m_\la|}\omega+2|v_\la|\Big)\\
 &\leq\big(\delta_*+3\mathcal R_*(0)\big)\frac{z_s}{(1+z)^{3/2}} .
 \end{aligned}
\]
Since $\la e^z=1$ at $s_0$ and $z_s>0$, \eqref{eq:constants} gives
\[
 |\log(\la e^z)|\leq\big(\delta_*+3\mathcal R_*(0)\big)
 \int_0^\infty\frac{\dd z}{(1+z)^{3/2}}
 =2\big(\delta_*+3\mathcal R_*(0)\big)\leq\frac1{20}.
\]

\par\smallskip\noindent\emph{Bounds on $s\omega$.} Since $z_s=(1+v_\la)\omega$, the equation
for $\omega_s$ yields
\[
 \frac{\mathrm{d}(s\omega)}{\mathrm{d}z}
 =1-\left(1+\frac{\gamma}{x_1\varpi}\right)s\omega
   +\frac{-(A-1)s\omega+sm_\la+v_\la(s\omega-1)}{1+v_\la}.
\]
By \eqref{BS1}, \eqref{BS3} and \eqref{eq:errors}, we have
$s|m_\la|=(s\omega)|m_\la|/\omega\leq2\mathcal R_*(0)$.
Hence the last term has absolute value at most
\[
 \tfrac43\big(2\delta_*+5\mathcal R_*(0)\big)
 \leq 3\delta_*+7\mathcal R_*(0)\leq c_*/8.
\]
Since $1\leq 1+\gamma/(x_1\varpi)\leq 1/c_*$, the two boundary values give
\[
 \begin{aligned}
 s\omega=\tfrac34 c_*&\quad\Longrightarrow\quad
      \frac{\mathrm{d}(s\omega)}{\mathrm{d}z}\geq \tfrac14-\tfrac18c_*>0,\\
 s\omega=\tfrac32&\quad\Longrightarrow\quad
      \frac{\mathrm{d}(s\omega)}{\mathrm{d}z}\leq-\tfrac12+\tfrac18c_*<0 .
 \end{aligned}
\]
The initial value $s_0\varpi_0=1$ lies strictly between these levels.
Since $z_s>0$, a first contact contradicts the corresponding derivative
bound. This proves (i).

\par\smallskip\noindent\emph{Attracting cases.} Here $\mu\geq\mu_*$, $A(s_0)=1$, and
$(c-1)|A-1|\leq(c-1)\delta_*\leq\frac{\mu_*}4$. Since $A\in C^1$, $|A-1|$ is
Lipschitz; multiplying \eqref{eq:At} by $\operatorname{sgn}(A-1)$ and using
\eqref{eq:errors},
\[
 \frac{\dd}{\dd s}|A-1|\leq z_s\Big[-\frac{\mu_*}2|A-1|+\mathcal R_*(z)\Big]
 \qquad\text{a.e.}
\]
Integrating with the factor $e^{\mu_*z/2}$ from $s_0$, where $z=0$,
\[
 \begin{aligned}
 |A-1|&\leq\int_0^ze^{-\frac{\mu_*}2(z-z')}\mathcal R_*(z')\dd z'\\
 &\leq\sqrt2\Big(\frac2{\mu_*}+\frac8{\mu_*^{5/2}}\Big)\mathcal R_*(z)
 \leq\frac{\delta_*}{2(1+z)^{3/2}}.
 \end{aligned}
\]
For the second inequality we used
$(1+z)^{3/2}\leq\sqrt2\,[(1+z')^{3/2}+(z-z')^{3/2}]$ and
\[
 \int_0^\infty e^{-\frac{\mu_*}2v}\big(1+v^{3/2}\big)\dd v
 =\frac2{\mu_*}+\Gamma\Big(\frac52\Big)\Big(\frac2{\mu_*}\Big)^{5/2}
 \leq\frac2{\mu_*}+\frac8{\mu_*^{5/2}}.
\]

\par\smallskip\noindent\emph{Repelling case.} Here $-\mu\geq\mu_*$. At a contact
$|A-1|=\frac{\delta_*}{(1+z)^{3/2}}>0$, the function $|A-1|$ is $C^1$ near $s$, and
\eqref{eq:At} gives
\[
 \begin{aligned}
 \frac{\dd}{\dd s}\Big[|A-1|-\delta_*(1+z)^{-3/2}\Big]
 &=z_s\Big[-\mu|A-1|-(c-1)(A-1)|A-1|\\
 &\qquad\quad+\operatorname{sgn}(A-1)\Big(\frac\Xi{\varpi^2}+\Rcal\Big)
   +\frac{3\delta_*}{2(1+z)^{5/2}}\Big]\\
 &\geq\frac{z_s}{(1+z)^{3/2}}
       \Big[\tfrac34\mu_*\delta_*-\mathcal R_*(0)\Big]
 \geq5z_s\mathcal R_*(z),
 \end{aligned}
\]
by \eqref{eq:errors}, $(c-1)|A-1|\leq(c-1)\delta_*\leq\frac{\mu_*}4$,
and $\mu_*\delta_*\geq8\mathcal R_*(0)$.
\end{proof}

Thus \eqref{BS1} and \eqref{BS2} are strictly improved on $[s_0,s_1]$, with
$x_1>x_0$ for $s>s_0$; \eqref{BS3} is strictly improved in the attracting cases,
and can only be left transversally in the repelling case. This is the outgoing
property of \cite[Section~3.5]{MMR3} and \cite[Section~V]{Manatova1}.

\subsection{Continuation and selection of the initial parameter}
\label{subsec:selection}

Let $u^\varsigma$ be the maximal $H^1$ solution with datum
$u_0^\varsigma$, $|\varsigma|\leq\tfrac12$, and let $T_{\max}(\varsigma)$
be its lifespan. The $H^1$ flow is continuous up to each
$t_1<T_{\max}(\varsigma)$, and the $H^1$ norm diverges at a finite
maximal time by \eqref{eq:H1-theory}.

Take $x_0$ large as in \eqref{eq:constants}. Restrict to $\varsigma=0$ in the
attracting cases and $|\varsigma|\leq\delta_*$ in the repelling
case. For such a parameter, define $s^*(\varsigma)$ as the supremum
of $s(t_1)$ over all $0\leq t_1<T_{\max}(\varsigma)$ for which the
following conditions hold:
\begin{itemize}[leftmargin=*,itemsep=1pt,topsep=2pt]
 \item $u^\varsigma$ admits a $C^1$ decomposition
 \eqref{eq:decomposition}--\eqref{eq:ortho} on $[0,t_1]$
 with initial values \eqref{eq:data},
 \item \eqref{BS1}--\eqref{BS3} hold on $[s_0,s(t_1)]$, where
 $s(t)=s_0+\int_0^t\la^{-3}\dd t'$.
\end{itemize}
These conditions hold at $s_0$, so $s^*(\varsigma)\in[s_0,\infty]$.

Two continuous decompositions, one satisfying the bootstrap bounds
and both satisfying \eqref{eq:data} initially, agree on their common
interval. Indeed, the set of times at which they agree contains $t=0$
and is closed. In the frame $(\la,x_1)$ of the bootstrap solution,
\eqref{eq:global-profile}, \eqref{eq:tail-global} and \eqref{BS2}
bound the left side of \eqref{eq:frame} by
$C\varpi_0^{1/2}+\delta_0<\nu_0$ and give
$|b|\leq4\varpi_0\leq\varrho_0/2$. Local uniqueness in
Lemma~\ref{lem:decomposition}(i) makes the same set open. In particular
the rescaled time above agrees on overlaps.

\begin{lemma}[Exit through the repelling boundary]\label{lem:exit}
Let $\varsigma=0$ in the attracting cases and $|\varsigma|\leq\delta_*$ in the
repelling case, and assume $s^*=s^*(\varsigma)<\infty$. Then the case is
repelling; \eqref{BS1}--\eqref{BS3} hold on $[s_0,s^*]$; for some $\delta>0$ the
decomposition extends to $[s_0,s^*+\delta]$ and satisfies
\eqref{BS1}--\eqref{BS2} there; and
\[
 \begin{gathered}
 (1+z)^{3/2}|A-1|<\delta_*\quad(s_0<s<s^*),\qquad
 (1+z)^{3/2}|A-1|=\delta_*\quad(s=s^*),\\
 (1+z)^{3/2}|A-1|>\delta_*\quad(s^*<s\leq s^*+\delta).
 \end{gathered}
\]
\end{lemma}
\begin{proof}
Lemmas~\ref{lem:regime-energy}--\ref{lem:closing-parameters} apply on every
$[s_0,s_1]$ with $s_1<s^*$; if $s^*=s_0$, steps (a)--(b) below are replaced by
Lemma~\ref{lem:decomposition} at $t=0$.

\smallskip\noindent\emph{(a) The solution continues.} Let $t(s^*)=\lim_{s\uparrow s^*}t(s)$; by
\eqref{eq:bootstrap-time}, on $[s_0,s^*)$ we have
\[
 t(s^*)\leq\frac{8s_0}{3c_*-1},\qquad
 \la\geq\frac12e^{-z}\geq\frac{c_*s_0}{8s^*}.
\]
By
\eqref{eq:decomposition}, \eqref{eq:global-profile}, \ref{tail:T4} and \eqref{BS2}, for
$t<t(s^*)$,
\[
 \begin{aligned}
 \norm{u(t)}_{H^1}
 &\leq d_f+\big(1+\la^{-1}\big)
 \big(\norm Q_{H^1}+C|b|^{1-\gamma_b/2}+C|r|+\delta_0\big)\\
 &\leq C(1+s^*/s_0).
 \end{aligned}
\]
Hence $t(s^*)<T_{\max}(\varsigma)$.

\par\smallskip\noindent\emph{(b) The decomposition continues.} On $[s_0,s^*)$, by
Lemma~\ref{lem:regime-energy}(ii), \eqref{eq:mod-energy} and \eqref{eq:errors},
\[
 |\la_s|+|b_s|\leq C,\qquad |(x_1)_s|\leq2\la\leq4.
\]
Thus $(\la,x_1,b)$ converge as $s\uparrow s^*$, with $\la(s^*)\geq c_*s_0/(8s^*)>0$ and
$|b(s^*)|\leq4\varpi_0$; since $u-f\in C([0,T_{\max});H^1)$, $\eps(s)$ converges in
$H^1$ to $\eps(s^*)$, defined by \eqref{eq:decomposition} with the limit
parameters, and $\norm{\eps(s^*)}_{H^1}\leq\delta_0/2$ by \eqref{eq:energy-gain}. In
the constant frame $(\la^\sharp,x_1^\sharp)=(\la,x_1)(s^*)$, the left side of
\eqref{eq:frame} at $t(s^*)$ is at most
\[
 \norm{Q_b-Q+rR+\eps}_{L^2}(s^*)+\la\norm{f}_{L^\infty}+\la^2\norm{\nabla f}_{L^\infty}
 \leq C\varpi_0^{1/2}+\frac{\delta_0}2+C\varpi_0<\nu_0,
\]
and the same holds for $t$ near $t(s^*)$ by continuity of $u-f$ in $L^2$ and
\eqref{eq:tail-global}. Lemma~\ref{lem:decomposition}(ii) gives $C^1$ parameters
near $t(s^*)$. For $t<t(s^*)$ close to $t(s^*)$ the previous parameters are close to
$(\la,x_1)(s^*)$ and satisfy $|b|\leq4\varpi_0\leq\varrho_0/2$, so by
Remark~\ref{rem:decomposition-uniqueness} the two sets of parameters coincide.
As $\la(s^*)>0$, the time $s(t)$ extends
beyond $s^*$.

\par\smallskip\noindent\emph{(c) The bounds at $s^*$ and beyond.} On the extended interval the
parameters are $C^1$ and $\eps$ is continuous with values in $H^1$. Hence
Lemma~\ref{lem:closing-parameters}(i) and $\norm\eps_{H^1}\leq\delta_0/2$ hold at
$s^*$; moreover $x_1(s^*)>x_0$ if $s^*>s_0$, and $(x_1)_s(s_0)>0$ by
\eqref{eq:errors}. By continuity, \eqref{BS1}, $|A-1|\leq\frac18$,
$\norm\eps_{H^1}\leq\delta_0$ and $t<10s_0/(3c_*-1)$ hold on $[s_0,s^*+\delta]$ for some
$\delta>0$. On this interval $0<\la\leq2$ and $|b|\leq4\varpi_0\leq b^*$ by
\eqref{BS1} and \eqref{eq:constants}, and Lemma~\ref{lem:tail-input} gives
$q+\mathcal T_0+\delta_F\leq C\varpi_0\leq1$. Since $\eps(s_0)=0$,
Lemma~\ref{lem:N-continuity}, which does not require \eqref{eq:H}, shows that
$\N$ is finite and continuous on $[s_0,s^*+\delta]$. Thus \eqref{BS2p} holds at
$s^*$, and, after decreasing $\delta$, \eqref{BS1}--\eqref{BS2} hold on
$[s_0,s^*+\delta]$.

In the attracting cases,
Lemma~\ref{lem:closing-parameters}(ii) gives in the same way \eqref{BS3} on $[s_0,s^*+\delta]$, which contradicts the
definition of $s^*$.

In the repelling case, \eqref{BS3} holds on $[s_0,s^*]$ by
continuity, but on no interval $[s_0,s^*+\delta']$, $\delta'>0$; therefore
$|A(s^*)-1|=\delta_*(1+z(s^*))^{-3/2}$. By \eqref{eq:outgoing}, which holds at
$s^*$, $|A-1|>\frac{\delta_*}{(1+z)^{3/2}}$ on $(s^*,s^*+\delta]$ after decreasing $\delta$.
The same argument at a contact time in $(s_0,s^*)$ would contradict
\eqref{BS3} immediately after it.
\end{proof}

\begin{lemma}[Continuous dependence on the initial parameter]\label{lem:continuity}
Suppose that
\[
 |\varsigma|\leq\tfrac12,\qquad t_1<\min\{T_{\max}(\varsigma),10s_0/(3c_*-1)\},
\]
and that $u^\varsigma$ has on $[0,t_1]$ a $C^1$ decomposition with the initial values
\eqref{eq:data} and
\[
 0<\la^\varsigma\leq2,\qquad|b^\varsigma|\leq4\varpi_0,\qquad
 \norm{\eps^\varsigma}_{L^2}\leq\delta_0.
\]
Then there is $\epsilon>0$ such that, for $|\varsigma'|\leq\frac12$ with
$|\varsigma'-\varsigma|<\epsilon$: $T_{\max}(\varsigma')>t_1$, $u^{\varsigma'}$ has on
$[0,t_1]$ a $C^1$ decomposition with the initial values \eqref{eq:data}, and
\[
 \sup_{[0,t_1]}\Big(|\la^{\varsigma'}-\la^\varsigma|+|x_1^{\varsigma'}-x_1^\varsigma|
 +|b^{\varsigma'}-b^\varsigma|\Big)\longrightarrow0\qquad(\varsigma'\to\varsigma).
\]
\end{lemma}
\begin{proof}
Since the two initial data have the same tail and translation,
\[
 \norm{u_0^{\varsigma'}-u_0^\varsigma}_{H^1}
 =\norm{Q_{\varpi_0(1+\varsigma')}-Q_{b_0}}_{H^1}\to0.
\]
Thus $T_{\max}(\varsigma')>t_1$ for $\varsigma'$ close to $\varsigma$, and
\[
 \sup_{[0,t_1]}\norm{u^{\varsigma'}-u^\varsigma}_{H^1}\to0.
\]
Use the
continuous frame $(\la^\sharp,x_1^\sharp)=(\la^\varsigma,x_1^\varsigma)(t)$. By the
$L^2$ invariance of the rescaling, \eqref{eq:global-profile} and
\eqref{eq:tail-global} (recall $t_1<10s_0/(3c_*-1)$), the left side of \eqref{eq:frame}
for $u^{\varsigma'}$ is at most
\[
 \begin{aligned}
 &\norm{u^{\varsigma'}-u^\varsigma}_{L^2}
 +\norm{Q_{b^\varsigma}-Q+r^\varsigma R}_{L^2}+\norm{\eps^\varsigma}_{L^2}+C\varpi_0\\
 &\qquad\leq o(1)+C\varpi_0^{1/2}+\delta_0<\nu_0
 \end{aligned}
\]
uniformly for $\varsigma'$ close to $\varsigma$. Lemma~\ref{lem:decomposition}(ii) gives $C^1$ parameters of $u^{\varsigma'}$ on
$[0,t_1]$. In this frame the parameters of $u^\varsigma$ are those of
Lemma~\ref{lem:decomposition}(i), by
Remark~\ref{rem:decomposition-uniqueness} and
$|b^\varsigma|\leq4\varpi_0\leq\varrho_0/2$; hence
\eqref{eq:decomposition-Lipschitz} and $\la^\varsigma\leq2$ give
\[
 \sup_{[0,t_1]}\Big(|\la^{\varsigma'}-\la^\varsigma|+|x_1^{\varsigma'}-x_1^\varsigma|
 +|b^{\varsigma'}-b^\varsigma|\Big)
 \leq C\sup_{[0,t_1]}\norm{u^{\varsigma'}-u^\varsigma}_{H^1}\to0.
\]
At $t=0$, $(1,x_0,\varpi_0(1+\varsigma'))$ with $\eps=0$ satisfies \eqref{eq:ortho} and lies in the
ball \eqref{eq:ball}, since $|\varsigma'|\leq1/2$. By uniqueness these are the
initial values of the parameters of $u^{\varsigma'}$.
\end{proof}

\begin{lemma}[Selection of the initial parameter]\label{lem:selection}
In the repelling case there is $\varsigma_*\in(-\delta_*,\delta_*)$ with
$s^*(\varsigma_*)=\infty$.
\end{lemma}
\begin{proof}
Suppose every $\varsigma\in I_0=[-\delta_*,\delta_*]$ has
$s^*(\varsigma)<\infty$. By Lemma~\ref{lem:exit}, the exit occurs
through one of the two boundaries of \eqref{BS3}. Define
\[
 \mathcal O_\pm=
 \left\{\varsigma\in I_0:\ 
      \pm\big(A^\varsigma(s^*(\varsigma))-1\big)>0\right\}.
\]
The sets are disjoint and cover $I_0$. At the initial endpoints,
\[
 A^{\pm\delta_*}(s_0)-1=\pm\delta_*.
\]
By \eqref{eq:outgoing}, each of these trajectories leaves its respective
boundary immediately. Thus $s^*(\pm\delta_*)=s_0$ and
$\pm\delta_*\in\mathcal O_\pm$.

\smallskip\noindent\emph{Openness of the upper exit.}
Fix $\varsigma\in\mathcal O_+$ and write $s^*=s^*(\varsigma)$.
Compare the trajectories in physical time. The distance to the lower boundary is
\[
 A^\varsigma-1+\delta_*(1+z^\varsigma)^{-3/2}.
\]
Its initial value is $\varsigma+\delta_*>0$. It is strictly positive before exit
by Lemma~\ref{lem:exit}, and its value at $t^\varsigma(s^*)$ is
$2\delta_*(1+z^\varsigma(t^\varsigma(s^*)))^{-3/2}>0$.
At the upper boundary $A^\varsigma-1-\delta_*(1+z^\varsigma)^{-3/2}$
vanishes and is positive immediately after $t^\varsigma(s^*)$.
By the extension in Lemma~\ref{lem:exit}, there is $t_1>t^\varsigma(s^*)$,
with $t_1<10s_0/(3c_*-1)$, such that \eqref{BS1}--\eqref{BS2} and
$|A^\varsigma-1|\leq1/8$ hold on $[0,t_1]$ and
\[
 \begin{aligned}
 \min_{[0,t_1]}\big[A^\varsigma-1+\delta_*(1+z^\varsigma)^{-3/2}\big]&>0,\\
 \big[A^\varsigma-1-\delta_*(1+z^\varsigma)^{-3/2}\big](t_1)&>0 .
 \end{aligned}
\]

On $[0,t_1]$, we have $\la^\varsigma\leq2$,
$\norm{\eps^\varsigma}_{L^2}\leq\delta_0$ and
\[
 |b^\varsigma|
 =|A^\varsigma|\la^\varsigma\varpi(x_1^\varsigma)\leq4\varpi_0 .
\]
Lemma~\ref{lem:continuity} therefore supplies the decomposition of each
nearby solution on the same interval, with uniform convergence of its
parameters. In the repelling case,
\[
 z=A_*\log(x_1/x_0),\qquad A=\frac{bx_1}{A_*\la}.
\]
Along the fixed solution $x_1^\varsigma\geq x_0$ and
$\min_{[0,t_1]}\la^\varsigma>0$. The nearby parameters consequently
range over a common compact set with $\la>0$ and $z>-1/2$. On this
set $A$, $z$ and $(1+z)^{-3/2}$ are continuous. Thus for $\varsigma'$ close
to $\varsigma$,
\[
 \begin{aligned}
 \min_{[0,t_1]}\big[A^{\varsigma'}-1+\delta_*(1+z^{\varsigma'})^{-3/2}\big]&>0,\\
 \big[A^{\varsigma'}-1-\delta_*(1+z^{\varsigma'})^{-3/2}\big](t_1)&>0 .
 \end{aligned}
\]
At the common physical time $t_1$, the nearby solution has rescaled time
\[
 s^{\varsigma'}(t_1)
 =s_0+\int_0^{t_1}\frac{\dd t}{(\la^{\varsigma'}(t))^3}.
\]
If $s^*(\varsigma')\geq s^{\varsigma'}(t_1)$, uniqueness on overlapping
decomposition intervals and continuity up to the exit give \eqref{BS3}
at $t_1$, contrary to the second inequality. Thus the exit occurs before
$t_1$. The positive minimum in the first inequality excludes the lower
boundary at that exit. Lemma~\ref{lem:exit} gives $\varsigma'\in\mathcal O_+$.

Reversing the signs gives openness of $\mathcal O_-$ in $I_0$.
The two disjoint nonempty open sets would disconnect $I_0$.
Hence $s^*(\varsigma_*)=\infty$ for some $\varsigma_*\in I_0$.
Both endpoints exit at $s_0$, so $\varsigma_*$ lies in its interior.
\end{proof}

\subsection{Proof of Proposition~\ref{thm:construction}}
\label{subsec:proof-construction}

Take $\varsigma=0$ in the attracting cases and $\varsigma=\varsigma_*$ in the
repelling case. By Lemmas~\ref{lem:exit} and~\ref{lem:selection},
$s^*(\varsigma)=\infty$: the decomposition and \eqref{BS1}--\eqref{BS3} hold on
$[s_0,\infty)$, together with the conclusions of
Lemmas~\ref{lem:regime-energy}--\ref{lem:closing-parameters}.

\smallskip\noindent\emph{Proof of (ii).} By \eqref{eq:bootstrap-time}, $e^{z/c_*}\geq\tau/4\to\infty$.
Hence $z\to\infty$. By \eqref{BS1} and \eqref{eq:law-elementary},
\[
 \la\leq2e^{-z}\to0,\qquad x_1\geq x_0+z/\varpi_0\to\infty.
\]
Moreover $x_1$ is increasing since $(x_1)_s\geq\frac34\la$.
By \eqref{eq:bootstrap-time}, the increasing function $t(s)$ is bounded, so $t(s)\uparrow T<\infty$
and $T\leq T_{\max}$.

\par\smallskip\noindent\emph{Proof of (i).}
By \eqref{BS3} and \eqref{eq:errors}, $A\to1$ and
$(x_1)_s/\la=1+v_\la\to1$ as $z\to\infty$.

For the scale, the estimate in the proof of Lemma~\ref{lem:closing-parameters} gives
\[
 \int_{s_0}^\infty|(\log\la+z)_s|\dd s
 \leq\big(\delta_*+3\mathcal R_*(0)\big)
 \int_0^\infty\frac{\dd z}{(1+z)^{3/2}}
 =2\big(\delta_*+3\mathcal R_*(0)\big)\leq\frac1{20}.
\]
Thus $\log(\la e^z)$ has a finite limit. Since $\la e^z=1$ at $s_0$,
exponentiation gives $\la e^z\to\la_\infty\in[e^{-1/20},e^{1/20}]$.

\par\smallskip\noindent\emph{Proof of (iii).} By \ref{tail:T1}, \eqref{eq:M-vs-N} and \eqref{BS2},
\[
 q\leq C\omega\ell^d\leq C\varpi_0e^{-z}\Big(1+\frac z{A_0}\Big)^d\longrightarrow0,
 \qquad \M\leq C\N\leq CC_Es_0^{-3}\tau^{-p}\longrightarrow0.
\]
The hypotheses of Lemma~\ref{lem:global-control} hold as in the proof of
Lemma~\ref{lem:closing-eps}. Since $\la\to0$, \eqref{eq:global-H1} gives
\[
 \norm{\nabla\eps}_{L^2}^2\leq C(\la^2|E_0|+q+\M+\la^{1/2}d_f)\to0.
\]
For every bounded open set $K\Subset\R^2$,
\[
 \int_{K}\eps^2\leq e^{\sup_{K}\vartheta}\M\to0,
 \qquad \norm\eps_{H^1(K)}\to0.
\]
Since $q=|b|+|r|\to0$, the profile bound \eqref{eq:global-profile} gives
\begin{equation}\label{eq:local-profile-convergence}
 \norm{Q_b-Q+rR+\eps}_{H^1(K)}
 \leq C|b|^{1-\gamma_b/2}+C|r|+\norm\eps_{H^1(K)}\longrightarrow0.
\end{equation}
Finally, by \eqref{eq:decomposition} and \eqref{eq:global-profile},
\[
 \Big|\la\norm{\nabla u}_{L^2}-\norm{\nabla Q}_{L^2}\Big|
 \leq\norm{\nabla(Q_b-Q+rR)}_{L^2}+\la d_f+\norm{\nabla\eps}_{L^2}\longrightarrow0,
\]
and the same estimate holds with $\partial_{x_1}$ in place of $\nabla$.
Since $\la\to0$ and $\la\norm{\nabla u(t)}_{L^2}\to\norm{\nabla Q}_{L^2}>0$,
we have $\norm{\nabla u(t)}_{L^2}\to\infty$ as $t\uparrow T$, and hence
$T=T_{\max}$.\qed

\section{Proof of the main theorems}\label{sec:theorems}

We first convert the limits of Proposition~\ref{thm:construction} into
the physical rates of Theorems~\ref{thm:continuum} and~\ref{thm:log-endpoint}.
We then give the trace and flux arguments for the pure square-root rate
and compute the initial energy.

\subsection{The power laws in physical time}\label{subsec:th-power}

Fix a target and its tail from Section~\ref{subsec:explicit-laws}, and $\delta>0$. Choose $x_0$ so
large that Proposition~\ref{thm:construction} applies and the right-hand side of
\eqref{eq:data-close} is smaller than $\delta$, and let $u$ be the solution given there.

All limits
below are taken as $t\uparrow T$, equivalently $s\to\infty$, with $x_0$ fixed.

\medskip\noindent\emph{Translation and concentration limits.}
Translate $u$ and $f$ by $(x_0,0)$, replacing $x$ by $x+(x_0,0)$. They still solve \eqref{eq:zk};
the maximal time, the scale and the remainder are unchanged, and the center becomes
$(x_1(t)-x_0,0)$, where $x_1(t)-x_0=x_1(t)(1+o(1))$ since $x_1\to\infty$.

By \eqref{eq:data-close},
$\norm{u_0-Q}_{H^1}<\delta$. The data and the flow are even in $x_2$. By \eqref{eq:decomposition}
and \eqref{eq:local-profile-convergence},
\[
 \begin{aligned}
 u(t,x)&=\frac1{\la(t)}\big(Q+\tilde\eps\big)
          \Big(t,\frac{x-x(t)}{\la(t)}\Big)+f(t,x),\\
 \tilde\eps&=Q_b-Q+rR+\eps\longrightarrow0\quad\text{in }H^1_{\rm loc},
 \end{aligned}
\]
and Proposition~\ref{thm:construction}(iii) gives
\[
 \la\norm{\nabla u}_{L^2}\longrightarrow\norm{\nabla Q}_{L^2},\qquad
 \la\norm{u_{x_1}}_{L^2}\longrightarrow\norm{Q_{x_1}}_{L^2}.
\]
By Proposition~\ref{prop:tail}, $f$ is a global solution of \eqref{eq:zk} with
$\sup_{t\geq0}\norm{f(t)}_{H^1}\leq C(\varpi_0^2x_0)^{1/4}$, which is small for $x_0$ large.

It remains to express $\la$ and the center in terms of $T-t$. In the
calculation below, $x_1$ denotes the center before translation, so
$x_1(0)=x_0$ and $z(x_1(0))=0$.

\medskip\noindent\emph{The time remaining until blow-up.}
By Proposition~\ref{thm:construction}(i)--(ii), $x_1$ increases to $+\infty$,
$(x_1)_s=\la(1+o(1))$ and $\la=\la_\infty e^{-z(x_1)}(1+o(1))$. Recall that
$(x_1)_s\geq\frac34\la>0$ by Lemma~\ref{lem:errors}, so that $t$ is a $C^1$ function of
$x_1\in[x_0,\infty)$. Since $\mathrm{d}t/\mathrm{d}s=\la^3$,
\[
 \begin{aligned}
 \frac{\dd t}{\dd x_1}
   &=\frac{\la^3}{(x_1)_s}=\la_\infty^2e^{-2z(x_1)}(1+o(1)),\\
 T-t&=\la_\infty^2(1+o(1))\int_{x_1(t)}^\infty e^{-2z(x)}\,\dd x,
 \end{aligned}
\]
the integral being finite by \eqref{eq:law-elementary}. Since $z'=\varpi$,
\[
 \begin{aligned}
 \Big(\frac{e^{-2z}}{\varpi}\Big)'
    &=-\Big(2+\frac{\varpi'}{\varpi^2}\Big)e^{-2z},\\
 2+\frac{\varpi'}{\varpi^2}
    &\longrightarrow\frac1\nu:=
      \begin{cases}
       2-\dfrac1{A_*}&\text{(power laws)},\\[4pt]
       2&\text{(endpoint)},
      \end{cases}
 \end{aligned}
\]
as $x\to\infty$, by \eqref{eq:power-law} and \eqref{eq:th-end-data}; for the power laws the left-hand
side is constant. By \eqref{eq:Astar}, $\nu=A_*/(2A_*-1)$ is the exponent of
Theorem~\ref{thm:continuum}, and $\nu=\frac12$ at the endpoint.

In both cases $e^{-2z}/\varpi\to0$ as $x\to\infty$. Indeed,
\[
 \frac{e^{-2z}}{\varpi}=
 \begin{cases}
  x_0\xi^{1-2A_*}/A_*, &\text{for the power laws, with }2A_*>1,\\[4pt]
  (a\zeta)^{-1}x^{1-\zeta}e^{-2a(x^\zeta-x_0^\zeta)}, &\text{at the endpoint}.
 \end{cases}
\]
Since $e^{-2z}>0$,
integrating over $[x,\infty)$ gives
\[
 \int_x^\infty e^{-2z(v)}\,\dd v=\nu\,\frac{e^{-2z(x)}}{\varpi(x)}\,(1+o(1))\qquad(x\to\infty),
\]
and therefore
\begin{equation}\label{eq:clock}
 T-t=\nu\,\frac{\la(t)^2}{\varpi(x_1(t))}\,(1+o(1)).
\end{equation}

\medskip\noindent\emph{Power laws.}
Let $\nu>\frac12$; the resonance $\nu=1$ is included. Then $\varpi=A_*/x_1$ and
$\nu/A_*=2\nu-1$, so \eqref{eq:clock} reads
\begin{equation}\label{eq:th-power-T}
 T-t=(2\nu-1)\,\la^2x_1\,(1+o(1)).
\end{equation}
By Proposition~\ref{thm:construction}(i),
\[
 \la(x_1/x_0)^{A_*}\to\la_\infty,\qquad
 x_1=x_0(\la_\infty/\la)^{1/A_*}(1+o(1)).
\]
Inserting this in \eqref{eq:th-power-T} and using
$1/A_*=(2\nu-1)/\nu=2-1/\nu$,
\[
 T-t=(2\nu-1)x_0\,\la_\infty^{(2\nu-1)/\nu}\,\la^{1/\nu}(1+o(1)),
\]
that is,
\begin{equation}\label{eq:nu-ell}
 \la(t)=\ell_\nu(T-t)^\nu(1+o(1)),\qquad
 \ell_\nu=\frac{\la_\infty^{1-2\nu}}{\big((2\nu-1)x_0\big)^\nu}\in(0,\infty).
\end{equation}
Then \eqref{eq:th-power-T} gives
\[
 x_1(t)=\frac{T-t}{(2\nu-1)\la(t)^2}(1+o(1))
 =\frac{(T-t)^{-(2\nu-1)}}{(2\nu-1)\ell_\nu^2}(1+o(1)),
\]
and the limits of $\la\norm{\nabla u}_{L^2}$ and $\la\norm{u_{x_1}}_{L^2}$ give the two derivative
laws. This proves Theorem~\ref{thm:continuum}.

\subsection{The logarithmic endpoint}\label{subsec:th-endpoint}

At the endpoint, $\nu=\frac12$ and $\varpi=a\zeta x_1^{\zeta-1}$.
By Proposition~\ref{thm:construction}(i),
\[
 \log\la=-z(x_1)+\log\la_\infty+o(1)
        =-ax_1^\zeta+ax_0^\zeta+\log\la_\infty+o(1).
\]
Since $x_0$ is fixed, $ax_0^\zeta+\log\la_\infty$ contributes only to the
bounded term in the logarithm of \eqref{eq:clock}. Thus
\[
 \begin{aligned}
 T-t&=\frac{\la^2x_1^{1-\zeta}}{2a\zeta}(1+o(1)),\\
 |\log(T-t)|&=2ax_1^\zeta-(1-\zeta)\log x_1+O(1).
 \end{aligned}
\]
Hence
\[
 x_1(t)=\Big(\frac{|\log(T-t)|}{2a}\Big)^{1/\zeta}(1+o(1)),
\]
and, since $2a\,(2a)^{(1-\zeta)/\zeta}=(2a)^{1/\zeta}$,
\begin{equation}\label{eq:end-law}
 \begin{aligned}
 \la(t)^2
   &=2a\zeta\,x_1^{\zeta-1}(T-t)(1+o(1))\\
   &=\zeta(2a)^{1/\zeta}(T-t)\,|\log(T-t)|^{-(1-\zeta)/\zeta}(1+o(1)).
 \end{aligned}
\end{equation}
Finally $\zeta\mapsto(1-\zeta)/(2\zeta)$ maps $(0,\frac12)$ onto $(\frac12,\infty)$. This proves
Theorem~\ref{thm:log-endpoint}. \qed

\subsection{The square-root obstruction}\label{subsec:th-obstruction}

\begin{lemma}\label{lem:trace-flux}
\leavevmode
\begin{enumerate}[label=(\roman*),leftmargin=*,itemsep=7pt]
\item \emph{Axis trace.} Let $\sigma>\tfrac12$. Every $f\in H^\sigma(\R^2)$
has a trace $f(\cdot,0)\in L^2(\R)$ satisfying
\[
 \norm{f(\cdot,0)}_{L^2(\R)}
 \leq C_\sigma\norm{f}_{H^\sigma(\R^2)}.
\]
For $f\in H^{0,1}(\R^2)=\{g\in L^2(\R^2):\partial_{x_2}g\in L^2(\R^2)\}$,
with $\partial_{x_2}$ understood in the weak sense, the trace satisfies
\begin{equation}\label{eq:th-trace-ineq}
 \int_\R |f(x_1,0)|^2\dd x_1
 \leq \norm{f}_{L^2(\R^2)}\norm{\partial_{x_2}f}_{L^2(\R^2)}.
\end{equation}

\item \emph{Rescaled tail amplitude.} Let $b,r$ be locally absolutely
continuous on $[s_1,\infty)$, $s_1>0$, and set
$\mathcal E=b_s+cb^2+\kappa(r_s+2br)$ as in \eqref{eq:variables}. If
\[
 sb\longrightarrow\beta>\tfrac12,\qquad s^2\mathcal E\longrightarrow0
 \qquad\text{as }s\to\infty,
\]
then
\begin{equation}\label{eq:th-flux-limit}
 \kappa sr\longrightarrow\frac{\beta(1-c\beta)}{2\beta-1}.
\end{equation}

\item \emph{Physical tail at the center.} Under the hypotheses of (ii),
suppose $\la>0$, $r(s)=\la(s)f(t(s),x_1(s),0)$, and
$s\la(s)\to L_\infty\in(0,\infty]$. Then
\[
 \lim_{s\to\infty} f(t(s),x_1(s),0)
 =
 \begin{cases}
 \displaystyle\frac{\beta(1-c\beta)}
                   {\kappa(2\beta-1)L_\infty}, & 0<L_\infty<\infty,\\[6pt]
 0, & L_\infty=\infty .
 \end{cases}
\]
\end{enumerate}
\end{lemma}

\begin{proof}
\emph{(i) The trace on the axis.}
For $f\in C_c^\infty(\R^2)$, Fourier inversion in $x_2$ and
Cauchy--Schwarz give
\[
 \big|\widehat{f(\cdot,0)}(\xi_1)\big|^2
 \lesssim
 \left(\int_\R (1+\xi_2^2)^{-\sigma}\dd\xi_2\right)
 \left(\int_\R (1+\xi_2^2)^\sigma
                    |\widehat f(\xi_1,\xi_2)|^2\dd\xi_2\right).
\]
The first factor is finite for $\sigma>\tfrac12$. Integrating in $\xi_1$
and applying Plancherel yields
\[
 \norm{f(\cdot,0)}_{L^2(\R)}^2
 \lesssim_\sigma \int_{\R^2}(1+|\xi|^2)^\sigma
                            |\widehat f(\xi)|^2\dd\xi
 \lesssim_\sigma \norm f_{H^\sigma(\R^2)}^2.
\]
Density extends the trace to $H^\sigma(\R^2)$.

\smallskip\indent For \eqref{eq:th-trace-ineq}, take $v\in C_c^\infty(\R)$ and integrate
$(|v|^2)'=2\operatorname{Re}(\overline v\,v')$ on each half-line to obtain
\[
 \begin{aligned}
 2|v(0)|^2
 &=\int_{-\infty}^0(|v|^2)'\dd y-\int_0^\infty(|v|^2)'\dd y\\
 &\leq 2\int_\R|v||v'|\dd y
 \leq 2\norm v_{L^2(\R)}\norm{v'}_{L^2(\R)}.
 \end{aligned}
\]
Taking $v=f(x_1,\cdot)$, integrating in $x_1$ and applying
Cauchy--Schwarz on $\R^2$ gives
\[
 \int_\R |f(x_1,0)|^2\dd x_1
 \leq\int_{\R^2}|f|\,|\partial_{x_2}f|\dd x
 \leq\norm f_{L^2(\R^2)}\norm{\partial_{x_2}f}_{L^2(\R^2)}.
\]
For $f_n\in C_c^\infty(\R^2)$ converging to $f$ in $H^{0,1}(\R^2)$,
\[
 \norm{f_n(\cdot,0)-f_m(\cdot,0)}_{L^2(\R)}^2
 \leq\norm{f_n-f_m}_{L^2(\R^2)}
      \norm{\partial_{x_2}(f_n-f_m)}_{L^2(\R^2)}\longrightarrow0.
\]
By density the limit defines the trace, and \eqref{eq:th-trace-ineq}
follows by passage to the limit.

\medskip\noindent
\emph{(ii) The limit of $\kappa sr$.}
Set $\mathcal B=b+\kappa r$. Local absolute continuity and the
definition of $\mathcal E$ give, almost everywhere,
\[
 s(s\mathcal B)_s=s\mathcal B+s^2\mathcal B_s
 =-(2sb-1)s\mathcal B+(2-c)(sb)^2+s^2\mathcal E.
\]
Set
\[
 \mathcal B_*:=\frac{(2-c)\beta^2}{2\beta-1}.
\]
Subtracting the constant equilibrium gives
\[
 \begin{aligned}
 s(s\mathcal B-\mathcal B_*)_s
 &=-(2sb-1)(s\mathcal B-\mathcal B_*)+(2-c)\big((sb)^2-\beta^2\big)
   -2(sb-\beta)\mathcal B_*+s^2\mathcal E\\
 &=-(2sb-1)(s\mathcal B-\mathcal B_*)+o(1).
 \end{aligned}
\]
Given $\epsilon>0$, choose $s_2\geq s_1$ so large that the last error
has absolute value at most $\epsilon$ and
\[
 2sb-1\geq\frac{2\beta-1}{2}>0
 \qquad(s\geq s_2).
\]
Local absolute continuity and the inequality for the absolute value
therefore give, almost everywhere,
\[
 \frac{\dd}{\dd s}|s\mathcal B-\mathcal B_*|
 +\frac{2\beta-1}{2s}|s\mathcal B-\mathcal B_*|
 \leq\frac\epsilon s.
\]
Multiplying by $s^{(2\beta-1)/2}$ and integrating yields
\[
 |s\mathcal B(s)-\mathcal B_*|
 \leq\left(\frac{s_2}{s}\right)^{(2\beta-1)/2}|s_2\mathcal B(s_2)-\mathcal B_*|
 +\frac{2\epsilon}{2\beta-1}\left[1-\left(\frac{s_2}{s}\right)^{(2\beta-1)/2}\right].
\]
Letting $s\to\infty$ and then $\epsilon\downarrow0$ gives
\[
 \limsup_{s\to\infty}|s\mathcal B(s)-\mathcal B_*|
 \leq\frac{2\epsilon}{2\beta-1}
 \quad\Longrightarrow\quad s\mathcal B(s)\longrightarrow\mathcal B_*.
\]
Finally,
\[
 \kappa sr=s\mathcal B-sb
 \longrightarrow
 \frac{(2-c)\beta^2}{2\beta-1}-\beta
 =\frac{\beta(1-c\beta)}{2\beta-1},
\]
which proves \eqref{eq:th-flux-limit}.

\medskip\noindent
\emph{(iii) The physical tail.}
Use \eqref{eq:th-flux-limit} in
\[
 f(t(s),x_1(s),0)=\frac{\kappa sr(s)}{\kappa s\la(s)}.
\]
The numerator has a finite limit in both cases.
\end{proof}

\begin{remark}[Exact matching and the modulation hypotheses]\label{rem:matching-flux}
\leavevmode

\medskip\noindent
\emph{(a) Exact matching in the reduced equations.}
On the prescribed reduced trajectory,
\[
 (x_1)_s=\la,\qquad \la_s=-b\la,\qquad
 b=\la\varpi(x_1(s)),\qquad r=\la h(x_1(s)).
\]
Differentiating in $s$
and evaluating the spatial derivatives at $x_1(s)$ gives
\[
 \begin{gathered}
 b_s=\la^2(\varpi'-\varpi^2),\qquad
 r_s+2br=\la^2(h'+\varpi h),\\
 \mathcal E_{\rm target}
 =\la^2\big[\varpi'+(c-1)\varpi^2+\kappa(h'+\varpi h)\big]
 =-\la^2\Xi .
 \end{gathered}
\]
Exact matching sets $\Xi=0$ pointwise. For a trajectory with
$sb\to\beta>\tfrac12$, Lemma~\ref{lem:trace-flux}(ii) requires only
$s^2\mathcal E\to0$. For the solutions of Proposition~\ref{thm:construction},
the normalized modulation estimates give this limit.

\medskip\noindent
\emph{(b) Power laws and logarithmic endpoint.}
Fix $x_0$ as in Proposition~\ref{thm:construction}. The decomposition
of Lemma~\ref{lem:decomposition} and the smoothness of the tail give
local absolute continuity of $b,r$. By Proposition~\ref{thm:construction}(i)--(ii),
\[
 \frac{\dd s}{\dd x_1}\sim\frac{e^z}{\la_\infty},\qquad
 \omega\sim\la_\infty e^{-z}\varpi,\qquad A\to1.
\]
Since $x_1\to\infty$, $z'=\varpi$ and $e^z/\varpi\to\infty$,
\[
 \left(\frac{e^z}{\varpi}\right)'
 =\left(1-\frac{\varpi'}{\varpi^2}\right)e^z,\qquad
 1-\frac{\varpi'}{\varpi^2}\longrightarrow
 \begin{cases}
  1+1/A_*, &\text{power laws},\\
  1, &\text{logarithmic endpoint}.
 \end{cases}
\]
Taking the ratio of the derivatives of $s$ and $e^z/\varpi$ gives
\[
 s\omega\longrightarrow\beta,\qquad
 sb=A(s\omega)\longrightarrow\beta,\qquad
 \beta=
 \begin{cases}
 A_*/(A_*+1)=\nu/(3\nu-1), &\text{power laws},\\
 1, &\text{logarithmic endpoint}.
 \end{cases}
\]
By \eqref{eq:errors} and \eqref{eq:majorant},
\[
 \begin{aligned}
 s|m_\la|&\leq(s\omega)\mathcal R_*(z)\longrightarrow0,\\
 s^2|\mathcal E|&\leq(s\omega)^2\mathcal R_*(z)\longrightarrow0 .
 \end{aligned}
\]
At the logarithmic endpoint $\beta=1>\tfrac12$. For the powers
$\nu>\tfrac12$,
\[
 \beta-\tfrac12=\frac{1-\nu}{2(3\nu-1)},\qquad
 \beta>\tfrac12\quad\Longleftrightarrow\quad\tfrac12<\nu<1.
\]
\end{remark}

\begin{corollary}[Obstructions at the pure square-root rate]\label{cor:square-root}
Let $0<T<\infty$, $\ell>0$ and $\la(t)>0$. Suppose
\[
 \la(t)\sim\ell\sqrt{T-t}\quad(t\uparrow T),\qquad
 \frac{\dd s}{\dd t}=\la^{-3}.
\]
\begin{enumerate}[label=(\roman*),leftmargin=*,itemsep=7pt]
\item \emph{Exactly matched initial tail.} On a reduced trajectory let
\[
 X=x_1(s),\qquad X_s=\la,\qquad t_s=\la^3,\qquad
 \varpi=-\dd(\log\la)/\dd X,
\]
with $\la$ locally absolutely continuous in $X$.
If $f_0\in H^\sigma(\R^2)$ for some $\sigma>\tfrac12$ or
$f_0\in H^{0,1}(\R^2)$, its axis trace
cannot agree almost everywhere on a half-line $[R,\infty)$ with a
profile $h$ satisfying the exact matching equation
\[
 \varpi'+(c-1)\varpi^2+\kappa(h'+\varpi h)=0.
\]
Here $\varpi,h$ are locally absolutely continuous on the matching
half-line and primes denote $X$-derivatives. For a product tail
of the form \eqref{eq:tail-def}, $f_0\in L^2(\R^2)$ alone excludes
exact matching of its longitudinal factor $h$.

\item \emph{Tail datum below the ground-state mass.}
For this part and (iii), assume the hypotheses of
Lemma~\ref{lem:trace-flux}(ii) with $\beta\ne1/c$, a continuous center
$x_1(s)\to+\infty$, and
\[
 r(s)=\la(s)f(t(s),x_1(s),0).
\]
The rate is impossible if $f$ solves \eqref{eq:zk} with initial datum
\[
 f_0\in H^\alpha(\R^2)\quad\text{for some }\alpha>1,\qquad
 \norm{f_0}_{L^2}<\norm Q_{L^2}.
\]

\item \emph{Persistent axis profile.} The rate is also impossible if
\[
 f(t,X,0)=h(X)(1+o(1))\quad(X\to\infty),\qquad h\in L^2(x_0,\infty),
\]
where the error is uniform for $0\leq t<T$.
\end{enumerate}
In (ii)--(iii), the condition $\beta\ne1/c$ may be replaced by
$sm_\la\to0$, with $\la$ locally absolutely continuous in $s$ and
$m_\la=\la_s/\la+b$ as in \eqref{eq:variables}.
\end{corollary}

\begin{proof}
Integrating $\dd s/\dd t=\la^{-3}$ gives, for fixed $t_0<T$,
\[
 s(t)-s(t_0)=\int_{t_0}^t\frac{\dd v}{\la(v)^3}
 \sim\frac{2}{\ell^3\sqrt{T-t}},\qquad
 s(t)\la(t)\longrightarrow\frac{2}{\ell^2}.
\]
Indeed, the integrand is asymptotic to $\ell^{-3}(T-v)^{-3/2}$,
whose integral diverges at $T$.

If the center satisfies
$(x_1)_s\gtrsim\la$ near $T$, the escape assumed in (ii)--(iii) follows from
\[
 (x_1)_t=\frac{(x_1)_s}{\la^3}\gtrsim\la^{-2}
 \gtrsim\frac1{T-t},\qquad
 x_1(t)-x_1(t_0)\gtrsim\log\frac{T-t_0}{T-t}\longrightarrow\infty
\]
for fixed $t_0$ sufficiently close to $T$.

\medskip\noindent
\emph{(i) The reduced target and its matching equation.}
Take $R\geq x_0$ large enough that matching holds on $[R,\infty)$.
For $f_0\in H^\sigma(\R^2)$, $\sigma>\tfrac12$, or $f_0\in H^{0,1}(\R^2)$,
Lemma~\ref{lem:trace-flux}(i) gives $h\in L^2(R,\infty)$. For the product tail \eqref{eq:tail-def},
$\chi_+(X/x_0)=1$ on this half-line and
\[
 \int_R^\infty\!\int_\R|f_0(X,x_2)|^2\dd x_2\dd X
 =\xt\norm{\Gamma}_{L^2(\R)}^2\int_R^\infty|h(X)|^2\dd X.
\]
Since $\Gamma=1$ near zero, the factor $\xt\norm\Gamma_{L^2(\R)}^2$ is
positive. Thus $h\in L^2(R,\infty)$ in both cases.

\smallskip\indent\emph{The exact target.}
Put $a=\ell^2/2$. From $X_s=\la$ and $t_s=\la^3$ we have
$X_t=\la^{-2}$. For $\la(t)=\ell\sqrt{T-t}$,
\[
 \varpi=-\frac{\dd\log\la}{\dd X}
       =\frac{\la(t)^2}{2(T-t)}=a.
\]
The matching equation of Remark~\ref{rem:matching-flux}(a) gives
\[
 \begin{aligned}
  \kappa(h'+ah)&=-(c-1)a^2,\\
  \big(e^{a(X-R)}h(X)\big)'&=-\frac{(c-1)a^2}{\kappa}e^{a(X-R)},\\
  h(X)&=-\frac{(c-1)a}{\kappa}
      +\left(h(R)+\frac{(c-1)a}{\kappa}\right)e^{-a(X-R)}.
 \end{aligned}
\]
Its limit $-(c-1)a/\kappa$ is nonzero, contradicting $h\in L^2(R,\infty)$.

\smallskip\indent\emph{The asymptotic law.}
For $\la(t)\sim\ell\sqrt{T-t}$, integrate $X_t=\la^{-2}$ and take
logarithms of the scale asymptotic. For fixed $t_0<T$,
\[
 \begin{aligned}
 X(t)-X(t_0)
 &=\int_{t_0}^t\frac{\dd v}{\la(v)^2}
   \sim\ell^{-2}\log\frac{T-t_0}{T-t},\\
 -\log\la(t)&=\tfrac12\log\frac1{T-t}-\log\ell+o(1).
 \end{aligned}
\]
Hence, writing $\la$ as a function of $X$ along the trajectory,
\[
 \begin{aligned}
 \frac1{X-R}\int_R^X\varpi(Y)\dd Y
 &=\frac{\log(\la(R)/\la(X))}{X-R}\longrightarrow a,\\
 \int_R^X\varpi(Y)^2\dd Y
 &\geq\frac1{X-R}\left(\int_R^X\varpi(Y)\dd Y\right)^2
   =(a^2+o(1))(X-R).
 \end{aligned}
\]
Exact matching, $c>1$ and Young's inequality give
\[
 \begin{aligned}
 (\varpi+\kappa h)'&=-(c-1)\varpi^2-\kappa\varpi h\\
 &\leq-\frac{c-1}{2}\varpi^2+\frac{\kappa^2}{2(c-1)}h^2.
 \end{aligned}
\]
For all sufficiently large $X$, integration from $R$ gives
\[
 (\varpi+\kappa h)(X)
 \leq(\varpi+\kappa h)(R)
     +\frac{\kappa^2}{2(c-1)}\norm h_{L^2(R,\infty)}^2
     -\frac{(c-1)a^2}{4}(X-R).
\]
Thus $\varpi+\kappa h$ tends to $-\infty$, and so does its mean on
$[R,X]$. On the other hand,
\[
 \begin{gathered}
 \left|\frac1{X-R}\int_R^X h(Y)\dd Y\right|
 \leq\frac{\norm h_{L^2(R,\infty)}}{\sqrt{X-R}}\longrightarrow0,\\
 \frac1{X-R}\int_R^X(\varpi+\kappa h)(Y)\dd Y\longrightarrow a>0.
 \end{gathered}
\]
This contradiction proves (i).

\medskip\noindent
\emph{(ii) Decay of the global tail.}
Lemma~\ref{lem:trace-flux}(iii) and $s\la(s)\to2/\ell^2$ give
\[
 f(t(s),x_1(s),0)\longrightarrow
 \frac{\ell^2\beta(1-c\beta)}{2\kappa(2\beta-1)}\ne0.
\]
Since $\alpha>1$ and $\norm{f_0}_{L^2}<\norm Q_{L^2}$, the global
well-posedness theorem of \cite[Theorem~1.5]{LP11}, applied to $\sqrt3\,f$ in its normalization, gives
$f\in C([0,T];H^\alpha(\R^2))$.

Let $C_0(\R^2)$ denote the space of continuous functions vanishing
at spatial infinity, equipped with the supremum norm. Since $\alpha>1$,
the embedding $H^\alpha(\R^2)\hookrightarrow C_0(\R^2)$ is continuous,
so $f\in C([0,T];C_0(\R^2))$. Hence
\[
 |f(t(s),x_1(s),0)|
 \leq \norm{f(t(s))-f(T)}_{L^\infty}+|f(T,x_1(s),0)|\longrightarrow0,
\]
a contradiction.

\medskip\noindent
\emph{(iii) Persistence of the axis profile.}
Since $s\la\to2/\ell^2$, Lemma~\ref{lem:trace-flux}(iii) and
uniform persistence give
\[
 h(x_1(s))=\frac{f(t(s),x_1(s),0)}{1+o(1)}
 \longrightarrow\frac{\ell^2\beta(1-c\beta)}{2\kappa(2\beta-1)}\ne0.
\]
For any $S$ and $X>x_1(S)$ there is $S'>S$ with $x_1(S')>X$.
Continuity gives $x_1(s)=X$ for some $s\in[S,S']$. Hence
\[
 [x_1(S),\infty)\subset\{x_1(s):s\geq S\}.
\]
Choose $S$ so that $|h(x_1(s))|$ is at least half the absolute value
of this limit for every $s\geq S$. The inclusion gives
\[
 \begin{gathered}
 \inf_{X\geq x_1(S)}|h(X)|
 \geq \frac{\ell^2\beta|1-c\beta|}{4|\kappa|(2\beta-1)}>0,\\
 \int_{x_1(S)}^\infty |h(X)|^2\dd X=\infty.
 \end{gathered}
\]
This contradicts $h\in L^2(x_0,\infty)$.

\medskip\noindent
Finally, suppose $sb\to\beta>\tfrac12$ and $sm_\la\to0$.
From \eqref{eq:variables}, for fixed $S>0$ in the interval of decomposition,
\[
 \begin{aligned}
 \log\frac{s\la(s)}{S\la(S)}
 &=\int_S^s \big(1-vb(v)+v m_\la(v)\big)\frac{\dd v}{v}\\
 &=(1-\beta)\log(s/S)+o(\log s).
 \end{aligned}
\]
The left-hand side has a finite limit since $s\la(s)\to2/\ell^2$.
Dividing by $\log(s/S)$ gives $\beta=1$. In particular $\beta\ne1/c$
since $c>1$.
\end{proof}

\begin{remark}[Logarithmic endpoint and comparison with critical gKdV]\label{rem:obstruction-scope}
\leavevmode

\medskip\noindent
\emph{(a) The limit of $s\la$ at the two endpoints.}
For the logarithmic endpoint, Remark~\ref{rem:matching-flux}(b) gives
$sb\to1$, $s\omega\to1$ and $\varpi(x_1(s))=a\zeta x_1(s)^{\zeta-1}\to0$.
Consequently,
\[
 \kappa sr\longrightarrow1-c,\qquad
 s\la=\frac{s\omega}{\varpi}\longrightarrow\infty,\qquad
 f(t(s),x_1(s),0)=\frac{\kappa sr}{\kappa s\la}\longrightarrow0 .
\]
\smallskip\indent At the pure square-root rate, $s\la\to2/\ell^2$. Under the flux
hypotheses with $\beta=1$, the same numerator then gives the
nonzero axis limit $(1-c)\ell^2/(2\kappa)$.
Corollary~\ref{cor:square-root} excludes the rate under its matching
or modulation and tail hypotheses. For general $H^1$ data the rate alone gives $s\la(s)\to2/\ell^2$.
The limits of $sb$ and $s^2\mathcal E$ require separate hypotheses.

\medskip\noindent
\emph{(b) Comparison with critical gKdV.}
For the reduced dynamics of \cite{MMR3}, the tail enters as
$\la^{1/2}f(t,x(t))$. As in the introduction, the gKdV coupling coefficient is
$\kappa_{\mathrm{gKdV}}=4/\!\int_{\R}Q_{\mathrm{gKdV}}$.

To exhibit an integrable matched tail, take the reduced
invariant equal to zero. With $b=\la\varpi$,
\[
 \frac{b+\kappa_{\mathrm{gKdV}}\la^{1/2}f}{\la^2}=0
 \quad\Longrightarrow\quad
 f=-\frac{\la^{1/2}\varpi}{\kappa_{\mathrm{gKdV}}}.
\]
For $\la=e^{-z}$ and $z=a(x_1-x_0)$, this gives
\[
 f(x_1)=-\frac a{\kappa_{\mathrm{gKdV}}}e^{-a(x_1-x_0)/2},\qquad
 f'(x_1)=\frac{a^2}{2\kappa_{\mathrm{gKdV}}}e^{-a(x_1-x_0)/2}.
\]
Thus $f,f'\in L^2(x_0,\infty)$; a smooth left cutoff gives an
$H^1(\R)$ tail. In physical time the reduced trajectory satisfies
\[
 T-t=\frac{\la^2}{2a},\qquad
 \la=\sqrt{2a(T-t)},\qquad
 x_1(t)-x_0=\frac1{2a}\log\frac1{2a(T-t)}.
\]
This reduced example displays the integrable exponential tail
compatible with the slowly travelling mechanism of \cite{Manatova2};
the invariant is only approximate for the full PDE.

For \eqref{eq:zk}, the coupling
\eqref{eq:F-def} is instead $r=\la f(t,x(t))$, and exact matching
forces
\[
 h(x_1)\longrightarrow-\frac{(c-1)a}{\kappa}\ne0.
\]
Corollary~\ref{cor:square-root}(i) excludes this trace for an
$H^1(\R^2)$ datum.
\end{remark}

\subsection{Sign of the initial energy}\label{subsec:initial-energy}

\begin{lemma}\label{lem:initial-energy}
For the data \eqref{eq:data} selected by Proposition~\ref{thm:construction},
as $x_0\to\infty$ with the target parameters fixed,
\begin{equation}\label{eq:energy-expansion}
 E(u_0)=E(f_0)-(P,Q)\big[b_0+\kappa h(x_0)\big]+o(\varpi_0).
\end{equation}
For sufficiently large $x_0$,
\[
 \begin{aligned}
 E(u_0)<0&\quad\text{if }\tfrac12<\nu\leq1
                 \quad\text{or at the endpoint if }0<\zeta<\tfrac14,\\
 E(u_0)>0&\quad\text{if }\nu>1
                 \quad\text{or at the endpoint if }\tfrac14<\zeta<\tfrac12.
 \end{aligned}
\]
\end{lemma}

\begin{proof}
\emph{The interaction with the soliton.}
Evaluate $W,F,U$ from \eqref{eq:F-def} at $s=s_0$. By \eqref{eq:data},
\[
 W-Q=b_0P_{b_0}+h(x_0)R,\qquad
 F(y)=f_0(y+(x_0,0)),\qquad u_0(\cdot+(x_0,0))=U=W+F .
\]
Here $b_0=\varpi_0(1+\varsigma)$, $\varsigma=o(1)$ and
$|h(x_0)|\lesssim\varpi_0$ by Proposition~\ref{thm:construction}
and \eqref{eq:symbol-class}. The cutoff in $P_{b_0}$, \eqref{eq:P-bounds}
and \eqref{eq:global-profile} give
\[
 \begin{alignedat}{2}
 \norm{P_{b_0}}_{L^1}
     &\lesssim 1+b_0^{-\gamma_b}, &\qquad \norm{W-Q}_{L^1}
     &\lesssim\varpi_0^{1-\gamma_b},\\
 \norm{W-Q}_{H^1}^2
     &\lesssim\varpi_0^{2-\gamma_b}, &
 \norm{W-Q}_{L^\infty}+\norm F_{L^\infty}&\lesssim\varpi_0,\\
 \norm{\Delta F}_{L^\infty}
     &\lesssim\varpi_0(x_0^{-2}+\xt^{-2}).
 \end{alignedat}
\]
The last estimate follows by differentiating \eqref{eq:tail-def}.
In particular, since $\xt\to\infty$ and $\gamma_b<1$,
\[
 \left|\int\nabla(W-Q)\cdot\nabla F\right|
 =\left|\int(W-Q)\Delta F\right|
 \lesssim\varpi_0^{2-\gamma_b}=o(\varpi_0).
\]

\smallskip\indent Since $E(Q)=0$ and $E'(Q)=-Q$, expansion gives
\[
 \begin{aligned}
 E(u_0)-E(f_0)
 ={}&-(Q,U-Q)+\tfrac12\norm{\nabla(W-Q)}_{L^2}^2
                +\int\nabla(W-Q)\cdot\nabla F\\
 &-\tfrac32\int Q^2(U-Q)^2-\int Q(U-Q)^3
      -\tfrac14\int\big[(U-Q)^4-F^4\big].
 \end{aligned}
\]
The first two potential terms are $O(\varpi_0^2)$ and $O(\varpi_0^3)$,
respectively, by decay of $Q$. For the last one,
\[
 \int\big|(U-Q)^4-F^4\big|
 \lesssim \norm{W-Q}_{L^1}\big(\norm{W-Q}_{L^\infty}+\norm F_{L^\infty}\big)^3
 \lesssim\varpi_0^{4-\gamma_b}.
\]

\smallskip\indent On $|y_1|\leq x_0/2$, $|y_2|\leq2\xt$, both cutoffs
in \eqref{eq:tail-def} equal one, so
\[
 |F(y)-h(x_0)|=|h(x_0+y_1)-h(x_0)|\lesssim\varpi_0|y_1|/x_0 .
\]
The exponential decay of $Q$ on the complement therefore gives
$(Q,F)=h(x_0)\int Q+o(\varpi_0)$.
Using \eqref{eq:profile-projections}, \eqref{eq:R-identities} and \eqref{eq:kappa},
\[
 \begin{aligned}
 (Q,U-Q)
 &=b_0(P,Q)+h(x_0)\Big[(Q,R)+\int Q\Big]+o(\varpi_0)\\
 &=(P,Q)\big[b_0+\kappa h(x_0)\big]+o(\varpi_0).
 \end{aligned}
\]
This proves \eqref{eq:energy-expansion}.

\medskip\noindent\emph{Power laws.}
Here $\varpi_0=A_*/x_0$ and $\xt=\sqrt{x_0}/A_*$.
By \eqref{eq:tail-norms},
\[
 \begin{aligned}
 \norm{\nabla f_0}_{L^2}^2 &\lesssim x_0^{-3/2},\\
 \int f_0^4 &\leq\norm{f_0}_{L^\infty}^2\norm{f_0}_{L^2}^2
                 \lesssim x_0^{-5/2}.
 \end{aligned}
\]
Hence $E(f_0)=o(x_0^{-1})$. By \eqref{eq:th-astar} and \eqref{eq:th-resonance},
\[
 x_0\big[b_0+\kappa h(x_0)\big]=
 \begin{cases}
 \displaystyle\frac{(2-c)A_*^2}{A_*-1}+A_*\varsigma,&\nu\ne1,\\[5pt]
 3-c,&\nu=1.
 \end{cases}
\]
Since $(P,Q)>0$, $1<c<2$ and $A_*-1=(1-\nu)/(2\nu-1)$,
\eqref{eq:energy-expansion} gives the claimed signs.

\medskip\noindent\emph{Logarithmic endpoint.}
Here $\varpi_0=a\zeta x_0^{\zeta-1}$ and $\varsigma=0$. By
\eqref{eq:th-end-tail},
\[
 b_0+\kappa h(x_0)=(2-c)\Big(\varpi_0+\frac{1-\zeta}{x_0}\Big)
 =(2-c)\varpi_0(1+o(1)).
\]
Separating the transverse variable in \eqref{eq:tail-def} and using
\eqref{eq:tail-norms} for the longitudinal derivative gives
\[
 E(f_0)=\frac{\norm{\Gamma'}_{L^2(\R)}^2}{2\xt}
 \int_{x_0/8}^{\infty}\chi_+(x_1/x_0)^2h(x_1)^2\dd x_1
 +O\!\left(\frac{\varpi_0^2\xt}{x_0}+\varpi_0^4x_0\xt\right).
\]
The two error terms, divided by $\varpi_0^2x_0/\xt$, have sizes
$\xt^2/x_0^2=o(1)$ and $\varpi_0^2\xt^2=x_0^{-1}$.
Uniformly for $\xi\geq1/8$, \eqref{eq:th-end-tail} gives
\[
 h(x_0\xi)=-\frac{c-1}{\kappa}\varpi_0\xi^{\zeta-1}
   \big[1+O(x_0^{-\zeta})\big].
\]
Since $2\zeta-2<-1$, changing variables $x_1=x_0\xi$ yields
\[
 \begin{aligned}
 E(f_0)&=C_\zeta(\varpi_0^2x_0)^{3/2}(1+o(1)),\\
 C_\zeta&=\frac{(c-1)^2}{2\kappa^2}\norm{\Gamma'}_{L^2(\R)}^2
     \int_{1/8}^\infty\chi_+(\xi)^2\xi^{2\zeta-2}\dd\xi>0 .
 \end{aligned}
\]
Dividing \eqref{eq:energy-expansion} by $\varpi_0>0$ gives
\[
 \frac{E(u_0)}{\varpi_0}
 =C_\zeta(a\zeta)^2x_0^{\,2\zeta-\frac12}\bigl(1+o(1)\bigr)
  -(2-c)(P,Q)+o(1).
\]
Since $C_\zeta>0$, $2-c>0$, and $(P,Q)>0$, the right-hand side tends to
$-(2-c)(P,Q)$ for $0<\zeta<\tfrac14$ and to $+\infty$ for
$\tfrac14<\zeta<\tfrac12$.
\end{proof}

In the negative-energy cases the sharp Gagliardo--Nirenberg inequality
\cite{Weinstein} gives $\norm{u_0}_{L^2}>\norm Q_{L^2}$. By
\eqref{eq:data-close} the mass excess tends to zero as $x_0\to\infty$.
These data therefore belong to the class of \cite[Theorem~1.1]{FHRY}.

\clearpage
\raggedbottom
\appendix
\section{Persistence of regularity for the \texorpdfstring{$H^1$}{H1} flow}
\label{app:persistence}

The local $H^1$ theory of \cite{LinaresPastor,RibaudVento} gives
uniqueness, continuous dependence and a lifespan bounded below on bounded
subsets of $H^1(\R^2)$. Setting $v=\sqrt3\,u$ in \eqref{eq:zk} gives
the normalization of \cite{LinaresPastor}.

The blow-up alternative and continuous dependence on compact time
intervals give
\begin{equation}\label{eq:H1-theory}
 \begin{aligned}
 T_{\max}<\infty
 &\quad\Longrightarrow\quad \norm{u(t)}_{H^1}\longrightarrow\infty
                        \quad(t\uparrow T_{\max}),\\[2pt]
 u_0^n\longrightarrow u_0\ \text{in }H^1,\quad T'<T_{\max}
 &\quad\Longrightarrow\quad u^n\longrightarrow u
                        \ \text{in }C([0,T'];H^1).
 \end{aligned}
\end{equation}
In the second line, $u^n$ exists on $[0,T']$ for all sufficiently large $n$.

\begin{lemma}[Persistence of regularity]\label{lem:persistence}
Let $m\geq3$ be an integer and $u_0\in H^m(\R^2)$. Let
$u\in C([0,T_{\max});H^1(\R^2))$ be the maximal $H^1$ solution of
\eqref{eq:zk} with datum $u_0$. Then
\[
 u\in C([0,T'];H^m(\R^2))\qquad\text{for every }0<T'<T_{\max}.
\]
\end{lemma}

\begin{proof}
Fix $T'<T_{\max}$ and set $M=\sup_{[0,T']}\norm{u(t)}_{H^1}$.
Choose $h=h(M)>0$ strictly below the common local existence time for
data of $H^1$ norm at most $M+1$. By \cite[Theorem~1.1, $s=1$]{LinaresPastor},
the local solution map $\Phi$ is smooth near each $u(t_0)$,
$0\leq t_0\leq T'$, with values in $C([0,h];H^1)$.

\smallskip\noindent\emph{Regularity on one time interval.}
Suppose $u(t_0)\in H^m$ and write $\tau_y g=g(\cdot+y)$. The map
$y\mapsto\tau_y u(t_0)$ is $C^{m-1}$ into $H^1$, with
\[
 \partial_y^\gamma\big(\tau_y u(t_0)\big)
     =\tau_y\partial_x^\gamma u(t_0),
 \qquad |\gamma|\leq m-1 .
\]
Translation invariance and uniqueness give
\[
 \Phi\big(\tau_y u(t_0)\big)(t)=\tau_y u(t_0+t),
 \qquad 0\leq t\leq\min\{h,T'-t_0\}.
\]
The left side is $C^{m-1}$ in $y$ with values in $C_tH_x^1$.
Differentiating at $y=0$ and identifying the derivatives on the right
in distributions yields
\[
 \partial_x^\gamma u\in C([t_0,\min\{t_0+h,T'\}];H^1),
 \qquad |\gamma|\leq m-1 .
\]
Thus $u$ is continuous into $H^m$ on this interval, including its
right endpoint.

\smallskip\noindent\emph{Iteration.}
Since $u_0\in H^m$, we may start at $t_0=0$. The same $h=h(M)$
applies at each successive endpoint, so finitely many intervals
cover $[0,T']$.
\end{proof}

For the data considered above, Lemma~\ref{lem:persistence} gives
$u^\varsigma,f\in C_tH_x^4$ on each compact interval of their common lifespan.
For either solution $g$, the equation gives
$g_t=-\partial_{x_1}(\Delta g+g^3)\in C_tH_x^1$.

\par\endgroup
\clearpage
\renewcommand{\bibliofont}{\small}
\let\originalthebibliography\thebibliography
\renewcommand{\thebibliography}[1]{%
  \originalthebibliography{#1}%
  \setlength{\itemsep}{3pt plus 1pt minus .5pt}%
  \raggedright}
\bibliographystyle{amsalpha-fullnames}
\bibliography{zk_references}

\end{document}